\documentclass[11pt]{article}
\usepackage{mathpaper}
\usepackage{mymath}

\title{A graded Palais--Smale condition and abelian actions}
\author{Kaveh Eftekharinasab}
\date{}
\subjclass{Primary 58E05, 37C85; Secondary 46A04, 47J30, 35A01, 35H10, 37A25, 37C10}
\keywords{Palais--Smale condition, Fr\'echet space, abelian action, orbitwise Laplacian, cohomological equation}
\runningtitle{Graded Palais--Smale condition and abelian actions}
\runningauthor{Kaveh Eftekharinasab}

\newcommand{\Cz}{\Cont^\infty_0}       % smooth functions with mean zero
\ifPDFTeX
  \DeclareMathAlphabet{\mathsfbf}{T1}{\sfdefault}{bx}{n}
  \newcommand{\cH}{\mathsfbf{H}}     % invariant subspace
  \newcommand{\la}{\mathbf{a}}       % abelian subalgebra
  \newcommand{\lgg}{\mathbf{g}}      % Lie algebra of G
  \newcommand{\lgk}{\mathbf{k}}      % Cartan decomposition g=k+p, eigenvalue 1
  \newcommand{\lgp}{\mathbf{p}}      % Cartan decomposition g=k+p, eigenvalue -1
\else
  \newcommand{\cH}{\symbfsfup H}     % invariant subspace
  \newcommand{\la}{\symbf a}         % abelian subalgebra
  \newcommand{\lgg}{\symbf g}        % Lie algebra of G
  \newcommand{\lgk}{\symbf k}        % Cartan decomposition g=k+p, eigenvalue 1
  \newcommand{\lgp}{\symbf p}        % Cartan decomposition g=k+p, eigenvalue -1
\fi
\newcommand{\jb}[1]{\langle #1\rangle} % (1+|t|^2)^{1/2}
\newcommand{\loss}{\ell}
\newcommand{\Kt}{K^{\mathsf t}}        % transposed integral operator
\makeatletter  % \begin{statements}[roman]: items (i), (ii), ...  (like the key alpha in mathpaper.sty)
\SetEnumitemKey{roman}{label=\textup{(\roman*)},
  ref=\mpitemfull{\mp@parentnum}{\textup{(\roman*)}}}
\AtBeginEnvironment{enumerate}{\let\mp@subnum\@currentlabel}
\SetEnumitemKey{subroman}{label=\textup{(\roman*)},
  ref=\mpitemfull{\mp@subnum}{\textup{(\roman*)}}}
\newcommand{\condition}[2]{\item[(#1)]\phantomsection
  \def\@currentlabel{\textup{(#1)}}\label{#2}}
\renewcommand*{\itemref}[1]{\leavevmode{\let\mpitemfull\@secondoftwo\ref{#1}}}
\makeatother
\newcommand*{\doi}[1]{doi:~\href{https://doi.org/#1}{\urlstyle{rm}\nolinkurl{#1}}} % links in the bibliography

\begin{document}
\def\UrlBreaks{\do\/\do-}
\maketitle

\begin{abstract}
We introduce a graded Palais--Smale condition (GPS) for \(\Cont^1\) functionals on \(\spE_0\) whose gradients map the Fr\'echet space \(\spE=\bigcap_k\spE_k\) into itself, where \(\spE_0\supset\spE_1\supset\cdots\) are Hilbert spaces with compact dense inclusions.
A functional satisfies GPS if every sequence in \(\spE\) with bounded values and gradients tending to zero in every \(\spE_k\) has a subsequence converging in \(\spE\).
For the quadratic functional of a bounded self-adjoint operator \(A\) on \(\spE_0\) that maps \(\spE\) into itself, we show that GPS holds if and only if \(Au+\nabla N(u)=F\) is solvable in the dual \(\spE'\) for every \(F\in\spE'\), where \(N\) is any fixed smoothing perturbation with bounded gradient.
If \(A\ge0\), all perturbed functionals have minimizers in \(\spE\) if and only if \(A(\spE)=\spE\).
We apply this to the orbitwise Laplacian \(L=-\sum_iX_i^2\), where \(X_1,\dots,X_d\) generate a volume-preserving \(\R^d\)-action on a closed connected manifold \(M\).
For Weyl chamber flows on compact quotients of connected noncompact simple Lie groups with finite centre, the quadratic functional of \(L\) satisfies GPS.
More generally, we prove an analogue of the Malgrange--Ehrenpreis theorem for exponentially mixing actions by semisimple elements.
For actions of subexponential growth and smooth \(g\colon M\times\R\to\R\) with \(\partial_ug\ge c>0\), the equation \(Lu+g(x,u)=f\) has a unique smooth solution for every smooth \(f\), and the associated functional satisfies GPS.
\end{abstract}

\section{Introduction}\label[section]{sec:intro}

The Palais--Smale condition is a standard tool of critical point theory on Banach spaces.
It can be defined formally in the same way on Fr\'echet spaces, in terms of the derivative of the functional~\cite{Ef14,Ef20}.
However, this condition is difficult to verify, and it is not straightforward to find functionals that satisfy it.
Many Fr\'echet spaces in analysis, such as the space \(\Cont^\infty(M)\) of smooth functions on a closed manifold \(M\), are intersections of Hilbert spaces with compact inclusions.
We use this structure to formulate a Palais--Smale condition that can be verified for concrete functionals.
We apply it to differential equations along the orbits of a volume-preserving action of \(\R^d\) on \(M\), that is, to equations in which the unknown function \(u\) is differentiated only in directions tangent to the orbits.

Let \(\spE\) be the intersection of a decreasing sequence of Hilbert spaces \(\spE_0\supset\spE_1\supset\cdots\) with compact inclusions.
A \(\Cont^1\) functional on \(\spE_0\) whose gradient maps \(\spE\) into itself satisfies the \emph{graded Palais--Smale condition} (GPS) if every sequence in \(\spE\) with bounded values and gradients tending to zero in every \(\spE_k\) has a subsequence converging in \(\spE\) (\cref{def:gps}).
For a differential equation with right-hand side \(f\), GPS means that solutions \(u_j\in\spE\) of bounded energy for right-hand sides \(f_j\to f\) have a subsequence converging in \(\spE\).
By contrast, if \(\spE\) is infinite-dimensional and dense in \(\spE_1\), then the analogous condition for sequences in \(\spE\) with bounded values and derivatives tending to zero in the strong dual \(\spE'\) of \(\spE\) fails for every such functional with a critical point in \(\spE\) (\cref{prop:psco-fails}).

Our first results concern quadratic functionals.
Let \(\spE\) be dense in \(\spE_0\). For the quadratic functional of a bounded self-adjoint operator \(A\) on \(\spE_0\) that maps \(\spE\) into itself, GPS is equivalent to the solvability of the equation \(Au=F\) in the dual \(\spE'\) of \(\spE\) for all right-hand sides, and it is also equivalent to the solvability of the nonlinear equations that arise if a smoothing perturbation with bounded gradient is added to the functional (\cref{def:smoothing,thm:quadratic,thm:nonlinear}).
If \(A\ge0\), then all perturbed functionals have minimizers in \(\spE\) if and only if \(A\) maps \(\spE\) onto itself (\cref{thm:min}).
This is the case if and only if GPS holds and \(A\) is injective on \(\spE'\) (\cref{prop:regular}).
Hence GPS is necessary for the existence of all these minimizers, but it is not sufficient: in contrast to the classical Palais--Smale condition, GPS does not imply that a functional that is bounded below attains its infimum in \(\spE\) (\cref{ex:flows:anosov}).
For \(\spE=\Cont^\infty(M)\), the elements of \(\spE'\) are the distributions on \(M\) in the sense of Schwartz, that is, the continuous linear functionals on \(\Cont^\infty(M)\).
In this case GPS corresponds to the existence of distributional solutions, and the existence of minimizers corresponds to the existence of smooth solutions.

We apply these results to volume-preserving actions of \(\R^d\) on a closed connected manifold \(M\).
Let \(X_1,\dots,X_d\) be the vector fields that generate the action.
The operator \(L=-\sum_iX_i^2\) is called the \emph{orbitwise Laplacian} or leafwise Laplacian.
It is not elliptic if the orbits have dimension less than \(\dim M\), and its solvability depends on the dynamics.
GPS for its quadratic functional means that \(L\) is injective and has closed range on the space of smooth functions with mean zero (\cref{cor:actions}).
By \cref{lem:range}, this is the case if and only if for every \(k\in\N\) there are \(l\in\N\) and \(C>0\) with \(\norm{u}_k\le C\norm{Lu}_l\) for all smooth functions \(u\) with mean zero, where \(\norm{\cdot}_k\) is the norm of the Sobolev space \(\Sob^k(M)\).
Hence GPS can be verified by a priori estimates.
GPS has two consequences.
First, the equation \(Lu+\mc{K}(u)=F\) with a bounded smoothing nonlinear term \(\mc{K}(u)\) of mean zero, as in \cref{sec:operators}, has a distributional solution \(u\) for every distribution \(F\) with \(F(1)=0\) (\cref{cor:actions}).
Second, for \(f\in\Cont^\infty(M)\) the equation \(Lu=f\) has a smooth solution if and only if \(D(f)=0\) for every distribution \(D\) with \(LD=0\).
This relation between closed range and solvability is known for linear differential operators on compact oriented manifolds; see Ara\'ujo, Ferra and Ragognette~\cite{AFR22}, who study sums of squares of vector fields.
GPS has the same consequences for every formally self-adjoint differential operator \(P\) with smooth real coefficients for which \(P1\) is constant (\cref{sec:operators}).
For example, for the wave equation with periodic conditions in space and time, the functional is unbounded above and below, and GPS holds if and only if the quotient of the periods is irrational and not a Liouville number (\cref{ex:wave:wave}).
For the linear wave equation, Bergamasco and Zani~\cite{BZ94} proved that all periodic distributional solutions with smooth right-hand sides are smooth if and only if the same condition holds.

The operator \(L\) is called globally hypoelliptic if every distribution \(D\) with \(LD\in\Cont^\infty(M)\) is smooth.
This property, which was studied by Damjanovi\'c~\cite{Dam16}, by Damjanovi\'c, Tanis and Wang~\cite{DTW20}, and by Sandfeldt~\cite{San24}, is stronger than GPS.
It holds if and only if GPS holds and every distribution \(D\) with \(LD=0\) is a multiple of the invariant volume (\cref{prop:actions}), and it is equivalent to the existence of smooth minimizers for all perturbed functionals (\cref{thm:actions}).
For example, the quadratic functional of \(L\) satisfies GPS for volume-preserving Anosov flows and for the horocycle flows of compact hyperbolic surfaces, but \(L\) is not globally hypoelliptic (\cref{ex:flows}).
For flows, \cref{thm:actions} gives a variational form of Katok's conjecture on cohomology-free vector fields, that is, vector fields \(X\) such that for every \(f\in\Cont^\infty(M)\) there are \(u\in\Cont^\infty(M)\) and a constant \(a\) with \(Xu=f-a\) (\cref{cor:katok}).

It is conjectured that, for \(d\ge2\), every homogeneous action with a globally hypoelliptic orbitwise Laplacian is smoothly conjugate to a homogeneous action on a nilmanifold~\cite{DTW20}.
The orbitwise Laplacian of a Weyl chamber flow is not globally hypoelliptic, although for real rank at least two all smooth cocycles over the standard Weyl chamber flows are cohomologous to constant cocycles~\cite{KS94}; compare~\cite{Dam16}.
We show that the quadratic functional of \(L\) nevertheless satisfies GPS for these flows, so the two consequences above apply to them (\cref{cor:weyl}).
GPS follows from an a priori estimate for nonzero polynomials in the generators of an exponentially mixing action by semisimple elements on a compact homogeneous space (\cref{thm:closed}).
By duality, the corresponding equations have distributional solutions (\cref{cor:solv}), and this is an analogue of the theorem of Malgrange and Ehrenpreis~\cite{Mal56,Ehr54}.
The proof applies an inequality of Malgrange to the Fourier transforms of the matrix coefficients, which are holomorphic in a tube because of the exponential mixing.
As a quantitative form of GPS we study the loss of derivatives in such estimates.
In \cref{thm:closed} it can be made arbitrarily small, but for actions with \(d<\dim M\) whose derivatives grow at most polynomially we prove a positive lower bound for the loss of \(L\) (\cref{thm:loss}).
For Fourier multipliers on tori the loss was studied by Kowacs and Kirilov~\cite{KK26}, and for horocycle flows its exact value follows from the results of Flaminio and Forni~\cite{FF03} (\cref{ex:loss}).

GPS is not restricted to quadratic functionals and their smoothing perturbations.
For actions of subexponential growth and smooth functions \(g\) on \(M\times\R\) with \(\partial_ug\ge c>0\), the energy functional of the equation \(Lu+g(x,u)=f\) satisfies GPS, and the equation has a unique smooth solution for every smooth \(f\) (\cref{thm:convex}).
In this case we prove more than GPS: if the sequence \((Lu_j+g(\cdot,u_j))\) is bounded in \(\Cont^\infty(M)\), then a subsequence of \((u_j)\) converges in \(\Cont^\infty(M)\).
Together with the uniqueness this implies that the solution depends continuously on \(f\).
The growth condition cannot be omitted, and GPS alone does not imply the existence of a smooth solution (\cref{ex:geodesic}).
If the action is also uniquely ergodic, then we solve the equation \(Lu+\eps g(x,u)=0\) for small \(\eps>0\) under a weaker assumption on \(g\) (\cref{thm:local}).
If, in addition, the growth is polynomial, then these solutions have asymptotic expansions in powers of \(\eps\) for all such \(g\) if and only if \(L\) is globally hypoelliptic (\cref{prop:actions,thm:expansion}).

Finally, we consider the energy along the orbits for maps from \(M\) to tori.
If GPS holds, then a homotopy class of such maps contains a minimizer if and only if it satisfies the linear conditions that are given by the distributions \(D\) with \(LD=0\) (\cref{thm:criterion}).
Without GPS these conditions are necessary, but in general they are not sufficient (\cref{ex:tori:timechange}).
If all smooth invariant functions are constant, then we also characterize the actions for which every homotopy class contains a minimizer (\cref{thm:tori}).

The paper is organized as follows.
\Cref{sec:gps} introduces GPS and develops the theory of quadratic functionals and their smoothing perturbations.
\Cref{sec:applications} contains the applications to differential operators and to actions of \(\R^d\), including the results on closed range and on the loss of derivatives.
\Cref{sec:local} deals with local nonlinearities and with maps to tori.

\section{The graded Palais--Smale condition}\label[section]{sec:gps}

Throughout the paper, \(\N=\set{1,2,\dots}\), \(\N_0=\N\cup\set{0}\), and \(\T=\R/2\pi\Z\); \(\D\upvarphi(x)\) denotes the derivative of a functional \(\upvarphi\) at \(x\). Spaces and functions are real unless we say otherwise. For a decreasing sequence \(\spE_0\supset\spE_1\supset\cdots\) of Hilbert spaces, let \(\inner{\cdot,\cdot}_k\) and \(\norm{\cdot}_k\) denote the inner product and the norm of \(\spE_k\), and write \(\inner{\cdot,\cdot}=\inner{\cdot,\cdot}_0\).
Let \(\spE=\bigcap_k\spE_k\), equipped with the topology generated by the norms \(\norm{\cdot}_k\).

\begin{definition}\label[definition]{def:scale}
	A decreasing sequence \((\spE_k)_{k\in\N_0}\) of Hilbert spaces is called a \emph{compact Hilbert scale} if, for every \(k\in\N_0\), \(\norm{x}_k\le\norm{x}_{k+1}\) for every \(x\in\spE_{k+1}\), and the inclusion \(\spE_{k+1}\to\spE_k\) is compact.
\end{definition}

For a compact Hilbert scale, \(\spE\) is the projective limit of the spaces \(\spE_k\), and the linking maps are compact.
Hence \(\spE\) is a Fr\'echet--Schwartz space~\cite{Kom67}; in particular, it is a Fr\'echet space and a Montel space.
Recall that a Fr\'echet space is a Montel space if and only if every bounded sequence in it has a convergent subsequence.
A sequence is bounded in \(\spE\) if and only if it is bounded in every \(\spE_k\), so for \(\spE\) this characterization reads as follows. We include the direct proof.

\begin{lemma}\label[lemma]{lem:montel}
	Let \((\spE_k)\) be a compact Hilbert scale. Every sequence in \(\spE\) that is bounded in every \(\spE_k\) has a subsequence converging in \(\spE\).
\end{lemma}
\begin{proof}
	Let \((x_j)_{j\in\N}\) be a sequence in \(\spE\) that is bounded in every \(\spE_k\).
	We construct sequences \((x_j^{(k)})_{j\in\N}\), \(k\in\N_0\), such that \((x_j^{(0)})_j\) is a subsequence of \((x_j)_j\), \((x_j^{(k+1)})_j\) is a subsequence of \((x_j^{(k)})_j\), and \((x_j^{(k)})_j\) converges in \(\spE_k\) for every \(k\).
	Since \((x_j)_j\) is bounded in \(\spE_1\) and the inclusion \(\spE_1\to\spE_0\) is compact, \((x_j)_j\) has a subsequence \((x_j^{(0)})_j\) that converges in \(\spE_0\).
	If \((x_j^{(k)})_j\) has been chosen, then it is bounded in \(\spE_{k+2}\), and since the inclusion \(\spE_{k+2}\to\spE_{k+1}\) is compact, it has a subsequence \((x_j^{(k+1)})_j\) that converges in \(\spE_{k+1}\).
	
	Let \(y_j=x_j^{(j)}\) for \(j\in\N\). Then \((y_j)_j\) is a subsequence of \((x_j)_j\), and for every \(k\in\N_0\) the sequence \((y_j)_{j\ge k}\) is a subsequence of \((x_j^{(k)})_j\). Hence \((y_j)_j\) converges in every \(\spE_k\) to some \(z_k\in\spE_k\).
	Since the inclusions \(\spE_{k+1}\to\spE_k\) are continuous, \(z_{k+1}=z_k\) for every \(k\). Thus \(z=z_0\) belongs to \(\bigcap_k\spE_k=\spE\), and \(\norm{y_j-z}_k\to0\) for every \(k\), that is, \(y_j\to z\) in \(\spE\).
\end{proof}

A nested sequence of Banach spaces with compact inclusions whose intersection is dense in each of them is called an sc-structure by Hofer, Wysocki and Zehnder~\cite{HWZ07}; see also Frauenfelder~\cite{Fra09}. There the scale is used to define a notion of smoothness for maps; here it is used to measure the gradient of a functional that is \(\Cont^1\) on \(\spE_0\) in the ordinary sense.

Let \(\Lambda\ge1\) be a self-adjoint operator with compact inverse on a separable infinite-dimensional Hilbert space \(\spH\) with norm \(\norm{\cdot}_0\). The \emph{spectral scale generated by \(\Lambda\)} is the compact Hilbert scale with \(\spE_k=\operatorname{dom}(\Lambda^k)\) and \(\norm{x}_k=\norm{\Lambda^kx}_0\); in particular, \(\spE_0=\spH\). In this case we fix an orthonormal basis \((e_n)_{n\in\N}\) of \(\spH\) with \(\Lambda e_n=\lambda_ne_n\) and \(1\le\lambda_1\le\lambda_2\le\dotsb\to\infty\), and we write \(x_n=\inner{x,e_n}\). The finite linear combinations of the \(e_n\) are dense in every \(\spE_k\) and in \(\spE\).

\begin{example}\label[example]{ex:scales}
\begin{statements}
\item\label{ex:scales:s} Let \(\spH=\ell^2\) and \(\Lambda e_n=ne_n\). Then \(\norm{x}_k^2=\sum_nn^{2k}x_n^2\), and \(\spE=\sps\) is the space of rapidly decreasing sequences.
\item\label{ex:scales:sobolev} Let \(M\) be a closed connected manifold with a smooth probability volume \(\mu\). Choose a Riemannian metric on \(M\) whose volume is \(\mu\), let \(\Delta\) be its Laplace operator, and let \(\Lambda=(1-\Delta)^{1/2}\). For \(r\in\N_0\) let \(\spH=\Sob^r(M)\) with the norm \(\norm{\Lambda^ru}_{\Leb^2}\). Then \(\Lambda\) generates the \emph{Sobolev scale of order \(r\)} with \(\spE_k=\Sob^{r+k}(M)\) and \(\spE=\Cont^\infty(M)\). The functions with \(\int_Mu\dd\mu=0\) form closed subspaces that are invariant under \(\Lambda\); these subspaces form the \emph{mean-zero scale of order \(r\)}, with intersection \(\Cz(M)=\set{u\in\Cont^\infty(M):\int_Mu\dd\mu=0}\). The index \(0\) indicates mean zero; smooth functions with compact support are denoted by \(\Cont^\infty_{\mathrm c}\).
\end{statements}
\end{example}

\begin{definition}\label[definition]{def:gps}
	Let \((\spE_k)\) be a compact Hilbert scale.
Let \(\upvarphi\in\Cont^1(\spE_0)\), and let \(\nabla\upvarphi\colon \spE_0\to \spE_0\) be its gradient with respect to the inner product of \(\spE_0\), that is, \(\D\upvarphi(x)h=\inner{\nabla\upvarphi(x),h}\) for \(x,h\in\spE_0\).
We call \(\upvarphi\) \emph{\(\spE\)-regular} if \(\nabla\upvarphi(\spE)\subset \spE\).
An \(\spE\)-regular functional \(\upvarphi\) satisfies the \emph{graded Palais--Smale condition} (GPS) if every sequence \((x_j)\) in \(\spE\) with
\[
\sup_j\abs{\upvarphi(x_j)}<\infty\qquad\text{and}\qquad\norm{\nabla\upvarphi(x_j)}_k\to0\quad\text{for every }k\in\N_0
\]
has a subsequence converging in \(\spE\). Any sequence in \(\spE\) satisfying these two properties is called a \emph{GPS sequence} for \(\upvarphi\).
\end{definition}
The condition GPS concerns sequences whose gradients tend to zero in \(\spE\), that is, in every \(\spE_k\); no uniformity in \(k\) is required.
We first relate the zeros of the gradient to those of the derivative.

	A point \(u\in\spE_0\) is a critical point of \(\upvarphi\in\Cont^1(\spE_0)\) if \(\D\upvarphi(u)=0\). By the definition of the gradient, this is equivalent to \(\nabla\upvarphi(u)=0\).
	
	Let \(\upvarphi\) be \(\spE\)-regular. Since the inclusion \(\spE\to\spE_0\) is linear and continuous, the restriction \(\restr{\upvarphi}{\spE}\) is a \(\Cont^1\) functional on the Fr\'echet space \(\spE\), in the sense that \((x,h)\mapsto\D\upvarphi(x)h\) is continuous on \(\spE\times\spE\).
	A point \(u\in\spE\) is a critical point of \(\restr{\upvarphi}{\spE}\), that is, \(\D\upvarphi(u)h=0\) for every \(h\in\spE\), if and only if \(\nabla\upvarphi(u)=0\). Indeed, \(\nabla\upvarphi(u)\in\spE\), and the choice \(h=\nabla\upvarphi(u)\) gives \(\norm{\nabla\upvarphi(u)}_0^2=0\). The converse is clear.
	Thus \(\upvarphi\) and \(\restr{\upvarphi}{\spE}\) have the same critical points in \(\spE\). For sequences, however, the condition on the gradient and the condition on the derivative are different. Since \(\abs{\D\upvarphi(x_j)h}\le\norm{\nabla\upvarphi(x_j)}_0\norm{h}_0\), the convergence \(\nabla\upvarphi(x_j)\to0\) in \(\spE\) implies that \(\D\upvarphi(x_j)\to0\) uniformly on bounded subsets of \(\spE\). The converse is false in general; see \cref{prop:psco-fails} and \cref{rem:convex}.

The condition GPS can be read as a stability property of critical points.
For \(f\in\spE\) let \(\upvarphi_f(x)=\upvarphi(x)-\inner{f,x}\). This functional is again \(\spE\)-regular, and \(\nabla\upvarphi_f=\nabla\upvarphi-f\). Hence \(u\in\spE\) is a critical point of \(\upvarphi_f\) if and only if \(\nabla\upvarphi(u)=f\).
In particular, every point \(x_j\) of a sequence in \(\spE\) is a critical point of \(\upvarphi_{f_j}\) with \(f_j=\nabla\upvarphi(x_j)\), and \((x_j)\) is a GPS sequence if and only if \((\upvarphi(x_j))\) is bounded and \(f_j\to0\) in \(\spE\).
Therefore \(\upvarphi\) satisfies GPS if and only if the following holds: whenever \(f_j\to0\) in \(\spE\) and \(u_j\in\spE\) are critical points of \(\upvarphi_{f_j}\) with \((\upvarphi(u_j))\) bounded, a subsequence of \((u_j)\) converges in \(\spE\).
By continuity of \(\nabla\upvarphi\), the limit is a critical point of \(\upvarphi\). For a differential equation, GPS therefore says that solutions of bounded energy of slightly perturbed equations converge, along subsequences, in the topology of \(\spE\).

We now describe how \(\spE\)-regularity and GPS depend on the scale. Let \(\upvarphi\in\Cont^1(\spE_0)\).
The spaces \(\spE_k\) with \(k\ge1\) enter only through their intersection \(\spE\). Indeed, the gradient is defined by the inner product of \(\spE_0\), and if another compact Hilbert scale begins with the same Hilbert space \(\spE_0\) and has the same intersection \(\spE\), then it defines the same topology on \(\spE\) by the closed graph theorem.

In contrast, the inner product of \(\spE_0\) cannot be replaced by an arbitrary equivalent one. Let \(\inner{\cdot,\cdot}'\) be an equivalent inner product on \(\spE_0\), and let \(B\) be the bounded invertible operator on \(\spE_0\) with \(\inner{x,y}=\inner{Bx,y}'\) for \(x,y\in\spE_0\). Then the gradient of \(\upvarphi\) with respect to \(\inner{\cdot,\cdot}'\) is \(B\nabla\upvarphi\). If \(B(\spE)=\spE\), then \(B\) restricts to a homeomorphism of \(\spE\) by the closed graph theorem, and \(\spE\)-regularity and GPS are the same for both inner products. Without this assumption, \(\spE\)-regularity can be lost. For example, let \(\upvarphi(x)=\frac12\norm{x}_0^2\) and \(Bx=x+\inner{x,v}v\), where \(v\in\spE_0\setminus\spE\) is not orthogonal to \(\spE\); such \(v\) exist if \(\dim\spE=\infty\). Then \(\nabla\upvarphi(x)=x\), but the gradient with respect to \(\inner{\cdot,\cdot}'\) is \(B\), and \(B(\spE)\not\subset\spE\).

For a spectral scale, however, \(\spE_0\) can be replaced by any of the spaces \(\operatorname{dom}(\Lambda^r)\), \(r>0\), with the inner product \(\inner{x,y}_r=\inner{\Lambda^rx,\Lambda^ry}\). The spaces \(\operatorname{dom}(\Lambda^{r+k})\), \(k\in\N_0\), form a spectral scale with the same intersection \(\spE\) and the same topology on \(\spE\), and the restriction of \(\upvarphi\) to \(\operatorname{dom}(\Lambda^r)\) is \(\Cont^1\). Let \(\nabla_r\upvarphi\) be its gradient with respect to \(\inner{\cdot,\cdot}_r\). For \(x\in\spE\) and \(h\in\operatorname{dom}(\Lambda^r)\) we have \(\inner{\nabla\upvarphi(x),h}=\D\upvarphi(x)h=\inner{\nabla_r\upvarphi(x),h}_r\), and therefore \(\nabla\upvarphi(x)=\Lambda^{2r}\nabla_r\upvarphi(x)\). Since \(\Lambda^{2r}\) is a linear homeomorphism of \(\spE\) onto itself, \(\spE\)-regularity and GPS are the same for both scales.

\begin{definition}\label[definition]{def:psco}
An \(\spE\)-regular functional \(\upvarphi\) satisfies the \emph{Palais--Smale condition on \(\spE\)} (\(\PSco{}\)) if every sequence \((x_j)\subset \spE\) with \(\upvarphi(x_j)\) bounded and \(\sup_{h\in K}\abs{\D \upvarphi(x_j)h}\to0\) for every compact \(K\subset \spE\) has a subsequence converging in \(\spE\). It satisfies the \emph{classical condition on \(\spE_0\)} (\(\PSz{}\)) if every sequence \((x_j)\subset \spE_0\) with \(\upvarphi(x_j)\) bounded and \(\norm{\nabla\upvarphi(x_j)}_0\to0\) has a subsequence converging in \(\spE_0\).
\end{definition}

The subscript \(\mathrm{co}\) refers to the compact-open topology on the dual of \(\spE\). In earlier work on Fr\'echet spaces and manifolds, Palais--Smale sequences are likewise defined by the derivative \(\D\upvarphi(x_j)\), not by a gradient.
In~\cite[Definition~1.2]{Ef14} and~\cite[Definition~1.2]{Ef20}, \(\D\upvarphi(x_j)\to0\) uniformly on compact sets, as in \(\PSco{}\); see also~\cite{Ef25GIFT,EL21}. More generally, the compact sets can be replaced by the members of any bornology of bounded sets.

\begin{proposition}\label[proposition]{prop:psco-fails}
Let \(\dim \spE=\infty\), let \(\spE\) be dense in \(\spE_1\), and let \(\upvarphi\) be \(\spE\)-regular with a critical point \(u^\star\in \spE\). Then there is a sequence \((x_j)\subset \spE\) with \(\upvarphi(x_j)\to\upvarphi(u^\star)\) and \(\norm{\nabla\upvarphi(x_j)}_0\to0\) that has no subsequence converging in \(\spE\). In particular, \(\D \upvarphi(x_j)\to0\) uniformly on every bounded subset of \(\spE\), and \(\PSco{}\) fails.
\end{proposition}

\begin{proof}
The space \(\spE_1\) is infinite-dimensional. Let \((v_j)\) be an orthonormal sequence in \(\spE_1\). It converges weakly to \(0\) in \(\spE_1\), and the inclusion \(\spE_1\to\spE_0\) is compact and injective, so \(0<\norm{v_j}_0\to0\). Let \(\tau_j=\norm{v_j}_0^{-1/2}\). Then \(\norm{\tau_jv_j}_0=\norm{v_j}_0^{1/2}\to0\) and \(\norm{\tau_jv_j}_1=\tau_j\to\infty\). Choose \(\delta_j\in\spE\) with \(\norm{\delta_j-\tau_jv_j}_1\le1/j\). Since \(\norm{\cdot}_0\le\norm{\cdot}_1\), we have \(\norm{\delta_j}_0\to0\) and \(\norm{\delta_j}_1\to\infty\). Let \(x_j=u^\star+\delta_j\). Since \(x_j\to u^\star\) in \(\spE_0\) and \(\upvarphi\in\Cont^1(\spE_0)\), we have \(\upvarphi(x_j)\to\upvarphi(u^\star)\) and \(\nabla\upvarphi(x_j)\to0\) in \(\spE_0\). Moreover, \(\norm{x_j}_1\ge\norm{\delta_j}_1-\norm{u^\star}_1\to\infty\), so no subsequence converges in \(\spE\). Finally, \(\abs{\D\upvarphi(x_j)h}\le\norm{\nabla\upvarphi(x_j)}_0\norm{h}_0\), and \(\norm{\cdot}_0\) is bounded on bounded subsets of \(\spE\).
\end{proof}

Consequently, under the assumptions of \cref{prop:psco-fails}, no Palais--Smale condition that is defined by the derivative and a bornology of bounded sets can hold.

\begin{remark}\label[remark]{rem:psco-base}
The proof of \cref{prop:psco-fails} does not use \(\spE\)-regularity, and it applies to every space of the scale. Let \(\spE\) be infinite-dimensional and dense in \(\spE_{m+1}\) for some \(m\in\N_0\), and let \(\upvarphi\in\Cont^1(\spE_m)\) with \(\D\upvarphi(u^\star)=0\) for some \(u^\star\in\spE\). Then the proof, applied to the scale \((\spE_{m+k})_{k\in\N_0}\), gives a sequence \((x_j)\subset\spE\) without a subsequence converging in \(\spE\) such that \(\upvarphi(x_j)\to\upvarphi(u^\star)\) and \(\D\upvarphi(x_j)\to0\) uniformly on bounded subsets of \(\spE\).
\end{remark}

This has a consequence for two existence theorems on Fr\'echet spaces. We say that a \(\Cont^1\) functional \(\uppsi\colon\spE\to\R\) satisfies the \emph{Palais--Smale condition at the level} \(c\in\R\) if every sequence \((x_j)\subset\spE\) with \(\uppsi(x_j)\to c\) and \(\D\uppsi(x_j)\to0\) uniformly on compact subsets of \(\spE\) has a subsequence converging in \(\spE\). The first theorem states that \(\uppsi\) attains its infimum if \(\uppsi\) is bounded below and satisfies this condition at the level \(\inf\uppsi\)~\cite[Corollary~1.7]{Ef14}. The second is a mountain pass theorem for functionals that satisfy this condition at every level~\cite[Theorem~1.6]{Ef20}. In both cases \(\uppsi\) has a critical point \(u^\star\in\spE\), and the condition is assumed at the level \(\uppsi(u^\star)\).

Let \(\spE\) be infinite-dimensional and dense in every \(\spE_k\). Then neither theorem applies to a functional \(\uppsi\) that extends to a functional \(\upvarphi\in\Cont^1(\spE_m)\) for some \(m\in\N_0\). Indeed, otherwise \(\D\upvarphi(u^\star)=0\), because \(\spE\) is dense in \(\spE_m\), and by \cref{rem:psco-base} the Palais--Smale condition would fail at the level \(\uppsi(u^\star)\). For this reason it is not straightforward to find functionals that satisfy the hypotheses of these theorems.

\begin{remark}\label[remark]{rem:convex}
On the scale of \cref{ex:scales:s}, let \(\upvarphi(x)=\sum_nf_n(x_n)\) with \(f_n\in\Cont^1(\R)\) and \(f_n(0)=0\). Suppose that there are \(0<a\le b\) with \(a(t-r)\le f_n'(t)-f_n'(r)\le b(t-r)\) for \(r<t\) and all \(n\), and that \((f_n'(0))\in\sps\). Then \(\upvarphi\in\Cont^1(\ell^2)\), \(\nabla\upvarphi(x)=(f_n'(x_n))\), and \(\upvarphi\) is \(\sps\)-regular. Since \(a\abs{x_n}\le\abs{f_n'(x_n)}+\abs{f_n'(0)}\), every GPS sequence is bounded in \(\sps\), and \(\upvarphi\) satisfies GPS by \cref{lem:montel}. The same inequality shows that the minimizer of \(\upvarphi\) belongs to \(\sps\), so \(\PSco{}\) fails by \cref{prop:psco-fails}. The functionals studied in~\cite{Ef25s} have a similar form. By the same argument they satisfy GPS, but not the condition \(\PSco{}\). Hence~\cite[Theorem~3.6]{Ef25s}, which asserts \(\PSco{}\) for these functionals, does not hold in the form stated there.
\end{remark}

\begin{remark}[\(\PSz{}\) Does Not Imply GPS]\label[remark]{rem:PS0}
On the scale of \cref{ex:scales:s}, let \(\upvarphi(x)=\sum_nf_n(x_n)\) with \(f_n(0)=0\), where \(f_n'(t)=t\) for \(t\le\frac1{2n}\) and \(f_n'(t)=\abs{t-\frac1n}\) for \(t\ge\frac1{2n}\). Then \(\upvarphi\in\Cont^1(\ell^2)\) is \(\sps\)-regular, and \(\norm{\nabla\upvarphi(x)}_0\) is the distance in \(\ell^2\) from \(x\) to the set \(\prod_n\set{0,\frac1n}\), which is compact in \(\ell^2\). Hence \(\PSz{}\) holds. The points \(e_j/j\) are critical with \(\upvarphi(e_j/j)=\frac1{4j^2}\), and \(\norm{e_j/j}_2=j\to\infty\). Hence GPS fails.
\end{remark}

\subsection{Quadratic functionals}\label[subsection]{sec:quadratic}

Let \((\spE_k)\) be a compact Hilbert scale, and let \(\spE'\) be the dual of \(\spE\).

\begin{lemma}\label[lemma]{lem:range}
Let \(P\colon\spE\to\spE\) be linear and continuous. Then \(P\) is injective and has closed range if and only if for every \(k\in\N_0\) there are \(l\in\N_0\) and \(C>0\) with
\begin{equation}\label{eq:range}
\norm{x}_k\le C\norm{Px}_l\qquad(x\in\spE).
\end{equation}
This is the case if and only if the transpose \(\spE'\to\spE'\), \(u\mapsto u\circ P\), is surjective.
\end{lemma}

\begin{proof}
Let \(P\) be injective with closed range. As a closed subspace of \(\spE\), the range \(P(\spE)\) is a Fr\'echet space, and its topology is defined by the restrictions of the norms \(\norm{\cdot}_l\), \(l\in\N_0\). Hence \(P\colon\spE\to P(\spE)\) is a continuous linear bijection between Fr\'echet spaces. By the open mapping theorem it is open, so its inverse \(P^{-1}\colon P(\spE)\to\spE\) is continuous. Let \(k\in\N_0\). Since the norms \(\norm{\cdot}_l\) increase with \(l\), the continuity of \(P^{-1}\) at \(0\) gives \(l\in\N_0\) and \(\delta>0\) such that \(\norm{P^{-1}y}_k\le1\) for all \(y\in P(\spE)\) with \(\norm{y}_l\le\delta\). By homogeneity, \(\norm{P^{-1}y}_k\le\delta^{-1}\norm{y}_l\) for all \(y\in P(\spE)\). For \(y=Px\) this is \cref{eq:range} with \(C=\delta^{-1}\).

We now show that the transpose is surjective. Let \(F\in\spE'\). Since \(P\) is injective, the formula \(u_0(Px)=F(x)\), \(x\in\spE\), defines a linear functional \(u_0\) on the subspace \(P(\spE)\). By the continuity of \(F\) there are \(k\in\N_0\) and \(c>0\) with \(\abs{F(x)}\le c\norm{x}_k\) for all \(x\in\spE\). For this \(k\) choose \(l\) and \(C\) with \cref{eq:range}. Then
\[
\abs{u_0(Px)}=\abs{F(x)}\le c\norm{x}_k\le cC\norm{Px}_l\qquad(x\in\spE),
\]
that is, \(\abs{u_0(y)}\le cC\norm{y}_l\) for all \(y\in P(\spE)\). By the Hahn--Banach theorem, \(u_0\) extends to a linear functional \(u\) on \(\spE\) with \(\abs{u(y)}\le cC\norm{y}_l\) for all \(y\in\spE\). This estimate shows that \(u\in\spE'\). Moreover, \(u(Px)=u_0(Px)=F(x)\) for all \(x\in\spE\), that is, \(u\circ P=F\). Hence the transpose is surjective.

Conversely, suppose that for every \(k\) there are \(l\) and \(C\) with \cref{eq:range}. Then \(P\) is injective. If \(Px_j\to y\) in \(\spE\), then \((x_j)\) is a Cauchy sequence in \(\spE\), and its limit \(x\) satisfies \(Px=y\). Hence \(P(\spE)\) is closed.

Finally, let the transpose be surjective, and suppose that for some \(k\) there are no \(l\) and \(C\) with \cref{eq:range}. Then there are \(x_j\in\spE\) with \(\norm{x_j}_k=1\) and \(\norm{Px_j}_j\le1/j\). Let \(F\in\spE'\), and choose \(u\in\spE'\) with \(u\circ P=F\). Since \(Px_j\to0\) in \(\spE\), we have \(F(x_j)=u(Px_j)\to0\). Thus \((x_j)\) converges weakly to \(0\) in \(\spE\), and in particular it is bounded in \(\spE\). By \cref{lem:montel} a subsequence converges in \(\spE\), and its limit is \(0\). This contradicts \(\norm{x_j}_k=1\).
\end{proof}

The assertion of \cref{lem:range} on the transpose also follows from the closed range theorem for Fr\'echet spaces. By this theorem, \(P(\spE)\) is closed if and only if the range of the transpose is weak\(^*\) closed in \(\spE'\); see~\cite[Chapter~37]{Tre67}. Moreover, \(P\) is injective if and only if the range of the transpose is weak\(^*\) dense in \(\spE'\). Hence \(P\) is injective with closed range if and only if the transpose is surjective.

In the rest of this section we assume that \(\spE\) is dense in \(\spE_0\), and we identify \(x\in\spE_0\) with the functional \(\inner{x,\cdot}\in\spE'\). Let \(A\) be a bounded self-adjoint operator on \(\spE_0\) with \(A(\spE)\subset\spE\). Then the graph of \(A\colon\spE\to\spE\) is closed. Indeed, let \(x_j\to x\) and \(Ax_j\to y\) in \(\spE\). These sequences have the same limits in \(\spE_0\), and \(Ax_j\to Ax\) in \(\spE_0\), because \(A\) is bounded on \(\spE_0\). Hence \(y=Ax\). By the closed graph theorem for Fr\'echet spaces, \(A\colon\spE\to\spE\) is continuous. Therefore, for every \(u\in\spE'\), the formula \((Au)(x)=u(Ax)\), \(x\in\spE\), defines a functional \(Au\in\spE'\). This extends \(A\) from \(\spE_0\) to \(\spE'\), because \(\inner{v,Ax}=\inner{Av,x}\) for \(v\in\spE_0\) and \(x\in\spE\). Let
\[
\upvarphi(x)=\tfrac12\inner{Ax,x}\qquad(x\in\spE_0).
\]
Then \(\upvarphi\) is \(\spE\)-regular with \(\nabla\upvarphi=A\).

\begin{theorem}[Quadratic Functionals]\label{thm:quadratic}
Let \((\spE_k)\) be a compact Hilbert scale for which \(\spE\) is dense in \(\spE_0\), let \(A\) be a bounded self-adjoint operator on \(\spE_0\) with \(A(\spE)\subset\spE\), and let \(\upvarphi(x)=\frac12\inner{Ax,x}\). Then \(\upvarphi\) satisfies GPS if and only if \(A\) is injective on \(\spE\) and \(A(\spE)\) is closed in \(\spE\). This is the case if and only if for every \(F\in\spE'\) the equation \(Au=F\) has a solution \(u\in\spE'\). Moreover, \(\upvarphi\) satisfies \(\PSz{}\) if and only if \(A\colon\spE_0\to\spE_0\) is invertible.
\end{theorem}

\begin{proof}
On \(\spE'\) the operator \(A\) is the transpose of \(A\colon\spE\to\spE\). Hence, by \cref{lem:range}, the two conditions on \(A\) are equivalent, and they hold if and only if for every \(k\) there are \(l\) and \(C\) with \(\norm{x}_k\le C\norm{Ax}_l\) for all \(x\in\spE\). In this case every GPS sequence converges to \(0\) in \(\spE\), because \(\nabla\upvarphi=A\).

Conversely, let \(\upvarphi\) satisfy GPS. If \(x\in\spE\setminus\set{0}\) and \(Ax=0\), then \((jx)_j\) is a GPS sequence without a convergent subsequence. Hence \(A\) is injective on \(\spE\). Suppose that for some \(k\) there are no \(l\) and \(C\) as above. Then there are \(x_j\in\spE\) with \(\norm{x_j}_k=1\) and \(\norm{Ax_j}_j\le1/j\). Since \(\norm{x_j}_0\le1\), this is a GPS sequence, and a subsequence converges in \(\spE\) to a point \(x\) with \(\norm{x}_k=1\) and \(Ax=0\), a contradiction.

If \(A\) is invertible on \(\spE_0\), then \(\norm{Ax_j}_0\to0\) implies \(x_j\to0\), and \(\PSz{}\) holds. If \(A\) is not invertible, then, \(A\) being self-adjoint, there are unit vectors \(x_j\in\spE_0\) with \(\norm{Ax_j}_0\to0\). If \(\PSz{}\) held, a subsequence would converge to a unit vector \(x\) with \(Ax=0\), and then \((jx)_j\) would contradict \(\PSz{}\).
\end{proof}

For a quadratic functional, therefore, GPS is not only a compactness condition: it is equivalent to the existence of solutions in \(\spE'\) for all right-hand sides in \(\spE'\). By \cref{lem:range}, GPS can also be expressed by a priori estimates: \(\upvarphi\) satisfies GPS if and only if for every \(k\in\N_0\) there are \(l\in\N_0\) and \(C>0\) with
\begin{equation}\label{eq:estimate}
\norm{x}_k\le C\norm{Ax}_l\qquad(x\in\spE).
\end{equation}

The solution \(u\in\spE'\) of \(Au=F\) need not be unique, and for \(F\in\spE\) it need not belong to \(\spE\). The next two propositions characterize the case in which the equation can be solved in \(\spE\).

\begin{proposition}\label[proposition]{prop:regular}
Let \(A\) and \(\upvarphi\) be as in \cref{thm:quadratic}. Then \(A(\spE)=\spE\) if and only if \(\upvarphi\) satisfies GPS and \(A\) is injective on \(\spE'\). In this case \(A\colon\spE\to\spE\) is bijective, and its inverse is continuous.
\end{proposition}

\begin{proof}
Let \(A(\spE)=\spE\). We first show that \(A\) is injective on \(\spE'\). Let \(u\in\spE'\) and \(Au=0\). By the definition of \(Au\), we have \(u(Ax)=(Au)(x)=0\) for all \(x\in\spE\). Hence \(u\) vanishes on \(A(\spE)=\spE\), that is, \(u=0\). Since \(\spE\subset\spE'\), and the operator \(A\) on \(\spE'\) extends the operator \(A\) on \(\spE\), it follows that \(A\) is also injective on \(\spE\). Together with \(A(\spE)=\spE\) this shows that \(A\colon\spE\to\spE\) is bijective. In particular, \(A\) is injective on \(\spE\) and its range is closed in \(\spE\), so \(\upvarphi\) satisfies GPS by \cref{thm:quadratic}. Since \(A\colon\spE\to\spE\) is a continuous linear bijection between Fr\'echet spaces, its inverse is continuous by the open mapping theorem.

Conversely, let \(\upvarphi\) satisfy GPS, and let \(A\) be injective on \(\spE'\). By \cref{thm:quadratic}, \(A(\spE)\) is a closed subspace of \(\spE\). Suppose that \(A(\spE)\ne\spE\), and choose \(y\in\spE\setminus A(\spE)\). By the Hahn--Banach theorem there is a functional \(u\in\spE'\) that vanishes on the closed subspace \(A(\spE)\) and satisfies \(u(y)=1\). Then \((Au)(x)=u(Ax)=0\) for all \(x\in\spE\), that is, \(Au=0\). Since \(A\) is injective on \(\spE'\), we obtain \(u=0\), which contradicts \(u(y)=1\). Hence \(A(\spE)=\spE\).
\end{proof}

\begin{proposition}\label[proposition]{prop:hypoelliptic}
Let \(A\) and \(\upvarphi\) be as in \cref{thm:quadratic}. Then \(A(\spE)=\spE\) if and only if \(A\) is injective on \(\spE\) and every \(u\in\spE'\) with \(Au\in\spE\) belongs to \(\spE\).
\end{proposition}

\begin{proof}
Let \(A(\spE)=\spE\). By \cref{prop:regular}, \(A\) is injective on \(\spE'\), and hence on \(\spE\subset\spE'\). Let \(u\in\spE'\) with \(Au\in\spE\). Since \(A(\spE)=\spE\), there is \(x\in\spE\) with \(Ax=Au\). Then \(u-x\in\spE'\) and \(A(u-x)=0\). Since \(A\) is injective on \(\spE'\), we obtain \(u=x\), and therefore \(u\in\spE\).

Conversely, suppose that \(A\) is injective on \(\spE\) and that every \(u\in\spE'\) with \(Au\in\spE\) belongs to \(\spE\). We first show that \(A\) is injective on \(\spE'\). Let \(u\in\spE'\) and \(Au=0\). Since \(0\in\spE\), the assumption gives \(u\in\spE\), and \(u=0\), because \(A\) is injective on \(\spE\). By \cref{prop:regular} it remains to prove that \(\upvarphi\) satisfies GPS.

\emph{An a priori estimate.} We show that for every \(k\in\N_0\) there are \(l\in\N_0\) and \(C>0\) with
\begin{equation}\label{eq:apriori}
\norm{x}_k\le C(\norm{x}_0+\norm{Ax}_l)\qquad(x\in\spE).
\end{equation}
Let \(\tau\) be the locally convex topology on \(\spE\) defined by the norms \(x\mapsto\norm{x}_0+\norm{Ax}_l\), \(l\in\N_0\). We claim that \((\spE,\tau)\) is a Fr\'echet space. Since \(\tau\) is defined by countably many norms, it is metrizable, and it remains to show that it is complete. Let \((x_j)\) be a Cauchy sequence with respect to \(\tau\). Then \((x_j)\) is a Cauchy sequence in \(\spE_0\), and \((Ax_j)\) is a Cauchy sequence in \(\spE\). Since \(\spE_0\) and \(\spE\) are complete, there are \(x\in\spE_0\) and \(f\in\spE\) with \(x_j\to x\) in \(\spE_0\) and \(Ax_j\to f\) in \(\spE\). Then also \(Ax_j\to f\) in \(\spE_0\). On the other hand, \(Ax_j\to Ax\) in \(\spE_0\), because \(A\) is bounded on \(\spE_0\). Hence \(Ax=f\in\spE\). The assumption, applied to \(u=x\in\spE_0\subset\spE'\), gives \(x\in\spE\). Moreover, \(\norm{x_j-x}_0\to0\) and \(\norm{A(x_j-x)}_l=\norm{Ax_j-f}_l\to0\) for every \(l\in\N_0\), that is, \(x_j\to x\) with respect to \(\tau\). This proves the claim.

Since \(A\colon\spE\to\spE\) is continuous, the norms that define \(\tau\) are continuous on \(\spE\). Hence the identity map \(\spE\to(\spE,\tau)\) is a continuous linear bijection between Fr\'echet spaces. By the open mapping theorem its inverse \((\spE,\tau)\to\spE\) is continuous. Since the norms that define \(\tau\) increase with \(l\), this means that for every \(k\) there are \(l\) and \(C\) with \cref{eq:apriori}.

\emph{Proof of GPS.} Suppose that \(\upvarphi\) does not satisfy GPS. By \cref{lem:range,thm:quadratic} there is \(k\in\N_0\) such that \cref{eq:estimate} does not hold for any \(l\) and \(C\). In particular, for every \(j\in\N\) it does not hold for \(l=j\) and \(C=j\), so there is \(z_j\in\spE\) with \(\norm{z_j}_k>j\norm{Az_j}_j\). Then \(z_j\ne0\), and \(x_j=z_j/\norm{z_j}_k\) satisfies \(\norm{x_j}_k=1\) and \(\norm{Ax_j}_j<1/j\). For every \(l\in\N_0\) and \(j\ge l\) we have \(\norm{Ax_j}_l\le\norm{Ax_j}_j<1/j\). Hence \(Ax_j\to0\) in \(\spE\).

The sequence \((x_j)\) is bounded in \(\spE\). Indeed, let \(m\in\N_0\), and choose \(l\) and \(C\) such that \cref{eq:apriori} holds with \(m\) in place of \(k\). Since \(\norm{x_j}_0\le\norm{x_j}_k=1\), we obtain \(\norm{x_j}_m\le C(1+\norm{Ax_j}_l)\), and the right-hand side is bounded in \(j\). By \cref{lem:montel} a subsequence of \((x_j)\) converges in \(\spE\) to some \(x\in\spE\). Since the norm \(\norm{\cdot}_k\) and the operator \(A\) are continuous on \(\spE\), we have \(\norm{x}_k=1\) and \(Ax=0\). This contradicts the injectivity of \(A\) on \(\spE\). Hence \(\upvarphi\) satisfies GPS, and \(A(\spE)=\spE\) by \cref{prop:regular}.
\end{proof}

The requirement that \(u\in\spE\) whenever \(u\in\spE'\) and \(Au\in\spE\) 
is an abstract version of global hypoellipticity.

\begin{corollary}[Diagonal Functionals]\label[corollary]{cor:diag}
Let \((\spE_k)\) be a spectral scale, let \((a_n)\) be a bounded real sequence, and let \(\upvarphi(x)=\frac12\sum_na_nx_n^2\). Then \(\upvarphi\) satisfies \(\PSz{}\) if and only if \(\inf_n\abs{a_n}>0\). It satisfies GPS if and only if there are \(c>0\) and \(q\in\N\) with \(\abs{a_n}\ge c\lambda_n^{-q}\) for all \(n\), and in this case \(A(\spE)=\spE\) for the operator \(A\) with \(Ae_n=a_ne_n\).
\end{corollary}

\begin{proof}
Here \(\upvarphi(x)=\frac12\inner{Ax,x}\). The assertion on \(\PSz{}\) is clear. If GPS holds, then \cref{eq:estimate} with \(k=0\) and \(x=e_n\) gives \(1\le C\abs{a_n}\lambda_n^l\), where we may take \(l\ge1\) because \(\lambda_n\ge1\). Conversely, let \(\abs{a_n}\ge c\lambda_n^{-q}\). For \(f\in\spE\) the vector \(x\) with \(x_n=f_n/a_n\) satisfies \(\norm{x}_k\le c^{-1}\norm{f}_{k+q}\) and \(Ax=f\). Hence \(A(\spE)=\spE\), and GPS holds by \cref{prop:regular}.
\end{proof}

For instance, the functional with \(a_n=\lambda_n^{-1}\) satisfies GPS but not \(\PSz{}\). Together with \cref{rem:PS0}, this shows that the two conditions are independent.

\subsection{Smoothing perturbations}\label[subsection]{sec:nonlinear}

Let \((\spE_k)\), \(A\) and \(\upvarphi(x)=\frac12\inner{Ax,x}\) be as in \cref{sec:quadratic}.

\begin{definition}\label[definition]{def:smoothing}
A \emph{smoothing perturbation} is a functional \(N\colon\spE_0\to\R\) of the form \(N(x)=n(S^*x)\), where \(\spY\) is a Hilbert space, \(S\colon\spY\to\spE\) is linear and continuous, \(S^*\colon\spE_0\to\spY\) is the adjoint of \(S\colon\spY\to\spE_0\), and \(n\in\Cont^1(\spY)\) has a bounded gradient \(\nabla n\colon\spY\to\spY\).
\end{definition}

For \(u\in\spE'\) let \(S^*u\in\spY\) be defined by \(\inner{S^*u,y}_\spY=u(Sy)\); for \(u\in\spE_0\) this is the adjoint above. We put
\[
\nabla N(u)=S\,\nabla n(S^*u)\in\spE\qquad(u\in\spE').
\]
Then \(N\in\Cont^1(\spE_0)\), and \(\nabla N\) is the gradient of \(N\) on \(\spE_0\). An example is \(N(x)=-\inner{f,x}\) with \(f\in\spE\).

\begin{lemma}\label[lemma]{lem:smoothing}
Let \(N\) be a smoothing perturbation, with \(S\) and \(n\) as in \cref{def:smoothing}. The set \(\set{S\,\nabla n(y):y\in\spY}\) is bounded in \(\spE\), hence relatively compact in \(\spE\). In particular, this holds for \(\set{\nabla N(u):u\in\spE'}\).
\end{lemma}

\begin{proof}
Since \(\nabla n\) is bounded and \(S\colon\spY\to\spE\) is continuous, the first set is bounded in \(\spE\). By \cref{lem:montel} it is relatively compact in \(\spE\). It contains the second set, because \(\nabla N(u)=S\,\nabla n(S^*u)\).
\end{proof}

If \(\upvarphi\) satisfies GPS, then so does \(\upvarphi+N\): if \((x_j)\) is a GPS sequence for \(\upvarphi+N\), then \(Ax_j+\nabla N(x_j)\to0\) in \(\spE\), by \cref{lem:smoothing} the sequence \((Ax_j)\) converges in \(\spE\) along a subsequence, and by \cref{eq:estimate} so does \((x_j)\).

\begin{theorem}[Nonlinear Equations]\label{thm:nonlinear}
Let \(A\) and \(\upvarphi\) be as in \cref{thm:quadratic}, and let \(N\) be a smoothing perturbation. Then \(\upvarphi\) satisfies GPS if and only if for every \(F\in\spE'\) the equation
\begin{equation}\label{eq:nonlinear}
Au+\nabla N(u)=F
\end{equation}
has a solution \(u\in\spE'\). Moreover, \(A(\spE)=\spE\) if and only if for every \(f\in\spE\) the equation \(Au+\nabla N(u)=f\) has a solution \(u\in\spE\).
\end{theorem}

\begin{proof}
Let \(N(x)=n(S^*x)\) as in \cref{def:smoothing}. We first prove the assertion on GPS.

Let \(\upvarphi\) satisfy GPS.  By \cref{eq:estimate} there are \(l\) and \(C\) with \(\norm{x}_0\le C\norm{Ax}_l\) for \(x\in\spE\). Let \(\spZ\) be the closure of \(A(\spE)\) in \(\spE_l\). The map \(Ax\mapsto x\) extends to a bounded linear map \(R\colon\spZ\to\spE_0\). Let \(\Pi\) be the orthogonal projection of \(\spE_l\) onto \(\spZ\), and for \(w\in\spE_0\) define
\[
(Vw)(z)=\inner{w,R\Pi z}\qquad(z\in\spE).
\]
Then \(Vw\in\spE'\), and \((A\,Vw)(x)=(Vw)(Ax)=\inner{w,x}\) for \(x\in\spE\), that is, \(A\,Vw=w\). Moreover, \(\inner{S^*Vw,y}_\spY=\inner{w,R\Pi Sy}\) for \(y\in\spY\), so \(S^*V\colon\spE_0\to\spY\) is bounded.

Let \(F\in\spE'\). By \cref{thm:quadratic} there is \(u_F\in\spE'\) with \(Au_F=F\). The map
\[
\spY\to\spY,\qquad y\mapsto S^*u_F-S^*V\,S\,\nabla n(y),
\]
is continuous, and by \cref{lem:smoothing} its range is relatively compact, since \(S\,\nabla n(\spY)\) is relatively compact in \(\spE_0\). By Schauder's fixed point theorem, applied to the closed convex hull of the range, which is compact, it has a fixed point \(y\). Put \(u=u_F-V\,S\,\nabla n(y)\in\spE'\). Then \(S^*u=y\), and \(Au=F-S\,\nabla n(y)=F-\nabla N(u)\).

Now suppose that \cref{eq:nonlinear} has a solution \(u\in\spE'\) for every \(F\in\spE'\). First, \(A\) is injective on \(\spE\): let \(x\in\spE\) and \(Ax=0\). For \(F\in\spE'\) and a solution \(u\) of \cref{eq:nonlinear} we have \(F(x)=u(Ax)+\inner{\nabla N(u),x}=\inner{\nabla N(u),x}\). By \cref{lem:smoothing}, \(\abs{F(x)}\) is bounded by a constant that does not depend on \(F\in\spE'\), so \(x=0\).
Suppose now that \(\upvarphi\) does not satisfy GPS. Then for some \(k\) there are no \(l\) and \(C\) with \cref{eq:estimate}, so there are \(x_j\in\spE\) with \(\norm{x_j}_k=1\) and \(Ax_j\to0\) in \(\spE\). Let \(F\in\spE'\), and let \(u\) be a solution of \cref{eq:nonlinear}. Then
\[
F(x_j)=u(Ax_j)+\inner{\nabla N(u),x_j}
\]
is bounded, because \(\norm{x_j}_0\le1\). Thus \((x_j)\) is weakly bounded in \(\spE\), hence bounded in \(\spE\). By \cref{lem:montel} a subsequence converges in \(\spE\) to some \(x\) with \(\norm{x}_k=1\) and \(Ax=0\), a contradiction.

We now prove the second assertion. Let \(A(\spE)=\spE\), and let \(f\in\spE\). By \cref{prop:regular}, \(A\) is bijective on \(\spE\), and its inverse \(A^{-1}\colon\spE\to\spE\) is continuous. The map \(y\mapsto S^*A^{-1}(f-S\,\nabla n(y))\) on \(\spY\) is continuous with relatively compact range, so it has a fixed point \(y\), and \(u=A^{-1}(f-S\,\nabla n(y))\in\spE\) is a solution.

Conversely, suppose that for every \(f\in\spE\) the equation \(Au+\nabla N(u)=f\) has a solution \(u\in\spE\). Let \(B\) be the closed absolutely convex hull of \(\set{\nabla N(u):u\in\spE'}\) in \(\spE\). By \cref{lem:smoothing} it is bounded, and by \cref{lem:montel} it is compact. Its linear span \(\spE_B\), with the gauge of \(B\) as norm, is a Banach space, because \(B\) is complete in \(\spE\), and the inclusion \(\spE_B\to\spE\) is compact. By assumption the map
\[
\spE\times\spE_B\to\spE,\qquad(x,b)\mapsto Ax+b,
\]
is surjective. The map \((x,b)\mapsto Ax\) differs from it by a compact map. By a theorem of Schwartz~\cite{Sch53}, a compact perturbation of a surjective continuous linear map between Fr\'echet spaces has closed range of finite codimension. Hence \(A(\spE)\) is closed in \(\spE\). Let \(D\in\spE'\) vanish on \(A(\spE)\). For \(f\in\spE\) and a solution \(u\) we get \(D(f)=D(\nabla N(u))\). By \cref{lem:smoothing}, the set \(D(\spE)\subset\R\) is bounded, and hence \(D=0\), because \(D\) is linear. By the Hahn--Banach theorem, \(A(\spE)=\spE\).
\end{proof}

The functional \(\upvarphi\) and the operator \(A\) do not depend on \(N\). Therefore, if one of the two solvability conditions in \cref{thm:nonlinear} holds for one smoothing perturbation, then it holds for every smoothing perturbation. The proof uses only that \(\nabla n\) is a bounded continuous map; it need not be a gradient. No sign condition on \(A\) is needed.

\subsection{Minimizers and other critical points}\label[subsection]{sec:min}

If \(A\ge0\) and \(A(\spE)=\spE\), then critical point theory in a Hilbert space applies to the functionals \(\upvarphi+N\), and it gives critical points in \(\spE\).

\begin{proposition}\label[proposition]{prop:W}
Let \(A\) and \(\upvarphi\) be as in \cref{thm:quadratic}, with \(A\ge0\) and \(A(\spE)=\spE\). Let \(N\) be a smoothing perturbation, and let \(\uppsi=\upvarphi+N\). Then \(\inner{x,z}_\spW=\inner{Ax,z}\) is an inner product on \(\spE\). Let \(\spW\) be the completion of \(\spE\) with respect to this inner product. The restriction of \(\uppsi\) to \(\spE\) extends to a functional \(\uppsi_\spW\in\Cont^1(\spW)\), which is bounded below and satisfies the Palais--Smale condition on \(\spW\). The infima of \(\uppsi\) over \(\spE_0\) and of \(\uppsi_\spW\) over \(\spW\) are equal. All critical points of \(\uppsi_\spW\) belong to \(\spE\) and are critical points of \(\uppsi\).
\end{proposition}

\begin{proof}
By \cref{prop:regular}, \(A\) is bijective on \(\spE\) with a continuous inverse. If \(x\in\spE\) and \(\inner{Ax,x}=0\), then \(Ax=0\), because \(A\ge0\), and \(x=0\). The inclusion \(\spE\to\spW\) is continuous, and for \(f,x\in\spE\)
\[
\inner{f,x}=\inner{A^{-1}f,x}_\spW .
\]
Hence \(\norm{S^*x}_\spY=\sup_{\norm{y}_\spY\le1}\inner{A^{-1}Sy,x}_\spW\le C\norm{x}_\spW\) for \(x\in\spE\). Thus \(S^*\) extends to a bounded operator \(\spW\to\spY\), and \(\uppsi_\spW(x)=\frac12\norm{x}_\spW^2+n(S^*x)\) is in \(\Cont^1(\spW)\) with the gradient
\[
\nabla\uppsi_\spW(x)=x+A^{-1}S\,\nabla n(S^*x).
\]
The set \(\set{A^{-1}S\,\nabla n(y):y\in\spY}\) is relatively compact in \(\spE\) by \cref{lem:montel}, hence in \(\spW\). Therefore, if \(\nabla\uppsi_\spW(x_j)\to0\) in \(\spW\), then a subsequence of \((x_j)\) converges in \(\spW\). If \(\nabla\uppsi_\spW(x)=0\), then \(x=-A^{-1}S\,\nabla n(S^*x)\in\spE\), and \(Ax+\nabla N(x)=0\). Since \(\nabla n\) is bounded, \(\abs{n(y)}\le C(1+\norm{y}_\spY)\), so
\[
\uppsi_\spW(x)\ge\frac12\norm{x}_\spW^2-C'(1+\norm{x}_\spW)\qquad(x\in\spW),
\]
and \(\uppsi_\spW\) is bounded below. Since \(\spE\) is dense in \(\spE_0\) and in \(\spW\), both infima are equal to the infimum over \(\spE\).
\end{proof}

\begin{theorem}[Minimizers]\label{thm:min}
Let \(A\) and \(\upvarphi\) be as in \cref{thm:quadratic}, and let \(A\ge0\). If \(A(\spE)=\spE\), then for every smoothing perturbation \(N\) the functional \(\upvarphi+N\) attains its infimum over \(\spE_0\) at a point of \(\spE\). Conversely, if \(\upvarphi+N\) attains its infimum over \(\spE_0\) at a point of \(\spE\) for every smoothing perturbation \(N\) for which \(\upvarphi+N\) is bounded below, then \(A(\spE)=\spE\).
\end{theorem}

\begin{proof}
Let \(A(\spE)=\spE\), let \(N\) be a smoothing perturbation, and let \(\uppsi=\upvarphi+N\). Let \(\spW\) and \(\uppsi_\spW\in\Cont^1(\spW)\) be as in \cref{prop:W}. Then \(\uppsi_\spW\) is bounded below and satisfies the Palais--Smale condition on \(\spW\).

 Ekeland's variational principle~\cite[Theorem~1.1]{Ek} applies to lower semicontinuous functions that are bounded below on a complete metric space. The Hilbert space \(\spW\) is complete, and \(\uppsi_\spW\) is continuous and bounded below. For \(j\in\N\) we apply the principle with \(\eps=1/j\) and \(\lambda=1\). It gives a point \(x_j\in\spW\) with
\[
\uppsi_\spW(x_j)\le\inf_\spW\uppsi_\spW+\frac1j\qquad\text{and}\qquad\uppsi_\spW(z)\ge\uppsi_\spW(x_j)-\frac1j\norm{z-x_j}_\spW\quad\text{for every }z\in\spW.
\]
Let \(h\in\spW\). For \(z=x_j+th\) with \(t>0\) the second inequality gives
\[
\frac{\uppsi_\spW(x_j+th)-\uppsi_\spW(x_j)}t\ge-\frac1j\norm{h}_\spW .
\]
As \(t\to0\), we obtain \(\inner{\nabla\uppsi_\spW(x_j),h}_\spW\ge-\frac1j\norm{h}_\spW\). For \(h=-\nabla\uppsi_\spW(x_j)\) this means that
\[
\norm{\nabla\uppsi_\spW(x_j)}_\spW^2\le\frac1j\norm{\nabla\uppsi_\spW(x_j)}_\spW,
\]
and therefore \(\norm{\nabla\uppsi_\spW(x_j)}_\spW\le\frac1j\). Thus \(\uppsi_\spW(x_j)\to\inf_\spW\uppsi_\spW\) and \(\nabla\uppsi_\spW(x_j)\to0\) in \(\spW\). By the Palais--Smale condition a subsequence of \((x_j)\) converges in \(\spW\) to some \(x^\star\in\spW\). Since \(\uppsi_\spW\in\Cont^1(\spW)\), it follows that \(\uppsi_\spW(x^\star)=\inf_\spW\uppsi_\spW\) and \(\nabla\uppsi_\spW(x^\star)=0\). By \cref{prop:W}, the critical point \(x^\star\) of \(\uppsi_\spW\) belongs to \(\spE\), and \(\inf_\spW\uppsi_\spW=\inf_{\spE_0}\uppsi\). Since \(\uppsi_\spW=\uppsi\) on \(\spE\), we obtain \(\uppsi(x^\star)=\inf_{\spE_0}\uppsi\). Hence \(\upvarphi+N\) attains its infimum over \(\spE_0\) at the point \(x^\star\in\spE\).

Conversely, suppose that \(\upvarphi+N\) attains its infimum over \(\spE_0\) at a point of \(\spE\) for every smoothing perturbation \(N\) for which \(\upvarphi+N\) is bounded below. Let \(f\in\spE\). We have to find \(x\in\spE\) with \(Ax=f\). We first prove that
\begin{equation}\label{eq:star}
\abs{f}_*=\sup\set{\abs{\inner{f,x}}:\ x\in\spE,\ \inner{Ax,x}\le1}<\infty .
\end{equation}
Let \(n(t)=\sqrt{1+t^2}-t\) for \(t\in\R\), and let
\[
N(x)=n(\inner{f,x})=\sqrt{1+\inner{f,x}^2}-\inner{f,x}\qquad(x\in\spE_0).
\]
This is a smoothing perturbation with \(\spY=\R\). Indeed, the map \(S\colon\R\to\spE\), \(Ss=sf\), is linear and continuous, its adjoint is given by \(S^*x=\inner{f,x}\), and the derivative \(n'(t)=t/\sqrt{1+t^2}-1\) is continuous and bounded. We have \(n>0\), because \(\sqrt{1+t^2}>\abs{t}\), and \(\upvarphi\ge0\), because \(A\ge0\). Hence \(\upvarphi+N>0\) on \(\spE_0\), and in particular \(\upvarphi+N\) is bounded below.

Suppose that \cref{eq:star} is false. Then there are \(x_j\in\spE\) with \(\inner{Ax_j,x_j}\le1\) and \(\abs{\inner{f,x_j}}\to\infty\). We may assume that \(\inner{f,x_j}>0\) for all \(j\); otherwise we omit finitely many \(x_j\) and replace \(x_j\) by \(-x_j\) where necessary. Let \(s>0\), and let \(y_j=s\inner{f,x_j}^{-1}x_j\in\spE\). Then \(\inner{f,y_j}=s\), so \(N(y_j)=\sqrt{1+s^2}-s\), and
\[
0\le\upvarphi(y_j)=\frac{s^2}{2\inner{f,x_j}^2}\inner{Ax_j,x_j}\le\frac{s^2}{2\inner{f,x_j}^2}\longrightarrow0\qquad(j\to\infty).
\]
Therefore
\[
\inf_{\spE_0}(\upvarphi+N)\le\lim_{j\to\infty}\bigl(\upvarphi(y_j)+N(y_j)\bigr)=\sqrt{1+s^2}-s=\frac1{\sqrt{1+s^2}+s}
\]
for every \(s>0\). As \(s\to\infty\), we see that the infimum of \(\upvarphi+N\) is at most \(0\). Since \(\upvarphi+N>0\), the infimum is equal to \(0\), and it is not attained. This contradicts the assumption, and \cref{eq:star} is proved.

Next we show that
\[
\abs{\inner{f,x}}\le\abs{f}_*\inner{Ax,x}^{1/2}\qquad(x\in\spE).
\]
Let \(x\in\spE\) and \(a=\inner{Ax,x}\). If \(a>0\), then \(\inner{Az,z}=1\) for \(z=a^{-1/2}x\), and \cref{eq:star} gives
 \[a^{-1/2}\abs{\inner{f,x}}=\abs{\inner{f,z}}\le\abs{f}_*.\] If \(a=0\), then \(\inner{A(tx),tx}=0\) for every \(t>0\), so \(t\abs{\inner{f,x}}\le\abs{f}_*\) for every \(t>0\), and hence \(\inner{f,x}=0\).

Now let \(x\in\spE\) and \(b=\inner{Ax,x}^{1/2}\). Then \(\upvarphi(x)=\frac12b^2\) and \(\inner{f,x}\le\abs{f}_*b\), so
\[
\upvarphi(x)-\inner{f,x}\ge\tfrac12b^2-\abs{f}_*b=\tfrac12\bigl(b-\abs{f}_*\bigr)^2-\tfrac12\abs{f}_*^2\ge-\tfrac12\abs{f}_*^2 .
\]
Since \(\spE\) is dense in \(\spE_0\) and \(\upvarphi-\inner{f,\cdot}\) is continuous on \(\spE_0\), this lower bound holds for all \(x\in\spE_0\). The functional \(-\inner{f,\cdot}\) is a smoothing perturbation, with \(S\) as above and \(n(t)=-t\). By assumption, \(\upvarphi-\inner{f,\cdot}\) attains its infimum over \(\spE_0\) at a point \(x\in\spE\). The gradient \(Ax-f\) of \(\upvarphi-\inner{f,\cdot}\) vanishes at this point, that is, \(Ax=f\). Since \(f\in\spE\) was arbitrary and \(A(\spE)\subset\spE\), we obtain \(A(\spE)=\spE\).
\end{proof}

Let \(A\ge0\). By \cref{thm:min}, the condition \(A(\spE)=\spE\) is necessary and sufficient for all functionals \(\upvarphi+N\) that are bounded below to attain their infimum over \(\spE_0\) at a point of \(\spE\). By \cref{prop:regular}, this condition implies that \(\upvarphi\) satisfies GPS. Hence GPS is necessary for the existence of all these minimizers. For diagonal functionals it is also sufficient, because in this case GPS implies \(A(\spE)=\spE\) by \cref{cor:diag}. In general it is not sufficient: \cref{ex:flows:anosov} gives a functional \(\upvarphi\) that satisfies GPS and a smoothing perturbation \(N\) such that \(\upvarphi+N\) is bounded below but does not attain its infimum over \(\spE_0\) at a point of \(\spE\).

Now let \(A\ge0\) and \(A(\spE)=\spE\). By \cref{prop:W}, the restriction of \(\upvarphi+N\) to \(\spE\) extends to a functional \(\uppsi_\spW\in\Cont^1(\spW)\) that satisfies the Palais--Smale condition on the Hilbert space \(\spW\). Hence minimax theorems apply to \(\uppsi_\spW\), and by \cref{prop:W} the critical points that they give belong to \(\spE\) and are critical points of \(\upvarphi+N\). The following corollary is an example.

\begin{corollary}[Several Solutions]\label[corollary]{cor:several}
Let \(A\) and \(\upvarphi\) be as in \cref{thm:quadratic}, with \(A\ge0\) and \(A(\spE)=\spE\). Let \(N\) be an even smoothing perturbation, and let \(\uppsi=\upvarphi+N\). Suppose that there are a subspace \(V\subset\spE\) of dimension \(m\in\N\) and \(r>0\) such that \(\uppsi(x)<\uppsi(0)\) for all \(x\in V\) with \(\norm{x}_0=r\). Then \(\uppsi\) has at least \(m\) different pairs \(\pm x\) of critical points \(x\in\spE\setminus\set{0}\).
\end{corollary}

\begin{proof}
We use the following theorem of Clark~\cite[Theorem~8]{Cla72}; see also~\cite[Theorem~9.1]{Rab86}. Let \(X\) be a real Banach space, and let \(I\in\Cont^1(X)\) be even and bounded below and satisfy the Palais--Smale condition. Suppose that there is a set \(K\subset X\) that is homeomorphic to the unit sphere of \(\R^m\) by an odd map and satisfies \(\sup_KI<I(0)\). Then \(I\) has at least \(m\) different pairs \(\pm x\) of critical points with \(I(x)<I(0)\).

We verify the hypotheses of this theorem for \(X=\spW\) and \(I=\uppsi_\spW\), where \(\spW\) and \(\uppsi_\spW\in\Cont^1(\spW)\) are as in \cref{prop:W}. By that proposition, \(\uppsi_\spW\) is bounded below and satisfies the Palais--Smale condition on \(\spW\). Since \(\upvarphi\) is quadratic and \(N\) is even, \(\uppsi_\spW(-x)=\uppsi(-x)=\uppsi(x)=\uppsi_\spW(x)\) for \(x\in\spE\). Since \(\spE\) is dense in \(\spW\) and \(\uppsi_\spW\) is continuous, \(\uppsi_\spW\) is even on \(\spW\).

Let \(K=\set{x\in V:\norm{x}_0=r}\), and let \(v_1,\dots,v_m\) be a basis of \(V\) that is orthonormal in \(\spE_0\). Since \(\norm{\sum_it_iv_i}_0=\abs{t}\) for \(t\in\R^m\), the map \(t\mapsto r\sum_it_iv_i\) is an odd bijection of the unit sphere of \(\R^m\) onto \(K\). It is the restriction of a linear map from \(\R^m\) to \(\spW\), and hence it is continuous as a map into \(\spW\). Since the unit sphere of \(\R^m\) is compact, this bijection is a homeomorphism onto \(K\) with the topology of \(\spW\). In particular, \(K\) is compact in \(\spW\), and \(\uppsi_\spW\) attains its maximum over \(K\). Since \(\uppsi_\spW=\uppsi\) on \(\spE\) and \(K\subset\spE\), the assumption on \(\uppsi\) gives
\[
\max_K\uppsi_\spW=\max_K\uppsi<\uppsi(0)=\uppsi_\spW(0).
\]

By Clark's theorem, \(\uppsi_\spW\) has at least \(m\) different pairs \(\pm x\) of critical points with \(\uppsi_\spW(x)<\uppsi_\spW(0)\). In particular, \(x\ne0\). By \cref{prop:W}, these points belong to \(\spE\) and are critical points of \(\uppsi\).
\end{proof}

For example, let \(N(x)=-\lambda\,n(S^*x)\) with \(\lambda>0\), where \(n\) is even and \(n(y)>n(0)\) for \(y\ne0\). If \(S^*\) is injective on \(V\), then the hypothesis on \(\uppsi\) holds for all sufficiently large \(\lambda\).

\section{Differential operators and actions of \texorpdfstring{\(\R^d\)}{Rd}}\label[section]{sec:applications}

\subsection{Differential operators on closed manifolds}\label[subsection]{sec:operators}

Let \(M\) be a closed connected manifold with a smooth probability volume \(\mu\), and let \(\Delta\) and \(\Lambda=(1-\Delta)^{1/2}\) be as in \cref{ex:scales:sobolev}. From now on, \(\norm{u}_s=\norm{\Lambda^su}_{\Leb^2}\), \(s\in\R\), denotes the norm of \(\Sob^s(M)\); so the norms of the mean-zero scale of order \(r\) are \(\norm{\cdot}_{r+k}\), \(k\in\N_0\). A function \(f\in\Leb^1(M)\) is identified with the distribution \(u\mapsto\int_Mfu\dd\mu\), and a distribution is called smooth if it is given by a function in \(\Cont^\infty(M)\). The dual \(\Cz(M)'\) is identified with the space of distributions \(F\) on \(M\) with \(F(1)=0\).

Let \(P\) be a differential operator on \(M\) with smooth real coefficients that is formally self-adjoint, that is, \(\int_M(Pu)v\dd\mu=\int_Mu\,Pv\dd\mu\) for \(u,v\in\Cont^\infty(M)\), and suppose that \(P1\) is constant. Then \(P\) maps \(\Cz(M)\) into itself. For a distribution \(D\) let \((PD)(u)=D(Pu)\). Let \(r\in\N\) with \(2r\ge\operatorname{ord}P\). On the mean-zero scale of order \(r\) we consider the functional
\begin{equation}\label{eq:phiP}
\upvarphi_P(u)=\frac12\int_M(Pu)\,u\dd\mu\qquad(u\in\Cz(M)),
\end{equation}
which extends to a bounded quadratic form on \(\spE_0\). Its operator \(A\) is given by \(Au=\Lambda^{-2r}Pu\) for \(u\in\Cz(M)\), and \(\Lambda^{-2r}\) is an automorphism of \(\Cz(M)\).

The nonlinear terms are built from integral operators. Let \(K\in\Cont^\infty(M\times M)\) with \(\int_MK(x,y)\dd\mu(y)=0\) for all \(x\in M\), and let \(h\colon M\times\R\to\R\) be continuous and bounded. We call \((K,h)\) an \emph{admissible pair}. For a distribution \(u\) and \(w\in\Leb^2(M)\) put
\[
(Ku)(x)=u(K(x,\cdot)),\qquad(\Kt w)(y)=\int_MK(x,y)w(x)\dd\mu(x).
\]
Then \(Ku\in\Cont^\infty(M)\) and \(\Kt w\in\Cz(M)\).

For an admissible pair \((K,h)\) and \(F\in\Cz(M)'\) we consider the equation
\begin{equation}\label{eq:flows-nl}
Pu+\Kt h(\cdot,Ku)=F .
\end{equation}
The following lemma shows that it can be written in the form \cref{eq:nonlinear}.

\begin{lemma}\label[lemma]{lem:reduction}
For \(u\in\Cz(M)'\) define \(v\in\Cz(M)'\) by \(v(z)=u(\Lambda^{2r}z)\), \(z\in\Cz(M)\). The map \(u\mapsto v\) is a bijection of \(\Cz(M)'\) onto itself with the following properties.
\begin{statements}
\item\label{lem:reduction:linear} We have \(Av=Pu\) for every \(u\in\Cz(M)'\).
\item\label{lem:reduction:smooth} Let \(\spE=\Cz(M)\) be regarded as a subspace of \(\spE'\) as in \cref{sec:quadratic}. The elements of this subspace are the smooth distributions in \(\Cz(M)'\), and \(v\) belongs to it if and only if \(u\) is smooth.
\item\label{lem:reduction:nonlinear} For every admissible pair \((K,h)\) there is a smoothing perturbation \(N\) on the mean-zero scale of order \(r\) such that, for all \(u,F\in\Cz(M)'\), \cref{eq:flows-nl} holds if and only if \(Av+\nabla N(v)=F\).
\end{statements}
\end{lemma}

\begin{proof}
Since \(\Lambda^{2r}\) is an automorphism of \(\Cz(M)\), the map \(u\mapsto v\) is bijective.

\itemref{lem:reduction:linear} For \(z\in\Cz(M)\) we have \((Av)(z)=v(\Lambda^{-2r}Pz)=u(Pz)=(Pu)(z)\).

\itemref{lem:reduction:smooth} An element \(x\in\spE\) is identified with the functional \(\inner{x,\cdot}\), and
\[
\inner{x,z}=\int_M(\Lambda^{2r}x)z\dd\mu=\int_Mx\,\Lambda^{2r}z\dd\mu
\]
for \(z\in\spE\). By the first equality, these functionals are the smooth distributions in \(\Cz(M)'\). By the second, \(v=\inner{x,\cdot}\) if and only if \(u\) is given by the function \(x\).

\itemref{lem:reduction:nonlinear} Let \(\spY=\Leb^2(M,\mu)\), and for \(w\in\spY\) let \(Sw=\Lambda^{-2r}\Kt w\) and \(n(w)=\int_M\int_0^{w(x)}h(x,\sigma)\dd\sigma\dd\mu(x)\). Then \(S\colon\spY\to\spE\) is linear and continuous, and since \(h\) is bounded and continuous, \(n\in\Cont^1(\spY)\) with the bounded gradient \(\nabla n(w)=h(\cdot,w)\). Hence \(S\) and \(n\) define a smoothing perturbation \(N\). For \(w\in\spY\) we have \(\inner{S^*v,w}_\spY=v(Sw)=u(\Kt w)=\int_M(Ku)w\dd\mu\), so \(S^*v=Ku\), and for \(z\in\spE\)
\[
\inner{\nabla N(v),z}=\inner{S\,\nabla n(S^*v),z}=\int_M\bigl(\Kt h(\cdot,Ku)\bigr)z\dd\mu .
\]
Together with \itemref{lem:reduction:linear} this proves the assertion.
\end{proof}

The next two theorems characterize the solvability of \cref{eq:flows-nl} in \(\Cz(M)'\) and in \(\Cz(M)\).

\begin{theorem}[Distributional Solutions]\label{thm:distributional}
	The functional \(\upvarphi_P\) satisfies GPS if and only if \(P\) is injective on \(\Cz(M)\) and \(P(\Cz(M))\) is closed. In this case, for every admissible pair \((K,h)\) and every \(F\in\Cz(M)'\), the equation \cref{eq:flows-nl} has a solution \(u\in\Cz(M)'\). Conversely, if there is an admissible pair \((K,h)\) such that \cref{eq:flows-nl} has a solution \(u\in\Cz(M)'\) for every \(F\in\Cz(M)'\), then \(\upvarphi_P\) satisfies GPS.
\end{theorem}

\begin{proof}
	Let \(\spE=\Cz(M)\), let \((\spE_k)\) be the mean-zero scale of order \(r\), and let \(A\) be the operator of \(\upvarphi_P\), so that \(Au=\Lambda^{-2r}Pu\) for \(u\in\spE\). The operators \(\Lambda^{2r}\) and \(\Lambda^{-2r}\) map \(\spE\) into itself and are inverse to each other. They are continuous on \(\spE\), because \(\norm{\Lambda^{\pm2r}u}_s=\norm{u}_{s\pm2r}\) for \(u\in\spE\) and \(s\in\R\). Hence \(\Lambda^{-2r}\) is a linear homeomorphism of \(\spE\) onto itself.
	
 By \cref{thm:quadratic}, \(\upvarphi_P\) satisfies GPS if and only if \(A\) is injective on \(\spE\) and \(A(\spE)\) is closed in \(\spE\). We show that this holds if and only if \(P\) has the same two properties. Let \(u\in\spE\). Since \(\Lambda^{-2r}\) is injective on \(\spE\), we have \(Au=\Lambda^{-2r}Pu=0\) if and only if \(Pu=0\). Hence \(A\) is injective on \(\spE\) if and only if \(P\) is injective on \(\spE\). Moreover, \(A(\spE)=\Lambda^{-2r}(P(\spE))\). Since \(\Lambda^{-2r}\) is a homeomorphism of \(\spE\) onto itself, \(A(\spE)\) is closed in \(\spE\) if and only if \(P(\spE)\) is closed in \(\spE\). This proves the first assertion of the theorem.
	
	 Let \(\upvarphi_P\) satisfy GPS, let \((K,h)\) be an admissible pair, and let \(F\in\spE'\). Let \(N\) be the smoothing perturbation given by \cref{lem:reduction:nonlinear} for this pair. By the first assertion of \cref{thm:nonlinear} there is \(v\in\spE'\) with \(Av+\nabla N(v)=F\). Define \(u\in\spE'\) by \(u(z)=v(\Lambda^{-2r}z)\), \(z\in\spE\). Then \(v(z)=u(\Lambda^{2r}z)\) for all \(z\in\spE\), that is, \(v\) is the functional that \cref{lem:reduction} assigns to \(u\). By \cref{lem:reduction:nonlinear}, \(u\) is a solution of \cref{eq:flows-nl}.
	
	Conversely, let \((K,h)\) be an admissible pair such that \cref{eq:flows-nl} has a solution \(u\in\spE'\) for every \(F\in\spE'\), and let \(N\) be the smoothing perturbation given by \cref{lem:reduction:nonlinear} for this pair. It does not depend on \(F\). Let \(F\in\spE'\), let \(u\in\spE'\) be a solution of \cref{eq:flows-nl}, and define \(v\in\spE'\) by \(v(z)=u(\Lambda^{2r}z)\), \(z\in\spE\). By \cref{lem:reduction:nonlinear}, \(Av+\nabla N(v)=F\). Thus the equation \cref{eq:nonlinear} has a solution in \(\spE'\) for every \(F\in\spE'\). By the first assertion of \cref{thm:nonlinear}, \(\upvarphi_P\) satisfies GPS.
\end{proof}

If \(\upvarphi_P\) satisfies GPS, then the distributions \(D\in\Cz(M)'\) with \(PD=0\) determine for which \(f\in\Cz(M)\) the linear equation \(Pu=f\) has a solution \(u\in\Cz(M)\). Indeed, \(P(\Cz(M))\) is closed by \cref{thm:distributional}, and \(D\in\Cz(M)'\) vanishes on \(P(\Cz(M))\) if and only if \(PD=0\). By the Hahn--Banach theorem, \(f\) belongs to \(P(\Cz(M))\) if and only if \(D(f)=0\) for all these \(D\). For linear equations such equivalences between closed range and solvability are known; see~\cite[Proposition~3.3]{AFR22}. \Cref{thm:distributional,thm:smooth} also cover the nonlinear term in \cref{eq:flows-nl}.

\begin{theorem}[Smooth Solutions]\label{thm:smooth}
	If \(P(\Cz(M))=\Cz(M)\), then for every admissible pair \((K,h)\) and every \(F\in\Cz(M)\), the equation \cref{eq:flows-nl} has a solution \(u\in\Cz(M)\). Conversely, if there is an admissible pair \((K,h)\) such that \cref{eq:flows-nl} has a solution \(u\in\Cz(M)\) for every \(F\in\Cz(M)\), then \(P(\Cz(M))=\Cz(M)\).
\end{theorem}

\begin{proof}
	Let \(\spE=\Cz(M)\) and \(A=\Lambda^{-2r}P\) be as in the proof of \cref{thm:distributional}. Since \(\Lambda^{-2r}\) is a bijection of \(\spE\) onto itself with the inverse \(\Lambda^{2r}\), we have \(A(\spE)=\Lambda^{-2r}(P(\spE))\) and \(P(\spE)=\Lambda^{2r}(A(\spE))\). Hence \(P(\spE)=\spE\) if and only if \(A(\spE)=\spE\).
	
	 Let \((K,h)\) be an admissible pair, and let \(N\) be the smoothing perturbation given by \cref{lem:reduction:nonlinear} for this pair. We claim that, for \(u,F\in\Cz(M)\), the function \(u\) is a solution of \cref{eq:flows-nl} if and only if
	\[
	Au+\nabla N(u)=\Lambda^{-2r}F .
	\]
	In \cref{eq:flows-nl} a function \(g\in\Cz(M)\) is identified with the distribution \(z\mapsto\int_Mgz\dd\mu\), whereas in \cref{sec:quadratic} an element \(x\in\spE\) is identified with the functional \(\inner{x,\cdot}\in\spE'\). These identifications are related by
	\[
	\inner{x,z}=\int_M(\Lambda^{2r}x)z\dd\mu=\int_Mx\,\Lambda^{2r}z\dd\mu\qquad(x,z\in\spE).
	\]
	The first equality with \(x=\Lambda^{-2r}F\) shows that the distribution \(F\) is the functional \(\inner{\Lambda^{-2r}F,\cdot}\). The second equality with \(x=u\) shows that the functional \(v(z)=u(\Lambda^{2r}z)=\int_Mu\,\Lambda^{2r}z\dd\mu\) of \cref{lem:reduction} is the functional \(\inner{u,\cdot}\). Hence the equation \(Av+\nabla N(v)=F\) in \cref{lem:reduction:nonlinear} is the equation \(Au+\nabla N(u)=\Lambda^{-2r}F\), and the claim follows from this lemma.
	
	Let \(P(\spE)=\spE\), let \((K,h)\) be an admissible pair with \(N\) as above, and let \(F\in\Cz(M)\). Then \(A(\spE)=\spE\), and \(f=\Lambda^{-2r}F\) belongs to \(\spE\). By the second assertion of \cref{thm:nonlinear} there is \(u\in\spE\) with \(Au+\nabla N(u)=f\). By the claim, \(u\in\Cz(M)\) is a solution of \cref{eq:flows-nl}.
	
	Conversely, let \((K,h)\) be an admissible pair such that \cref{eq:flows-nl} has a solution \(u\in\Cz(M)\) for every \(F\in\Cz(M)\), and let \(N\) be as above. Let \(f\in\spE\). Then \(F=\Lambda^{2r}f\) belongs to \(\Cz(M)\), so \cref{eq:flows-nl} has a solution \(u\in\Cz(M)\) for this \(F\). By the claim, \(Au+\nabla N(u)=\Lambda^{-2r}F=f\). Hence the equation \(Au+\nabla N(u)=f\) has a solution \(u\in\spE\) for every \(f\in\spE\). By the second assertion of \cref{thm:nonlinear}, \(A(\spE)=\spE\), and therefore \(P(\spE)=\spE\).
\end{proof}

The condition \(P(\Cz(M))=\Cz(M)\) can also be characterized by the regularity of distributional solutions and, for \(\upvarphi_P\ge0\), by the existence of minimizers.

\begin{corollary}[Regularity]\label[corollary]{cor:operators-regular}
We have \(P(\Cz(M))=\Cz(M)\) if and only if \(P\) is injective on \(\Cz(M)\) and every \(D\in\Cz(M)'\) with \(PD\in\Cont^\infty(M)\) is smooth.
\end{corollary}

\begin{proof}
Since \(A=\Lambda^{-2r}P\), this follows from \cref{prop:hypoelliptic} and \cref{lem:reduction:linear} and~\itemref{lem:reduction:smooth}.
\end{proof}

\begin{corollary}[Minimizers]\label[corollary]{cor:operators-min}
Let \(\upvarphi_P\ge0\). Then \(P(\Cz(M))=\Cz(M)\) if and only if, for every smoothing perturbation \(N\) on the mean-zero scale of order \(r\), the functional \(\upvarphi_P+N\) attains its infimum over \(\spE_0\) at a point of \(\Cz(M)\).
\end{corollary}

\begin{proof}
This follows from \cref{thm:min}, because \(P(\Cz(M))=\Cz(M)\) means that \(A(\spE)=\spE\).
\end{proof}

Let \(\upvarphi_P\ge0\), as in \cref{cor:operators-min}. If \(P(\Cz(M))=\Cz(M)\), then \(\upvarphi_P+N\) is bounded below for every smoothing perturbation \(N\), because it attains its infimum. Conversely, by \cref{thm:min}, it suffices to require in \cref{cor:operators-min} that \(\upvarphi_P+N\) attains its infimum at a point of \(\Cz(M)\) for those \(N\) for which \(\upvarphi_P+N\) is bounded below. The same holds for \cref{thm:actions,cor:flows:cohomfree}.

For \(\upvarphi_P\ge0\), \cref{cor:several} also applies to \cref{eq:flows-nl}. If \(P(\Cz(M))=\Cz(M)\) and \(K\) has infinite rank, then, with \(h(x,s)=-\lambda\arctan s\), the number of solutions \(u\in\Cz(M)\) of the equation \(Pu=\lambda\Kt\arctan(Ku)\) tends to infinity as \(\lambda\to\infty\).

\subsection{Periodic solutions of wave equations}\label[subsection]{sec:torus}

On \(\T^n\) we always use the normalized Lebesgue measure. Let \(p\) be a real polynomial on \(\R^n\) with \(p(-\eta)=p(\eta)\), and let \(P\) be the differential operator on \(\T^n\) with symbol \(p\), so that \(P\ee^{\ii\eta\cdot y}=p(\eta)\ee^{\ii\eta\cdot y}\) for \(\eta\in\Z^n\). In a real Fourier basis, \(\upvarphi_P\) is a diagonal functional with the coefficients \(p(\eta)(1+\abs{\eta}^2)^{-r}\), \(\eta\in\Z^n\setminus\set{0}\). By \cref{cor:diag}, GPS holds if and only if there are \(c>0\) and \(q\in\N\) with
\begin{equation}\label{eq:symbol}
\abs{p(\eta)}\ge c\abs{\eta}^{-q}\qquad(\eta\in\Z^n\setminus\set{0}),
\end{equation}
and by \cref{thm:smooth} this is equivalent to the solvability of \cref{eq:flows-nl} in \(\Cz(\T^n)\) for all \(F\in\Cz(\T^n)\), for one admissible pair \((K,h)\) or, equivalently, for every admissible pair. For \(h=0\) this is classical; for \(n=2\) compare Greenfield and Wallach~\cite{GW}.

\begin{example}[Wave and Klein--Gordon Equations]\label[example]{ex:wave}
Let \(n=2\), \(\omega>0\), \(m\in\R\) and \(p(\eta)=\eta_1^2-\omega^2\eta_2^2+m\). If \(u\) solves \cref{eq:flows-nl}, then \(v(x,t)=u(x,\omega t)\) is a solution of
\[
v_{tt}-v_{xx}+mv+\mc{K}(v)=F(x,\omega t)
\]
that is \(2\pi\)-periodic in \(x\) and \(2\pi/\omega\)-periodic in \(t\), where \(\mc{K}(v)(x,t)=\bigl(\Kt h(\cdot,Ku)\bigr)(x,\omega t)\) is a nonlinear term that is smoothing in \(x\) and \(t\).

\begin{statements}
\item\label{ex:wave:wave} \emph{Wave equation, \(m=0\).} Condition \cref{eq:symbol} holds if and only if \(\omega\) is irrational and not a Liouville number, that is, if and only if there are \(c>0\) and \(q\in\N\) with
\begin{equation}\label{eq:dioph}
\abs{\eta_1+\omega\eta_2}\ge c\abs{\eta}^{-q}\qquad(\eta\in\Z^2\setminus\set{0}).
\end{equation}
Indeed, \(p(\eta)=ab\) with \(a=\eta_1-\omega\eta_2\) and \(b=\eta_1+\omega\eta_2\). If \cref{eq:dioph} holds, then the same bound holds for \(-\omega\), and \(\max(\abs{a},\abs{b})\ge\min(1,\omega)\abs{\eta}/\sqrt2\), so \(\abs{ab}\ge c'\abs{\eta}^{1-q}\). Conversely, \(\abs{a}\le(1+\omega)\abs{\eta}\), so a lower bound for \(\abs{ab}\) gives \cref{eq:dioph}. Hence, if \(\omega\) is rational or a Liouville number, then for every admissible pair there is \(F\in\Cz(\T^2)\) for which the nonlinear equation has no solution \(u\in\Cz(\T^2)\).

\item\label{ex:wave:kg} \emph{Klein--Gordon equation.} For every \(\omega>0\), condition \cref{eq:symbol} holds for almost every \(m\in\R\). Indeed, for \(\delta>0\), the set of all \(m\) with \(\abs{p(\eta)}<\delta\abs{\eta}^{-3}\) for some \(\eta\in\Z^2\setminus\set{0}\) has measure at most \(2\delta\sum_{\eta\ne0}\abs{\eta}^{-3}\), and this tends to \(0\) as \(\delta\to0\).
\end{statements}
\end{example}

For the linear equations, that is, for \(h=0\), the conditions in \cref{ex:wave} are known. Bergamasco and Zani~\cite[Theorem~1 and p.~303]{BZ94} proved that the wave operator on \(\T^2\) is globally hypoelliptic, that is, every distribution \(D\) with \(PD\in\Cont^\infty(\T^2)\) is smooth, if and only if \(\omega\) is neither rational nor a Liouville number. They also proved that, for every differential operator \(Q\) with constant coefficients on \(\T^2\), the operator \(Q-\lambda\) is globally hypoelliptic for almost every \(\lambda\in\R\)~\cite[Theorem~3]{BZ94}. We apply this to the wave operator \(Q\) and to \(\lambda=-m\). By the criterion of Greenfield and Wallach~\cite{GW}, an operator with constant coefficients is globally hypoelliptic if and only if its symbol satisfies the bound in \cref{eq:symbol} for all large \(\abs{\eta}\). For \(m=0\) and irrational \(\omega\) the symbol \(p\) has no zeros in \(\Z^2\setminus\set{0}\), and for every \(\omega\) it has zeros there only for countably many \(m\). Hence the results of~\cite{BZ94} imply the conditions in both parts of \cref{ex:wave}. The proof in \cref{ex:wave:kg} gives in addition the exponent \(q=3\) in \cref{eq:symbol}.

The functional \(\upvarphi_P\) in \cref{ex:wave} is unbounded above and below, so its critical points cannot be found by minimization. The nonlinear term is nonlocal in space and time. For equations with local nonlinearities, when the ratio of the period to the length of the interval is irrational, see McKenna~\cite{McK85}.

\subsection{The orbitwise Laplacian}\label[subsection]{sec:actions}

Let \(M\) and \(\mu\) be as in \cref{sec:operators}, and let \(\alpha\) be a smooth action of \(\R^d\), \(d\in\N\), on \(M\) that preserves \(\mu\) and is generated by the commuting vector fields \(X_1,\dots,X_d\). Let \(U(t)u=u\circ\alpha(t)\) for \(t\in\R^d\). Then \(X_iU(t)u=U(t)X_iu=\partial_{t_i}U(t)u\) for \(u\in\Cont^\infty(M)\). Since \(\mu\) is invariant, the operators \(U(t)\) are unitary on \(\Leb^2(M)=\Leb^2(M,\mu)\), and the \(X_i\) are skew-symmetric. For a polynomial \(p\) in \(d\) variables let \(p(X)=p(X_1,\dots,X_d)\); for a distribution \(D\) we define \(p(X)D\) by \((p(X)D)(u)=D(p(-X)u)\). The \emph{orbitwise Laplacian} \(L=-\sum_iX_i^2\) is formally self-adjoint, and \(L1=0\). For \(u\in\Cont^\infty(M)\) we have \(\int_M(Lu)u\dd\mu=\sum_i\norm{X_iu}_0^2\). Hence the functional \(\upvarphi_\alpha=\upvarphi_L\) in \cref{eq:phiP}, with \(r=1\), is given by
\[
\upvarphi_\alpha(u)=\frac12\sum_{i=1}^d\int_M\abs{X_iu}^2\dd\mu .
\]
By the same identity, \(L\) is injective on \(\Cz(M)\) if and only if every \(\alpha\)-invariant function in \(\Cont^\infty(M)\) is constant.
We say that GPS holds for \(\alpha\) if \(\upvarphi_\alpha\) satisfies GPS.
The operator \(L\) is \emph{globally hypoelliptic} if every distribution \(D\) with \(LD\in\Cont^\infty(M)\) is smooth.

For \(P=L\) and \(r=1\), \cref{thm:distributional} gives the following result.

\begin{corollary}[GPS for Actions]\label[corollary]{cor:actions}
The functional \(\upvarphi_\alpha\) satisfies GPS if and only if \(L\) is injective on \(\Cz(M)\) and \(L(\Cz(M))\) is closed. In this case, for every admissible pair \((K,h)\) and every distribution \(F\) with \(F(1)=0\), the equation \(LD+\Kt h(\cdot,KD)=F\) has a distributional solution \(D\).
\end{corollary}

The existence of smooth minimizers is related to global hypoellipticity. We first show that global hypoellipticity implies that \(L\) is injective on \(\Cz(M)\).

\begin{lemma}\label[lemma]{lem:invariant}
	If \(L\) is globally hypoelliptic, then every \(\alpha\)-invariant function in \(\Cont^\infty(M)\) is constant.
\end{lemma}

\begin{proof}
	Suppose that there is a nonconstant \(\alpha\)-invariant function \(v\in\Cont^\infty(M)\). We construct a distribution \(w\) that satisfies \(Lw=0\) and is not smooth. There is a point \(x_0\in M\) with \(\dd v(x_0)\ne0\); otherwise \(v\) would be locally constant, and hence constant, because \(M\) is connected. Let \(c=v(x_0)\) and \(w=\abs{v-c}\). The function \(w\) is continuous, and it is \(\alpha\)-invariant, because \(v\) is \(\alpha\)-invariant. We identify \(w\) with the distribution \(u\mapsto\int_Mwu\dd\mu\).
	
	The distribution \(w\) is not smooth. Indeed, the function \(v-c\) vanishes at \(x_0\), and its differential at \(x_0\) is not zero. By the inverse function theorem there are local coordinates \((y_1,\dots,y_n)\) of \(M\) at \(x_0\), \(n=\dim M\), with \(y_1=v-c\). In these coordinates \(w=\abs{y_1}\), so the function \(w\) is not differentiable at \(x_0\). If the distribution \(w\) were smooth, there would be a function \(g\in\Cont^\infty(M)\) with \(\int_Mwu\dd\mu=\int_Mgu\dd\mu\) for all \(u\in\Cont^\infty(M)\). Since \(w\) and \(g\) are continuous and \(\mu\) has a positive density, this would imply \(w=g\), a contradiction.
	
	It remains to show that \(Lw=0\). We first show that
	\[
	\int_Mw\,X_iu\dd\mu=0\qquad(u\in\Cont^\infty(M),\ 1\le i\le d).
	\]
	Let \(u\in\Cont^\infty(M)\). Since \(w\) is \(\alpha\)-invariant, \(w\,U(t)u=U(t)(wu)\), and since \(\mu\) is \(\alpha\)-invariant,
	\[
	\int_Mw\,U(t)u\dd\mu=\int_MU(t)(wu)\dd\mu=\int_Mwu\dd\mu\qquad(t\in\R^d).
	\]
	The right-hand side does not depend on \(t\). The function \((t,x)\mapsto(U(t)u)(x)=u(\alpha(t)x)\) is smooth and \(M\) is compact, so we may differentiate the left-hand side under the integral sign. Since \(\partial_{t_i}U(t)u=U(t)X_iu\), its derivative with respect to \(t_i\) at \(t=0\) is \(\int_Mw\,X_iu\dd\mu\). Hence this integral is zero. With \(X_iu\) in place of \(u\) we obtain
	\[
	(Lw)(u)=\int_Mw\,Lu\dd\mu=-\sum_{i=1}^d\int_Mw\,X_i(X_iu)\dd\mu=0\qquad(u\in\Cont^\infty(M)),
	\]
	that is, \(Lw=0\). Thus \(Lw\in\Cont^\infty(M)\), but the distribution \(w\) is not smooth. Hence \(L\) is not globally hypoelliptic.
\end{proof}

\begin{proposition}[Global Hypoellipticity and GPS]\label[proposition]{prop:actions}
	The operator \(L\) is globally hypoelliptic if and only if \(L(\Cz(M))=\Cz(M)\). This is the case if and only if \(\upvarphi_\alpha\) satisfies GPS and every distribution \(D\) with \(LD=0\) is a multiple of \(\mu\).
\end{proposition}

\begin{proof}
	We use the mean-zero scale of order \(1\). Thus \(\spE=\Cz(M)\), \(A=\Lambda^{-2}L\), and \(\spE'\) is the space of all distributions \(D\) on \(M\) with \(D(1)=0\).
	
	 The distribution \(\mu\), that is, \(u\mapsto\int_Mu\dd\mu\), is given by the constant function \(1\). Hence it is smooth, and \(\mu(1)=1\). Moreover, \(L\mu=0\), because \((L\mu)(u)=\int_MLu\dd\mu=\int_Mu\,L1\dd\mu=0\) for \(u\in\Cont^\infty(M)\). For a distribution \(D\) on \(M\) let \(D_0=D-D(1)\mu\). Then \(D_0(1)=0\), that is, \(D_0\in\spE'\), and \(LD_0=LD\). Since \(D(1)\mu\) is smooth, \(D_0\) is smooth if and only if \(D\) is smooth.
	
	 We claim that \(L\) is globally hypoelliptic if and only if every \(D\in\spE'\) with \(LD\in\Cont^\infty(M)\) is smooth. The condition is necessary by the definition of global hypoellipticity. Conversely, suppose that it holds, and let \(D\) be a distribution on \(M\) with \(LD\in\Cont^\infty(M)\). Then \(D_0\in\spE'\) and \(LD_0=LD\in\Cont^\infty(M)\). Hence \(D_0\) is smooth, and therefore \(D\) is smooth. This proves the claim.
	
	By this claim and \cref{cor:operators-regular} with \(P=L\), we have \(L(\Cz(M))=\Cz(M)\) if and only if \(L\) is globally hypoelliptic and injective on \(\Cz(M)\). It remains to show that global hypoellipticity implies injectivity. Let \(L\) be globally hypoelliptic, and let \(u\in\Cz(M)\) with \(Lu=0\). Then
	\[
	\sum_{i=1}^d\norm{X_iu}_0^2=\int_M(Lu)u\dd\mu=0,
	\]
	so \(X_iu=0\) for all \(i\). Hence \(\partial_{t_i}U(t)u=U(t)X_iu=0\) for all \(i\) and all \(t\in\R^d\), and therefore \(U(t)u=U(0)u=u\) for all \(t\). Thus \(u\) is \(\alpha\)-invariant. By \cref{lem:invariant}, \(u\) is constant, and \(u=0\), because \(\int_Mu\dd\mu=0\). This proves the first assertion.
	
 Since \(\Lambda^{-2}\) is an automorphism of \(\Cz(M)\), we have \(L(\Cz(M))=\Cz(M)\) if and only if \(A(\spE)=\spE\). By \cref{prop:regular}, this is the case if and only if \(\upvarphi_\alpha\) satisfies GPS and \(A\) is injective on \(\spE'\). It remains to show that \(A\) is injective on \(\spE'\) if and only if every distribution \(D\) with \(LD=0\) is a multiple of \(\mu\).
	
	\Cref{lem:reduction} with \(P=L\) and \(r=1\) assigns to every \(D\in\spE'\) a functional \(v\in\spE'\). The map \(D\mapsto v\) is linear and bijective from \(\spE'\) onto \(\spE'\), and \(Av=LD\) by \cref{lem:reduction:linear}. Hence \(A\) is injective on \(\spE'\) if and only if \(0\) is the only element \(D\) of \(\spE'\) with \(LD=0\).
	
	Suppose that this is the case, and let \(D\) be a distribution on \(M\) with \(LD=0\). Then \(D_0\in\spE'\) and \(LD_0=LD=0\). Hence \(D_0=0\), that is, \(D=D(1)\mu\). Conversely, suppose that every distribution \(D\) with \(LD=0\) is a multiple of \(\mu\), and let \(D\in\spE'\) with \(LD=0\). Then \(D=c\mu\) with \(c\in\R\), and \(c=c\mu(1)=D(1)=0\). Hence \(D=0\). This proves the second assertion.
\end{proof}

The first assertion is known; compare Sandfeldt~\cite[Theorem~3.2]{San24}. That global hypoellipticity implies closed range is a general fact for linear differential operators on compact oriented manifolds~\cite[Theorem~3.5]{AFR22}. The new point is the relation to the functionals \(\upvarphi_\alpha+N\).

\begin{theorem}[Global Hypoellipticity and Minimizers]\label{thm:actions}
The operator \(L\) is globally hypoelliptic if and only if, for every smoothing perturbation \(N\) on the mean-zero scale of order \(1\), the functional \(\upvarphi_\alpha+N\) attains its infimum over \(\spE_0\) at a point of \(\Cz(M)\).
\end{theorem}

\begin{proof}
Since \(\upvarphi_\alpha\ge0\), this follows from \cref{prop:actions} and \cref{cor:operators-min}.
\end{proof}

\subsection{Flows}\label[subsection]{sec:flows}

Let \(d=1\) and \(X=X_1\), so that \(L=-X^2\). We write \(\upvarphi_X=\upvarphi_\alpha\). A distribution \(D\) is \emph{\(X\)-invariant} if \(XD=0\), that is, if \(D\) vanishes on \(X(\Cont^\infty(M))\). The vector field \(X\) is \emph{stable} if \(X(\Cont^\infty(M))\) is closed in \(\Cont^\infty(M)\), and \emph{cohomology-free} if for every \(f\in\Cont^\infty(M)\) there are \(u\in\Cont^\infty(M)\) and a constant \(a\) with \(Xu=f-a\); see~\cite{Kat03,For08}.

\begin{corollary}[Flows]\label[corollary]{cor:flows}
\begin{statements}
\item\label{cor:flows:gps} The functional \(\upvarphi_X\) satisfies GPS if and only if \(X\) is stable and every \(v\in\Cont^\infty(M)\) with \(Xv=0\) is constant. In this case, \(f\in\Cont^\infty(M)\) belongs to \(X(\Cont^\infty(M))\) if and only if \(D(f)=0\) for every \(X\)-invariant distribution \(D\), and for every distribution \(F\) with \(F(1)=0\) the equation \(XD=F\) has a distributional solution \(D\).
\item\label{cor:flows:cohomfree} The vector field \(X\) is cohomology-free if and only if, for every smoothing perturbation \(N\), the functional \(\upvarphi_X+N\) attains its infimum over \(\spE_0\) at a point of \(\Cz(M)\).
\item\label{cor:flows:timechange} Let \(X'\) be a vector field on a closed connected manifold \(M'\) that preserves a smooth probability volume, and let \(\Phi\colon M\to M'\) be a diffeomorphism with \(\Phi_*X=\tau X'\), where \(\tau\in\Cont^\infty(M')\) has no zeros. Then \(\upvarphi_X\) satisfies GPS if and only if \(\upvarphi_{X'}\) satisfies GPS.
\end{statements}
\end{corollary}

\begin{proof}
\itemref{cor:flows:gps} By \cref{cor:actions,lem:range}, GPS means that for every \(k\) there are \(l\) and \(C\) with \(\norm{u}_k\le C\norm{X^2u}_l\) for \(u\in\Cz(M)\). This is equivalent to the same condition with \(X\) in place of \(X^2\): one implication holds because \(\norm{X^2u}_l\le C\norm{Xu}_{l+1}\), and the other because \(X\) maps \(\Cz(M)\) into itself, so that the estimate for \(X\) can be applied to \(u\) and to \(Xu\). By \cref{lem:range}, the condition for \(X\) means that \(X\) is injective on \(\Cz(M)\) and that \(X(\Cz(M))=X(\Cont^\infty(M))\) is closed. The criterion for \(f\) follows from the Hahn--Banach theorem, and the last assertion from \cref{lem:range}, applied to \(-X\).

\itemref{cor:flows:cohomfree} Since \(\int_MXu\dd\mu=0\), the vector field \(X\) is cohomology-free if and only if \(X(\Cz(M))=\Cz(M)\), and this is equivalent to \(X^2(\Cz(M))=\Cz(M)\). Hence \itemref{cor:flows:cohomfree} follows from \cref{cor:operators-min} with \(P=L\).

\itemref{cor:flows:timechange} The conditions in \itemref{cor:flows:gps} do not depend on the invariant volume and are invariant under diffeomorphisms. Multiplication by \(\tau\) is an automorphism of \(\Cont^\infty(M')\) that maps the range of \(X'\) onto the range of \(\tau X'\), and both fields have the same first integrals.
\end{proof}

By \cref{cor:flows:timechange}, GPS for flows depends only on the orbits and not on the speed.

\begin{example}\label[example]{ex:flows}
\begin{statements}
\item\label{ex:flows:linear} \emph{Linear flows on tori.} Let \(M=\T^n\) and \(X=\sum_iv_i\partial_i\) with \(v\in\R^n\). The vector \(v\) and the constant vector field \(X\) are called \emph{Diophantine} if there are \(c>0\) and \(q\in\N\) with \(\abs{v\cdot\eta}\ge c\abs{\eta}^{-q}\) for all \(\eta\in\Z^n\setminus\set{0}\). By \cref{eq:symbol} with \(p(\eta)=(v\cdot\eta)^2\), GPS holds if and only if \(X\) is Diophantine.

\item\label{ex:flows:anosov} \emph{Anosov flows.} Let \(X\) generate an Anosov flow that preserves \(\mu\), for example the geodesic flow on the unit tangent bundle of a closed manifold of negative curvature. The flow is ergodic~\cite{Ano67}, so every continuous first integral is constant. By the theorem of Livsic in the smooth version of de la Llave, Marco and Moriy\'on~\cite[Theorem~2.1]{LMM86}, a function \(f\in\Cont^\infty(M)\) belongs to \(X(\Cont^\infty(M))\) if and only if its integral over every periodic orbit vanishes. Hence \(X\) is stable, and GPS holds. However, \(X\) is not cohomology-free, so some functional \(\upvarphi_X+N\) has no smooth minimizer. Explicitly, choose \(w\in\Cz(M)\) whose integral over some periodic orbit is not \(0\), and let \(N(u)=\int_M(Xw)u\dd\mu\). Then
\[
\upvarphi_X(u)+N(u)=\tfrac12\int_M\abs{Xu-w}^2\dd\mu-\tfrac12\int_Mw^2\dd\mu .
\]
By ergodicity the functions \(Xu\), \(u\in\Cz(M)\), are dense in the space of functions in \(\Leb^2(M)\) with mean zero, so the infimum is \(-\frac12\int_Mw^2\dd\mu\). A smooth minimizer would satisfy \(Xu=w\), which is impossible.

\item\label{ex:flows:horocycle} \emph{Horocycle flows.} Let \(X\) generate the horocycle flow on the unit tangent bundle of a compact hyperbolic surface. The flow is uniquely ergodic~\cite{Fur73}, so every continuous first integral is constant, and Flaminio and Forni~\cite[Theorem~1.2]{FF03} proved that \(f\in\Cont^\infty(M)\) belongs to \(X(\Cont^\infty(M))\) if and only if \(D(f)=0\) for every \(X\)-invariant distribution \(D\). Hence \(X\) is stable, and GPS holds. There are invariant distributions that are not multiples of \(\mu\), so \(X\) is not cohomology-free. For further stable flows see~\cite{FFR}.
\end{statements}
\end{example}

Katok conjectured that every cohomology-free vector field on a closed connected manifold is smoothly conjugate to a constant Diophantine vector field on a torus~\cite{Hur85,Kat03}. This is equivalent to a conjecture of Greenfield and Wallach~\cite{GW73} on globally hypoelliptic vector fields; see Forni~\cite{For08}. Sandfeldt~\cite[Theorem~A]{San24} proved the latter on compact nilmanifolds. For orientable manifolds, both conjectures are known in dimension at most three~\cite{GW73,For08,Koc09}; in higher dimension they are open in general. Every cohomology-free vector field on a closed connected orientable manifold preserves a smooth volume~\cite[Proposition~2.4]{For08}.

\begin{corollary}\label[corollary]{cor:katok}
	For orientable manifolds, Katok's conjecture is equivalent to the following statement: if \(X\) is a volume-preserving vector field on a closed connected orientable manifold, and if \(\upvarphi_X+N\) attains its infimum over \(\spE_0\) at a smooth function for every smoothing perturbation \(N\), then \(X\) is smoothly conjugate to a constant Diophantine vector field on a torus.
\end{corollary}

\begin{proof}
 Let \(X\) be a vector field on a closed connected orientable manifold \(M\). We show that \(X\) is cohomology-free if and only if it satisfies the hypotheses of the statement. Since the statement and Katok's conjecture have the same conclusion, this proves the corollary.
	
	Let \(X\) be cohomology-free. By~\cite[Proposition~2.4]{For08}, \(X\) preserves a smooth volume. After multiplication by a constant we may assume that this is a probability volume \(\mu\). Hence \(\upvarphi_X\) is defined, and by \cref{cor:flows:cohomfree}, for every smoothing perturbation \(N\), the functional \(\upvarphi_X+N\) attains its infimum over \(\spE_0\) at a point of \(\Cz(M)\), that is, at a smooth function. Conversely, let \(X\) preserve a smooth volume, which we again normalize to a probability volume \(\mu\), and suppose that \(\upvarphi_X+N\) attains its infimum over \(\spE_0\) at a smooth function for every smoothing perturbation \(N\). All functions in \(\spE_0\) have mean zero, so these minimizers belong to \(\Cz(M)\). By \cref{cor:flows:cohomfree}, \(X\) is cohomology-free.
\end{proof}

\begin{remark}\label[remark]{rem:diffeo}
Let \(\Phi\) be a diffeomorphism of \(M\) that preserves \(\mu\), and let \(Uu=u\circ\Phi\). On the mean-zero scale of order \(0\), the functional \(\upvarphi_\Phi(u)=\frac12\int_M\abs{u\circ\Phi-u}^2\dd\mu\) is the quadratic functional of the operator \[A=2-U-U^{-1}=-U^{-1}(U-1)^2,\] and \(U\) is an automorphism of \(\Cz(M)\). As in the proof of \cref{cor:flows}, \(\upvarphi_\Phi\) satisfies GPS if and only if \(U-1\) is injective and has closed range on \(\Cz(M)\), and all functionals \(\upvarphi_\Phi+N\) have smooth minimizers if and only if \(\Phi\) is \emph{cohomology-free}, that is, \((U-1)(\Cz(M))=\Cz(M)\). There are many diffeomorphisms for which all invariant distributions are multiples of \(\mu\), but which are not cohomology-free; see Avila, Fayad and Kocsard~\cite{AFK15} and Karaliolios~\cite{Kar17}. By \cref{prop:regular}, \(\upvarphi_\Phi\) does not satisfy GPS for them.
\end{remark}

\subsection{Closed range on homogeneous spaces}\label[subsection]{sec:closed}

In the rest of this section, functions are complex-valued, and \(\inner{u,v}=\int_Mu\bar v\dd\mu\). Since \(L\) has real coefficients, the conditions on \(L\) in \cref{sec:actions} are the same for real and for complex functions.

Let \(G\) be a connected Lie group with Lie algebra \(\lgg\), let \(\Gamma\) be a cocompact lattice in \(G\), and let \(\mu\) be the invariant probability measure on \(M=\Gamma\backslash G\). The Lie algebra \(\lgg\) acts on \(\Cont^\infty(M)\) by \[(Yu)(x)=\dv{}{t}\big|_{t=0}u(x\exp tY),\] and this extends to the complexification \(\lgg_\C\). Let \(\la\subset\lgg\) be an abelian subalgebra with basis \(X_1,\dots,X_d\), and let
\[
\alpha(t)x=x\exp(t_1X_1+\dots+t_dX_d)\qquad(t\in\R^d).
\]
For these manifolds we choose a basis \((Y_i)\) of \(\lgg\) and put \(\Lambda=(1-\sum_iY_i^2)^{1/2}\); since \(G\) is unimodular, \(\sum_iY_i^2\) is symmetric, and it is elliptic, so the norms \(\norm{\cdot}_s\) are equivalent to those in \cref{sec:operators}.

Let \(\cH\) be a closed subspace of \(\Leb^2(M)\) that is orthogonal to the constants and invariant under right translations by \(G\), and let \(\cH^\infty=\cH\cap\Cont^\infty(M)\). The main case is \(\cH^\infty=\Cz(M)\). The elements of \(\lgg_\C\) map \(\cH^\infty\) into itself. The operators \(\Lambda^z\), \(z\in\C\), have the same property: the orthogonal projection \(\Pi\) onto \(\cH\) commutes with the right translations by \(G\), so it maps \(\Cont^\infty(M)\) into itself and commutes there with \(\Lambda^2\), hence with every \(\Lambda^z\). Since \(\inner{v,w}=\inner{v,\Pi w}\) for \(v\in\cH^\infty\), it also follows that \(\norm{v}_{-s}\) is the supremum of \(\abs{\inner{v,w}}\) over all \(w\in\cH^\infty\) with \(\norm{w}_s\le1\). We use two assumptions.

\begin{itemize}[leftmargin=3.2em]
\condition{SS}{cond:SS} There are a basis \((V_a)\) of \(\lgg_\C\) and linear forms \(\lambda_a\colon\la\to\C\) with \([X,V_a]=\lambda_a(X)V_a\) for all \(X\in\la\).
\condition{EM}{cond:EM} There are \(\delta>0\), \(m\in\N\) and \(C>0\) with
\[
\abs{\inner{U(t)v,w}}\le C\ee^{-\delta\abs{t}}\norm{v}_m\norm{w}_m\qquad(v,w\in\cH^\infty,\ t\in\R^d).
\]
\end{itemize}

Condition \itemref{cond:SS} means that the operators \(\operatorname{ad}X\colon Y\mapsto[X,Y]\), \(X\in\la\), have a common basis of eigenvectors in \(\lgg_\C\). Condition \itemref{cond:EM} is called \emph{exponential mixing}. The next proposition gives examples in which both conditions hold. We first recall the notions that it uses.

A Lie algebra is \emph{simple} if it is not abelian and has no ideals except \(\set{0}\) and itself, and it is \emph{semisimple} if it is a direct sum of simple ideals. A connected Lie group is called simple or semisimple if its Lie algebra has this property. Let \(G\) be semisimple with finite centre, and let \(\lgg=\bigoplus_i\lgg_i\) with simple ideals \(\lgg_i\). The connected subgroups \(G_i\) of \(G\) with the Lie algebras \(\lgg_i\) are called the \emph{simple factors} of \(G\). They are closed and normal, elements of different simple factors commute, and \(G\) is generated by its simple factors. One says that \(G\) has no compact factors if no \(G_i\) is compact.

A \emph{lattice} in \(G\) is a discrete subgroup \(\Gamma\) for which \(\Gamma\backslash G\) has a \(G\)-invariant probability measure, and it is \emph{cocompact} if \(\Gamma\backslash G\) is compact. Suppose that \(G\) has no compact factors. A lattice \(\Gamma\) in \(G\) is \emph{irreducible} if \(\Gamma G_i\) is dense in \(G\) for every \(i\). This agrees with~\cite[Definition~4.3.1]{Mor15}, because every closed normal subgroup of \(G\) that is not compact contains some \(G_i\). If \(G\) is simple, then every lattice in \(G\) is irreducible.

Let \(B(Y,Z)=\operatorname{tr}(\operatorname{ad}Y\operatorname{ad}Z)\) be the Killing form of \(\lgg\). A \emph{Cartan involution} is an automorphism \(\theta\) of \(\lgg\) with \(\theta^2=1\) for which \((Y,Z)\mapsto-B(Y,\theta Z)\) is an inner product on \(\lgg\). Every real semisimple Lie algebra has a Cartan involution; see~\cite[Chapter~VI]{Kna02}. Let \(\theta\) be a Cartan involution, and let \(\lgk\) and \(\lgp\) be its eigenspaces for the eigenvalues \(1\) and \(-1\). The decomposition \(\lgg=\lgk\oplus\lgp\) is called a \emph{Cartan decomposition}, and every maximal abelian subspace of \(\lgp\) is called a \emph{Cartan subspace} of \(\lgg\). All Cartan subspaces of \(\lgg\) have the same dimension, which is called the \emph{real rank} of \(G\). For \(X\in\lgp\) the operator \(\operatorname{ad}X\) is symmetric with respect to the inner product \(-B(Y,\theta Z)\). For example, let \(G=\mathrm{SL}(n,\R)\) with \(n\ge2\). Then \(\theta Y=-Y\transp\) is a Cartan involution, \(\lgk\) consists of the skew-symmetric matrices, \(\lgp\) consists of the symmetric matrices with trace \(0\), and the diagonal matrices with trace \(0\) form a Cartan subspace. Hence \(\mathrm{SL}(n,\R)\) has real rank \(n-1\).

Let \(\sigma\) be a unitary representation of a locally compact group \(H\), that is, a homomorphism from \(H\) into the group of unitary operators on a complex Hilbert space such that \(h\mapsto\sigma(h)v\) is continuous for every vector \(v\). One says that \(\sigma\) \emph{weakly contains the trivial representation} if for every compact set \(Q\subset H\) and every \(\eps>0\) there is a vector \(v\) with \(\norm{v}=1\) and \(\norm{\sigma(h)v-v}<\eps\) for all \(h\in Q\). Hence \(\sigma\) does not have this property if and only if there are a compact set \(Q\subset H\) and \(\eps>0\) with
\[
\max_{h\in Q}\,\norm{\sigma(h)v-v}\ge\eps\norm{v}\qquad\text{for all vectors }v.
\]
The group \(H\) has \emph{Kazhdan's property \textup{(T)}} if for every unitary representation \(\sigma\) of \(H\) that weakly contains the trivial representation there is a vector \(v\ne0\) with \(\sigma(h)v=v\) for all \(h\in H\); see~\cite[Section~1.2]{BHV08}. A connected simple Lie group with finite centre has property (T) if its real rank is at least two. For example, \(\mathrm{SL}(n,\R)\) has property (T) for \(n\ge3\), but not for \(n=2\); see~\cite[Section~13.2]{Mor15}.

In the next proposition, \(\sigma\) is the unitary representation of \(G\) on the Hilbert space \(\set{u\in\Leb^2(M):\int_Mu\dd\mu=0}\) given by \((\sigma(g)u)(x)=u(xg)\).

\begin{proposition}\label[proposition]{prop:em}
Let \(G\) be a connected semisimple Lie group with finite centre and without compact factors, let \(\Gamma\) be an irreducible cocompact lattice in \(G\), and let \(\la\) be contained in a Cartan subspace of \(\lgg\). Suppose that \(G\) is simple, or that every simple factor of \(G\) has Kazhdan's property \textup{(T)}, or, more generally, that for every simple factor \(G_i\) of \(G\) the restriction of \(\sigma\) to \(G_i\) does not weakly contain the trivial representation. Then \itemref{cond:SS} and \itemref{cond:EM} hold for \(\cH^\infty=\Cz(M)\).
\end{proposition}

\begin{proof}
Let \(\lgg=\lgk\oplus\lgp\) be a Cartan decomposition with \(\la\subset\lgp\), and let \(\theta\) be the corresponding Cartan involution. The operators \(\operatorname{ad}X\), \(X\in\la\), commute and are symmetric with respect to the inner product \(-B(Y,\theta Z)\), so \itemref{cond:SS} holds. The third condition on the representation follows from each of the first two. If all simple factors have property (T), it holds because the simple factors act ergodically on \(M\), as \(\Gamma\) is irreducible. For simple \(G\) see Bekka~\cite[Lemma~3]{Bek98}. Since \(M\) is compact, there is also a short direct proof in this case. If \(\sigma\) weakly contains the trivial representation, then there are unit vectors \(v_j\) with \(\sigma(h)v_j-v_j\to0\) uniformly for \(h\) in compact subsets of \(G\). Let \(f\ge0\) be a continuous function on \(G\) with compact support and \(\int_Gf(g)\dd g=1\). The operator \(\sigma(f)=\int_Gf(g)\sigma(g)\dd g\) is compact, because it has a continuous kernel on \(M\times M\), and \(\sigma(f)v_j-v_j\to0\). Hence a subsequence of \((v_j)\) converges to a unit vector \(v\) that is invariant under \(G\). Since \(G\) acts transitively on \(M\), the function \(v\) is constant, which is impossible, because its mean is zero.

Under the third condition, Kleinbock and Margulis~\cite[Theorem~3.4]{KM99} (see also~\cite[Corollary~2.4.4]{KM96}) proved that there are \(\beta>0\), \(l\in\N\) and \(C>0\) with
\[
\abs[\Big]{\int_Mv(xg)\,\overline{w(x)}\dd\mu(x)}\le C\ee^{-\beta\dist(e,g)}\norm{v}_{2l}\norm{w}_{2l}\qquad(v,w\in\Cz(M),\ g\in G),
\]
where \(\dist\) is a Riemannian distance on \(G\) that is invariant under translations by a maximal compact subgroup from both sides. Let \(K_0\) be the maximal compact subgroup with Lie algebra \(\lgk\). We choose the left-invariant metric given by an inner product on \(\lgg\) that is invariant under \(\operatorname{Ad}(K_0)\) and satisfies \(\lgk\perp\lgp\). The projection \(G\to G/K_0\) does not increase distances if \(G/K_0\) carries the corresponding symmetric metric, and for \(X\in\lgp\) the distance from \(eK_0\) to \(\exp(X)K_0\) is \(\abs{X}\). Hence \(\dist(e,\exp X)\ge\abs{X}\) for \(X\in\la\), and this gives \itemref{cond:EM}.
\end{proof}

If \(\la\) is a Cartan subspace, then \(\alpha\) is the \emph{Weyl chamber flow} on \(\Gamma\backslash G\). For \(G=\mathrm{PSL}(2,\R)\) and torsion-free \(\Gamma\) it is the geodesic flow of a compact hyperbolic surface.

\begin{theorem}[Closed Range]\label{thm:closed}
Let \itemref{cond:SS} and \itemref{cond:EM} hold, and let \(p\ne0\) be a polynomial in \(d\) variables with complex coefficients. Then for every \(k\in\N_0\) and \(s\in(0,1]\) there is \(C>0\) with
\begin{equation}\label{eq:closed}
\norm{u}_{k-s}\le C\norm{p(X)u}_{k+s}\qquad(u\in\cH^\infty).
\end{equation}
If \(\cH^\infty=\Cz(M)\), then \(p(X)\) is injective and has closed range on \(\Cz(M)\).
\end{theorem}

The last assertion follows from \cref{eq:closed} and \cref{lem:range}. The proof of \cref{eq:closed} has two parts. In \cref{sec:key} we prove the case \(k=0\), with a constant that does not change if the variables of \(p\) are shifted by complex numbers. In \cref{sec:proofclosed} we apply this to the derivatives \(V_a^ku\).

\subsection{The key estimate}\label[subsection]{sec:key}

The following inequality is a form of an inequality of Malgrange~\cite{Mal56}. We include the short proof.

\begin{lemma}\label[lemma]{lem:malgrange}
Let \(p(z)=c_qz^q+\dots+c_0\) be a polynomial, \(\rho>0\), and let \(h\) be holomorphic in a neighbourhood of the disc \(\abs{z}\le \rho\). Then
\[
\abs{c_q}\,\rho^q\,\abs{h(0)}\le\frac1{2\pi}\int_0^{2\pi}\abs{h(\rho\ee^{\ii\vartheta})p(\rho\ee^{\ii\vartheta})}\dd\vartheta .
\]
\end{lemma}

\begin{proof}
The function \(p^*(z)=(z/\rho)^q\,\overline{p(\rho^2/\bar z)}\) is a polynomial with \(p^*(0)=\bar c_q \rho^q\), and \(\abs{p^*}=\abs{p}\) on the circle \(\abs{z}=\rho\). The assertion is the mean value inequality for \(hp^*\).
\end{proof}

For \(v,w\in\cH^\infty\) let \(H_{v,w}(t)=\inner{U(t)v,w}\), and let
\[
\widehat H_{v,w}(\eta)=\int_{\R^d}H_{v,w}(t)\,\ee^{-\ii t\cdot\eta}\dd t .
\]
Since \(\partial^\beta H_{v,w}=H_{X^\beta v,w}\), where \(X^\beta=X_1^{\beta_1}\cdots X_d^{\beta_d}\) for \(\beta\in\N_0^d\), condition \itemref{cond:EM} shows that \(\widehat H_{v,w}\) is holomorphic in the tube \(\set{\eta\in\C^d:\abs{\operatorname{Im}\eta}<\delta}\) and decreases rapidly as \(\abs{\operatorname{Re}\eta}\to\infty\), uniformly for \(\abs{\operatorname{Im}\eta}\le\delta'<\delta\).

\begin{lemma}\label[lemma]{lem:interp}
Let \itemref{cond:EM} hold, let \(\delta'=\delta/2\) and \(m'=m+d+1\). There is \(C>0\) such that for all \(v,w\in\cH^\infty\), all \(\theta\in[0,1]\) and all unit vectors \(e\in\R^d\)
\[
\int_{\R^d}\abs{\widehat H_{v,w}(\eta+\ii\theta\delta'e)}\dd\eta\le C\norm{v}_{m'\theta}\norm{w}_{m'\theta}.
\]
\end{lemma}

\begin{proof}
Let \(v,w\in\cH^\infty\). We first consider \(\theta=0\) and use the spectral theorem for unitary representations of \(\R^d\). For \(d=1\) this is Stone's theorem, and the general case is due to Naimark, Ambrose and Godement; see~\cite[Section~D.3]{BHV08}, where it is stated for all locally compact abelian groups. It states the following. Let \(t\mapsto U(t)\) be a homomorphism from \(\R^d\) into the group of unitary operators on a complex Hilbert space, and let \(t\mapsto U(t)u\) be continuous for every vector \(u\). Then there is a unique projection-valued measure \(E\) on the Borel sets of \(\R^d\) with
\[
U(t)=\int_{\R^d}\ee^{\ii t\cdot\eta}\dd E(\eta)\qquad(t\in\R^d).
\]
The operators \(U(t)\) on \(\cH\) satisfy these assumptions. Indeed, \(U(t)\) is the right translation by \(\exp(t_1X_1+\dots+t_dX_d)\), so it maps \(\cH\) onto itself, and \(U(s+t)=U(s)U(t)\) because \(\la\) is abelian. If \(u\) is a continuous function on \(M\), then \(U(t)u\to U(t_0)u\) uniformly on \(M\) as \(t\to t_0\). Since the continuous functions are dense in \(\Leb^2(M)\) and the operators \(U(t)\) are unitary, the map \(t\mapsto U(t)u\) is continuous for every \(u\in\cH\).

Let \(\nu(B)=\inner{E(B)v,w}\) for Borel sets \(B\subset\R^d\). Then \(\nu\) is a complex measure, and
\[
H_{v,w}(t)=\inner{U(t)v,w}=\int_{\R^d}\ee^{\ii t\cdot\eta}\dd\nu(\eta)\qquad(t\in\R^d).
\]
By \itemref{cond:EM} the function \(H_{v,w}\) is integrable, and \(\widehat H_{v,w}\) is integrable on \(\R^d\) because it decreases rapidly. Hence the Fourier inversion formula gives
\[
H_{v,w}(t)=(2\pi)^{-d}\int_{\R^d}\ee^{\ii t\cdot\eta}\,\widehat H_{v,w}(\eta)\dd\eta\qquad(t\in\R^d).
\]
A finite complex measure on \(\R^d\) is determined by its Fourier transform. Therefore \(\nu\) has the density \((2\pi)^{-d}\widehat H_{v,w}\) with respect to the Lebesgue measure, and
\[
\int_{\R^d}\abs{\widehat H_{v,w}(\eta)}\dd\eta=(2\pi)^d\abs{\nu}(\R^d),
\]
where \(\abs{\nu}\) is the total variation of \(\nu\). If \(B_1,\dots,B_n\) are disjoint Borel sets, then the projections \(E(B_j)\) have mutually orthogonal ranges, and the Cauchy--Schwarz inequality gives
\[
\sum_{j=1}^n\abs{\nu(B_j)}=\sum_{j=1}^n\abs{\inner{E(B_j)v,E(B_j)w}}\le\Bigl(\sum_{j=1}^n\norm{E(B_j)v}_0^2\Bigr)^{1/2}\Bigl(\sum_{j=1}^n\norm{E(B_j)w}_0^2\Bigr)^{1/2}\le\norm{v}_0\norm{w}_0 .
\]
Hence \(\abs{\nu}(\R^d)\le\norm{v}_0\norm{w}_0\), and the assertion holds for \(\theta=0\) with \(C=(2\pi)^d\).

Next, let \(0\le x\le1\) and \(F(t)=\ee^{\delta'xe\cdot t}H_{v,w}(t)\). By the definition of \(\widehat H_{v,w}\),
\[
\widehat H_{v,w}(\eta+\ii\delta'xe)=\int_{\R^d}F(t)\,\ee^{-\ii t\cdot\eta}\dd t\qquad(\eta\in\R^d).
\]
Since \(\partial^\beta H_{v,w}=H_{X^\beta v,w}\) and \(\norm{X^\beta v}_m\le C\norm{v}_{m+\abs{\beta}}\), condition \itemref{cond:EM} shows that the derivatives of \(F\) of order at most \(d+1\) are bounded by \(C\ee^{(\delta'-\delta)\abs{t}}\norm{v}_{m'}\norm{w}_{m'}\). These bounds are integrable because \(\delta'<\delta\). Integration by parts gives
\[
\abs{\widehat H_{v,w}(\eta+\ii\delta'xe)}\le C(1+\abs{\eta})^{-d-1}\norm{v}_{m'}\norm{w}_{m'}\qquad(\eta\in\R^d),
\]
where \(C\) does not depend on \(x\), \(e\), \(v\) or \(w\). For \(x=1\) we integrate over \(\eta\in\R^d\) and obtain the assertion for \(\theta=1\).

Finally, let \(0<\theta<1\). We interpolate between the two cases by the Hadamard three lines theorem. Let \(v_0=\Lambda^{m'\theta}v\) and \(w_0=\Lambda^{m'\theta}w\), and for \(0\le\operatorname{Re}z\le1\) let \(v_z=\Lambda^{-m'z}v_0\) and \(w_z=\Lambda^{-m'\bar z}w_0\). These functions belong to \(\cH^\infty\), and \(v_\theta=v\) and \(w_\theta=w\). Let \(b\colon\R^d\to\C\) be measurable with \(\abs{b}\le1\), and let
\[
\Phi(z)=\int_{\R^d}b(\eta)\,\widehat H_{v_z,w_z}(\eta+\ii\delta'ze)\dd\eta\qquad(0\le\operatorname{Re}z\le1).
\]
Let \(z=x+\ii y\). The operators \(\Lambda^{\pm\ii m'y}\) are unitary and commute with \(\Lambda\). Hence
\[
\norm{v_z}_s=\norm{v_0}_{s-m'x}\qquad\text{and}\qquad\norm{w_z}_s=\norm{w_0}_{s-m'x}\qquad(s\in\R).
\]
Moreover, \(\eta+\ii\delta'ze=(\eta-\delta'ye)+\ii\delta'xe\). Therefore the estimate of \(\widehat H_{v,w}\) above, applied to \(v_z\), \(w_z\) and \(\eta-\delta'ye\), gives
\[
\abs{\widehat H_{v_z,w_z}(\eta+\ii\delta'ze)}\le C(1+\abs{\eta-\delta'ye})^{-d-1}\norm{v_0}_{m'}\norm{w_0}_{m'} .
\]
Hence the integral converges, and \(\Phi\) is bounded on the closed strip \(0\le\operatorname{Re}z\le1\).

The function \(\Phi\) is continuous on the closed strip and holomorphic in its interior. Indeed, the expansions of \(v_0\) and \(w_0\) in eigenfunctions of \(\Lambda\) show that \(z\mapsto\inner{U(t)v_z,w_z}\) is an entire function for every \(t\in\R^d\), and by \itemref{cond:EM}
\[
\abs[\big]{\inner{U(t)v_z,w_z}\,\ee^{\delta'ze\cdot t}}\le C\ee^{(\delta'-\delta)\abs{t}}\norm{v_0}_m\norm{w_0}_m\qquad(0\le\operatorname{Re}z\le1).
\]
Thus \(z\mapsto\widehat H_{v_z,w_z}(\eta+\ii\delta'ze)\) is continuous on the closed strip by dominated convergence, and it is holomorphic in the interior by the theorems of Fubini and Morera. By the estimate above, the same argument applies to the integral over \(\eta\).

For \(\operatorname{Re}z=0\), the case \(\theta=0\) and the translation invariance of the Lebesgue measure give
\[
\abs{\Phi(z)}\le C\norm{v_z}_0\norm{w_z}_0=C\norm{v_0}_0\norm{w_0}_0 .
\]
For \(\operatorname{Re}z=1\), the case \(\theta=1\) gives in the same way
\[
\abs{\Phi(z)}\le C\norm{v_z}_{m'}\norm{w_z}_{m'}=C\norm{v_0}_0\norm{w_0}_0 .
\]
By the three lines theorem,
\[
\abs{\Phi(\theta)}\le C\norm{v_0}_0\norm{w_0}_0=C\norm{v}_{m'\theta}\norm{w}_{m'\theta},
\]
where \(C\) does not depend on \(b\), \(\theta\), \(e\), \(v\) or \(w\). Since \(v_\theta=v\) and \(w_\theta=w\), we have
\[
\Phi(\theta)=\int_{\R^d}b(\eta)\,\widehat H_{v,w}(\eta+\ii\theta\delta'e)\dd\eta .
\]
We choose \(b\) such that the integrand is equal to \(\abs{\widehat H_{v,w}(\eta+\ii\theta\delta'e)}\) for all \(\eta\in\R^d\), and the assertion follows.
\end{proof}

\begin{proposition}\label[proposition]{prop:key}
Let \itemref{cond:EM} hold, let \(p\ne0\) be a polynomial, and let \(s\in(0,1]\). There is \(C>0\) such that for all \(c\in\C^d\) and all \(v\in\cH^\infty\)
\begin{equation}\label{eq:key}
\norm{v}_{-s}\le C\norm{p(X-c)v}_s,\qquad p(X-c)=p(X_1-c_1,\dots,X_d-c_d).
\end{equation}
\end{proposition}

\begin{proof}
Let \(q\) be the degree of \(p\), let \(p_q\) be its homogeneous part of degree \(q\), and choose a unit vector \(e\in\R^d\) with \(p_q(e)\ne0\). Let \(\delta'\) and \(m'\) be as in \cref{lem:interp}, \(\theta=s/m'\) and \(\rho=\theta\delta'\). Let \(v,w\in\cH^\infty\), \(f=p(X-c)v\), \(W=H_{v,w}\) and \(H=H_{f,w}\). Then \(H(t)=p(\partial_t-c)W(t)\), and therefore
\[
\widehat H(\eta)=p(\ii\eta-c)\,\widehat W(\eta)\qquad(\abs{\operatorname{Im}\eta}<\delta).
\]
For \(\eta\in\R^d\) the polynomial \(z\mapsto p(\ii\eta+\ii ze-c)\) has degree \(q\) and the leading coefficient \(\ii^qp_q(e)\), which does not depend on \(\eta\) or \(c\). By \cref{lem:malgrange},
\[
\abs{p_q(e)}\,\rho^q\,\abs{\widehat W(\eta)}\le\frac1{2\pi}\int_0^{2\pi}\abs{\widehat H(\eta+\rho\ee^{\ii\vartheta}e)}\dd\vartheta .
\]
We integrate over \(\eta\in\R^d\). The real part of \(\rho\ee^{\ii\vartheta}e\) only translates the variable \(\eta\), and its imaginary part is \(\rho\sin\vartheta\,e\) with \(\abs{\rho\sin\vartheta}\le\theta\delta'\). Therefore \cref{lem:interp}, applied to \(e\) or \(-e\) and to numbers in \([0,\theta]\), gives
\[
\abs{\inner{v,w}}=\abs{W(0)}\le(2\pi)^{-d}\int_{\R^d}\abs{\widehat W(\eta)}\dd\eta\le C\norm{f}_{m'\theta}\norm{w}_{m'\theta}=C\norm{f}_s\norm{w}_s ,
\]
where \(C\) does not depend on \(c\), \(v\) or \(w\). Since \(\norm{v}_{-s}\) is the supremum of \(\abs{\inner{v,w}}\) over all \(w\in\cH^\infty\) with \(\norm{w}_s\le1\), this proves \cref{eq:key}.
\end{proof}

\subsection{Proof of the closed range theorem}\label[subsection]{sec:proofclosed}

\begin{proof}[Proof of \cref{thm:closed}]
For \(k=0\) the assertion is \cref{prop:key} with \(c=0\). Let \(k\ge1\), \(u\in\cH^\infty\) and \(f=p(X)u\). By \itemref{cond:SS} we have \(V_aX=(X-\lambda_a(X))V_a\) as operators on \(\Cont^\infty(M)\) for \(X\in\la\). Hence
\[
V_a^k\,p(X)=p(X-c_a)\,V_a^k,\qquad c_a=k\,(\lambda_a(X_1),\dots,\lambda_a(X_d))\in\C^d .
\]
Thus \(v=V_a^ku\in\cH^\infty\) satisfies \(p(X-c_a)v=V_a^kf\), and by \cref{prop:key}
\[
\norm{V_a^ku}_{-s}\le C\norm{V_a^kf}_s\le C'\norm{f}_{k+s}
\]
for every \(a\). Since \((V_a)\) is a basis of \(\lgg_\C\), for every real cotangent vector \(\eta\ne0\) at least one of the numbers \(\eta(V_a)\) is not zero. Hence the operator \(\sum_a(V_a^k)^*V_a^k\) is elliptic of order \(2k\), and by elliptic regularity
\[
\norm{u}_{k-s}\le C''\Bigl(\sum_a\norm{V_a^ku}_{-s}+\norm{u}_{-s}\Bigr)\le C'''\norm{f}_{k+s}.\qedhere
\]
\end{proof}

\begin{remark}\label[remark]{rem:sharp}
The number \(s>0\) can be chosen arbitrarily small, but in general it cannot be replaced by \(0\). Let \(G\), \(\Gamma\) and \(\la\) be as in \cref{prop:em}, and let \(p(\ii\eta)=0\) for some \(\eta\in\R^d\). Then \(\norm{u}_0\le C\norm{p(X)u}_0\) fails on \(\Cz(M)\). Indeed, let \(\gamma\in\Gamma\setminus\set{e}\). The set of all \(g\in G\) with \(g^{-1}\gamma g\in\exp\la\) is a real analytic subset of \(G\). It is not equal to \(G\), since otherwise \(\gamma\) would lie in an abelian normal subgroup, hence in the finite centre, but \(\exp\la\) has no torsion. Hence it has measure zero, and since \(\Gamma\) is countable, there is \(x\in M\) with \(\alpha(t)x\ne x\) for all \(t\ne0\). For every \(T>1\) there is a small disc \(\Sigma\) through \(x\), transversal to the orbits, such that \((t,y)\mapsto\alpha(t)y\) is a diffeomorphism from \(\set{\abs{t}<T}\times\Sigma\) onto an open set. Let \(u_T(\alpha(t)y)=\chi(t/T)\ee^{\ii\eta\cdot t}\uppsi(y)\) with fixed \(\chi\in\Cont^\infty_{\mathrm c}(\set{\abs{t}<1})\), \(\chi\ne0\), and \(\uppsi\in\Cont^\infty_{\mathrm c}(\Sigma)\setminus\set{0}\) with integral zero with respect to the volume \(\mu_\Sigma\) on \(\Sigma\) for which \(\mu=\dd t\otimes\mu_\Sigma\) in these coordinates. Then \(u_T\in\Cz(M)\), and \(\norm{p(X)u_T}_0\le CT^{-1}\norm{u_T}_0\).
\end{remark}

\subsection{Consequences of the closed range theorem}\label[subsection]{sec:consequences}

\begin{corollary}[Solvability]\label[corollary]{cor:solv}
Let \itemref{cond:SS} and \itemref{cond:EM} hold for \(\cH^\infty=\Cz(M)\), and let \(p\ne0\). Then for every distribution \(F\) on \(M\) with \(F(1)=0\) there is a distribution \(D\) with \(p(X)D=F\). Moreover, for \(f\in\Cz(M)\) the equation \(p(X)u=f\) has a solution \(u\in\Cz(M)\) if and only if \(D(f)=0\) for every \(D\in\Cz(M)'\) with \(p(-X)D=0\).
\end{corollary}

\begin{proof}
By \cref{thm:closed}, \(p(-X)\) is injective and has closed range on \(\Cz(M)\). Hence, by \cref{lem:range}, there is \(D\in\Cz(M)'\) with \(D(p(-X)u)=F(u)\) for \(u\in\Cz(M)\). For constant \(u\) the function \(p(-X)u\) is also constant, and both sides vanish, because \(D(1)=F(1)=0\). This proves the first assertion.

The range of \(p(X)\) is also closed, so by the Hahn--Banach theorem it is the annihilator of the set of all \(D\in\Cz(M)'\) that vanish on \(p(X)(\Cz(M))\). For \(D\in\Cz(M)'\) we have \((p(-X)D)(u)=D(p(X)u)\), and this is \(0\) for constant \(u\), because \(D(1)=0\). Hence these functionals are exactly the \(D\in\Cz(M)'\) with \(p(-X)D=0\).
\end{proof}

\begin{corollary}[Weyl Chamber Flows]\label[corollary]{cor:weyl}
Let \(G\), \(\Gamma\) and \(\la\) satisfy the assumptions of \cref{prop:em}. Then \(\upvarphi_\alpha\) satisfies GPS. For every real distribution \(F\) with \(F(1)=0\) and every admissible pair \((K,h)\), the equation
\[
-\sum_{i=1}^dX_i^2D+\Kt h(\cdot,KD)=F
\]
has a real distributional solution \(D\). The operator \(L\) is not globally hypoelliptic; equivalently, there is a smoothing perturbation \(N\) for which \(\upvarphi_\alpha+N\) does not attain its infimum over \(\spE_0\) at a smooth function.
\end{corollary}

\begin{proof}
The first two assertions follow from \cref{prop:em}, \cref{thm:closed} and \cref{cor:actions}. Let \(H\) be a Cartan subgroup of \(G\) that contains \(\exp\la\). By a theorem of Prasad and Raghunathan~\cite{PR72}, \(H\) has a compact orbit on \(M\). The invariant probability measure \(\nu\) on this orbit is invariant under \(\alpha\) and is not a multiple of \(\mu\). Since \(L\nu=0\), the last assertion follows from \cref{prop:actions,thm:actions}.
\end{proof}

If \(G=\mathrm{PSL}(2,\R)\) and \(\Gamma\) is torsion-free, then \(\alpha\) is the geodesic flow of a compact hyperbolic surface, and GPS also follows from the theorem of Livsic; see \cref{ex:flows:anosov}. Now let \(G\) have real rank at least two, let \(\la\) be a Cartan subspace of \(\lgg\), and let \(K_1\) be the compact factor in the decomposition \(K_1\exp\la\) of the centralizer of \(\exp\la\). If \(\Gamma\) is irreducible and torsion-free, then by a theorem of Katok and Spatzier~\cite[Theorem~2.9(a)]{KS94} every smooth cocycle over the flow induced on \(\Gamma\backslash G/K_1\) with values in \(\R^l\) is smoothly cohomologous to a constant cocycle. Nevertheless, by \cref{cor:weyl}, the orbitwise Laplacian \(L\) is not globally hypoelliptic. For \(G=\mathrm{SL}(n,\R)\), \(n\ge3\), this was noted by Damjanovi\'c~\cite{Dam16}. \Cref{cor:weyl} shows that \(L\) still has closed range. The proof of the theorem of Katok and Spatzier also uses the exponential decay of matrix coefficients, in order to solve cocycle equations first in the sense of distributions~\cite[Theorem~4.5]{KS94}. Their theorem concerns cocycles, whereas \cref{thm:closed} gives estimates for all nonzero polynomials in the generators.

\begin{example}[Products]\label[example]{ex:products}
For \(i=1,2\) let \(M_i=\Gamma_i\backslash G_i\) and \(\la_i\) satisfy \itemref{cond:SS} and \itemref{cond:EM} on \(\Cz(M_i)\), and let \(\la=\la_1\oplus\la_2\) act on \(M=M_1\times M_2\). This action is not mixing, because \(\la_2\) acts trivially on the functions of \(x_1\in M_1\). For instance, every nonzero \(Y\in\la_2\) is a nonzero polynomial in the generators, but it is not injective on \(\Cz(M)\). However, the orbitwise Laplacian \(L=L_1+L_2\) is injective and has closed range on \(\Cz(M)\), so \(\upvarphi_\alpha\) satisfies GPS. To see this, we write \(\Cz(M)\) as the direct sum of \(\Cz(M_1)\), \(\Cz(M_2)\) and the space \(\cH^\infty\) of functions whose means over \(M_1\) and over \(M_2\) vanish. All three spaces are invariant under \(L\). On the first two, \(L\) is \(L_1\) and \(L_2\), respectively, and \cref{thm:closed} applies to \(M_1\) and \(M_2\). Condition \itemref{cond:SS} for \(\la\) follows from \itemref{cond:SS} for \(\la_1\) and \(\la_2\). On \(\cH^\infty\) condition \itemref{cond:EM} holds: let \(\Lambda_i\) be the operator \(\Lambda\) of \(M_i\), and let \(T_i(t_i)=\Lambda_i^{-m}U_i(t_i)\Lambda_i^{-m}\) on the functions in \(\Leb^2(M_i)\) with mean zero. Its norm is at most \(C\ee^{-\delta\abs{t_i}}\), so the norm of \(T_1(t_1)\otimes T_2(t_2)\) is at most \(C^2\ee^{-\delta(\abs{t_1}+\abs{t_2})}\), and \(\norm{\Lambda_1^m\Lambda_2^mv}_0\le C\norm{v}_{2m}\). Hence \cref{thm:closed} applies to \(\cH\).
\end{example}

\subsection{The loss of derivatives}\label[subsection]{sec:loss}

Let \(M\), \(\mu\) and \(\alpha\) be as in \cref{sec:actions}. The estimate in \cref{thm:closed} suggests the following quantitative form of GPS.

\begin{definition}\label[definition]{def:loss}
Let \(p\) be a polynomial. The \emph{loss} \(\loss(p(X))\in[0,\infty]\) is the infimum of all \(\sigma\ge0\) for which there is \(C>0\) with
\begin{equation}\label{eq:loss}
\norm{u}_{-\sigma/2}\le C\norm{p(X)u}_{\sigma/2}\qquad(u\in\Cz(M)).
\end{equation}
\end{definition}

By the Hahn--Banach theorem and the closed graph theorem, \cref{eq:loss} holds for some \(C\) if and only if for every \(f\in\Sob^{\sigma/2}(M)\) with mean zero there is \(D\in\Sob^{-\sigma/2}(M)\) with \(p(-X)D=f\). If \cref{eq:loss} holds for \(\sigma\), then it holds for all larger numbers. The loss depends on \(p\) and on the generators \(X_1,\dots,X_d\), and not only on the orbits.

\begin{proposition}\label[proposition]{prop:loss}
\begin{statements}
\item\label{prop:loss:finite} If \(p(X)\) is injective and has closed range on \(\Cz(M)\), then \(\loss(p(X))<\infty\).
\item\label{prop:loss:zero} Let \(M=\Gamma\backslash G\) and \(\la\) satisfy \itemref{cond:SS} and \itemref{cond:EM} for \(\cH^\infty=\Cz(M)\). Then \(\loss(p(X))=0\) for every \(p\ne0\).
\item\label{prop:loss:torus} Let \(M=\T^n\) and \(X_i=\sum_jv_{ij}\partial_j\) with \(v_i\in\R^n\). Then \(\loss(p(X))\) is the infimum of all \(\sigma\ge0\) for which there is \(c>0\) with
\[
\abs{p(\ii v_1\cdot\eta,\dots,\ii v_d\cdot\eta)}\ge c\abs{\eta}^{-\sigma}\qquad(\eta\in\Z^n\setminus\set{0}).
\]
\item\label{prop:loss:timechange} In the situation of \cref{cor:flows:timechange} we have \(\loss(X)=\loss(X')\).
\end{statements}
\end{proposition}

\begin{proof}
\itemref{prop:loss:finite} By \cref{lem:range} there are \(l\) and \(C\) with \(\norm{u}_0\le C\norm{p(X)u}_l\), and \cref{eq:loss} holds with \(\sigma=2l\). Part \itemref{prop:loss:zero} is \cref{eq:closed} with \(k=0\) and \(s=\sigma/2\). Part \itemref{prop:loss:torus} follows from Parseval's equation, because \(p(X)\) and \(\Lambda\) are diagonal in the Fourier basis.

\itemref{prop:loss:timechange} Let \cref{eq:loss} hold for \(X\) and \(\sigma\), and let \(u'\in\Cz(M')\). Put \(u=u'\circ\Phi\) and \(c=\int_Mu\dd\mu\). Then \(Xu=(\tau X'u')\circ\Phi\). Composition with \(\Phi\) and multiplication by \(\tau\) are isomorphisms of the Sobolev spaces, so
\[
\norm{u'-c}_{-\sigma/2}\le C\norm{u-c}_{-\sigma/2}\le C\norm{Xu}_{\sigma/2}\le C\norm{X'u'}_{\sigma/2}.
\]
Since \(u'\) has mean zero, \(-c\) is the mean of \(u'-c\), so \(\abs{c}\le C\norm{u'-c}_{-\sigma/2}\). Hence \cref{eq:loss} holds for \(X'\) and \(\sigma\). The converse is symmetric.
\end{proof}

\Cref{prop:loss:torus} is a reformulation of a known result. Kowacs and Kirilov~\cite[Theorem~1.2]{KK26} characterized the solvability with loss of derivatives for all Fourier multipliers on \(\T^n\) by lower bounds for the symbol. They measure the loss relative to the order \(m\) of the operator, and they admit only right-hand sides that are orthogonal to the kernel of the transposed operator. If the symbol of \(p(X)\) has no zeros in \(\Z^n\setminus\set{0}\) and \(r\) is their index of solvability, then \(\loss(p(X))=\max\set{0,r-m}\). If the symbol has zeros there, then \(\loss(p(X))=\infty\), but their index can be finite. For \(n=2\) they computed the index for vector fields and for the wave operator~\cite[Theorems~4.10 and~5.1]{KK26}. In our notation, for irrational \(\omega\), the loss of \(\partial_1-\omega\partial_2\) is \(s_0-1\) and the loss of \(\partial_1^2-\omega^2\partial_2^2\) is \(s_0-2\), where \(s_0\) is the irrationality measure of \(\omega\), that is, the supremum of all \(s\) for which \(\abs{\omega-j/k}<k^{-s}\) has infinitely many solutions \((j,k)\in\Z\times\N\).

By \cref{prop:loss:torus}, the loss of the linear flow with direction \(v\in\R^n\) is the infimum of all \(\sigma\ge0\) for which there is \(c>0\) with \(\abs{v\cdot\eta}\ge c\abs{\eta}^{-\sigma}\) for all \(\eta\in\Z^n\setminus\set{0}\). By Dirichlet's theorem it is at least \(n-1\), and by the Borel--Cantelli lemma it is equal to \(n-1\) for almost all \(v\). The following theorem gives a lower bound for all actions of \(\R^d\) with \(d<\dim M\) whose derivatives grow at most polynomially. The condition \(d<\dim M\) cannot be omitted: if \(\R^n\) acts on \(\T^n\) by all translations, then \(L=-\Delta\) has loss \(0\). We write \(\abs{\D\alpha(t)}\) for the maximum over \(x\in M\) of the norm of the differential of \(\alpha(t)\) at \(x\).

\begin{theorem}[Lower Bound]\label{thm:loss}
Let \(n=\dim M>d\), and suppose that there are \(a\ge0\) and \(C>0\) with
\begin{equation}\label{eq:growth}
\abs{\D\alpha(t)}\le C(1+\abs{t})^a\qquad(t\in\R^d).
\end{equation}
Let \(p\) be a polynomial without terms of degree less than \(q\), where \(q\ge1\). Then
\[
\loss(p(X))\ge\min\set[\bigg]{2,\frac{q(n-d)}{d+a(n-d)}}.
\]
\end{theorem}

\begin{proof}
Let \cref{eq:loss} hold with some \(\sigma\in[0,2]\). Below, \(C\) and \(c\) denote positive constants that do not depend on \(\rho\in(0,1]\) or \(T\ge1\); their values may change from line to line.

 Let \(x_0\in M\), and let \(\omega\in\Cont^\infty(M)\) be a function with \(\omega(x)=\dist(x,x_0)^2\) near \(x_0\) and \(\omega>0\) on \(M\setminus\set{x_0}\). Let \(\uppsi=(1+\omega/\rho^2)^{-n}\). Since \(\abs{\nabla\omega}\le C\omega^{1/2}\), we have
\begin{equation}\label{eq:psi}
0<\uppsi\le1,\qquad\abs{\nabla\uppsi}\le\frac C\rho\,\uppsi,\qquad c\rho^n\le\int_M\uppsi^2\dd\mu\le\int_M\uppsi\dd\mu\le C\rho^n .
\end{equation}
Let \(\chi\in\Cont^\infty_{\mathrm c}(\R^d)\) with \(0\le\chi\le1\), \(\chi=1\) for \(\abs{t}\le1\) and \(\chi=0\) for \(\abs{t}\ge2\), and let
\[
u=\int_{\R^d}\chi(t/T)\,\uppsi\circ\alpha(t)\dd t,\qquad I(T)=\norm[\Big]{\int_{\abs{t}\le T}\uppsi\circ\alpha(t)\dd t}_0 .
\]
Since \(\uppsi>0\), we have \(\norm{u}_0\ge I(T)\). A ball of radius \(2T\) in \(\R^d\) is covered by \(C\) balls of radius \(T\), and the operators \(U(t)\) are unitary. Hence \(I(2T)\le CI(T)\).

 Integration by parts gives \(X^\beta u=(-T)^{-\abs{\beta}}\int(\partial^\beta\chi)(t/T)\,\uppsi\circ\alpha(t)\dd t\). As \(\uppsi>0\), we obtain the pointwise bound \(\abs{X^\beta u}\le CT^{-\abs{\beta}}\int_{\abs{t}\le2T}\uppsi\circ\alpha(t)\dd t\), and therefore \(\norm{p(X)u}_0\le CT^{-q}I(T)\). By \cref{eq:growth,eq:psi}, \(\abs{\nabla(\uppsi\circ\alpha(t))}\le CT^a\rho^{-1}\,\uppsi\circ\alpha(t)\) for \(\abs{t}\le2T\). Thus the norms in \(\Sob^1(M)\) are larger by a factor of at most \(CT^a\rho^{-1}\), and by interpolation
\[
\norm{u}_{\sigma/2}\le C(T^a/\rho)^{\sigma/2}I(T),\qquad\norm{p(X)u}_{\sigma/2}\le CT^{-q}(T^a/\rho)^{\sigma/2}I(T).
\]

 By \cref{eq:psi} and since the fields \(X_i\) are bounded, \(\uppsi\circ\alpha(s)\ge c\uppsi\) for \(\abs{s}\le \rho\). Hence
\[
I(T)^2=\int_{\abs{t}\le T}\int_{\abs{t'}\le T}\inner{\uppsi\circ\alpha(t-t'),\uppsi}\dd t\dd t'\ge cT^d\rho^d\norm{\uppsi}_0^2\ge cT^d\rho^{d+n}.
\]
The mean \(\bar u\) of \(u\) satisfies \(\bar u^2\le CT^{2d}\rho^{2n}\). We choose \(T=c_1\rho^{-(n-d)/d}\). If \(c_1\) is small, then \(\bar u^2\le\frac14I(T)^2\), and \(T\ge1\) for all small \(\rho\). For \(u_0=u-\bar u\in\Cz(M)\) we get \(\norm{u_0}_0^2=\norm{u}_0^2-\bar u^2\ge\frac34I(T)^2\). Moreover, \(\norm{u_0}_{\sigma/2}\le\norm{u}_{\sigma/2}\) and \(p(X)u_0=p(X)u\).

By duality and \cref{eq:loss},
\[
\frac{\frac34I(T)^2}{C(T^a/\rho)^{\sigma/2}I(T)}\le\frac{\norm{u_0}_0^2}{\norm{u_0}_{\sigma/2}}\le\norm{u_0}_{-\sigma/2}\le C\norm{p(X)u}_{\sigma/2}\le CT^{-q}(T^a/\rho)^{\sigma/2}I(T).
\]
Hence \(T^q\le C(T^a/\rho)^\sigma\). With \(T=c_1\rho^{-(n-d)/d}\) and \(\rho\to0\) we obtain
\[
\frac{q(n-d)}d\le\sigma\Bigl(1+\frac{a(n-d)}d\Bigr),
\]
that is, \(\sigma\ge q(n-d)/(d+a(n-d))\).
\end{proof}

For the orbitwise Laplacian we have \(q=2\), and for the generator \(X\) of a flow \(q=1\). Hence the losses of \(L\) and, for \(d=1\), of \(X\) are positive for all actions by unipotent elements on \(\Gamma\backslash G\) with \(d<\dim M\): if \(\operatorname{ad}X_i\) is nilpotent for every \(i\), then the differential of \(\alpha(t)\) is given by \(\ee^{-\operatorname{ad}\sum_it_iX_i}\) in the trivialization of the tangent bundle by \(\lgg\), and it is a polynomial in \(t\). For Weyl chamber flows the losses are \(0\).

\begin{example}\label[example]{ex:loss}
For a nilflow on a Heisenberg nilmanifold \(\Gamma\backslash G\) of dimension \(3\) we have \(a=1\), and \cref{thm:loss} gives \(\loss(X)\ge\frac23\). In this case the functions that are lifted from the torus \(\T^2\) given by \(G/[G,G]\) yield the better bound \(\loss(X)\ge1\), by \cref{prop:loss:torus} and Dirichlet's theorem. Flaminio and Forni proved estimates with a finite loss for nilflows with a Diophantine direction~\cite[Theorem~1.3]{FF07}.

For the horocycle flow on the unit tangent bundle \(M\) of a compact hyperbolic surface \(S\) we have \(a=2\), and \cref{thm:loss} gives \(\loss(X)\ge\frac25\). In this case the exact value follows from the results of Flaminio and Forni~\cite{FF03}. Let \(\mu_0\) be the smallest positive eigenvalue of \(-\Delta_S\), where \(\Delta_S\) is the Laplace operator of \(S\), and let \(\nu_0=\sqrt{1-4\mu_0}\) if \(\mu_0<\frac14\) and \(\nu_0=0\) if \(\mu_0\ge\frac14\). Then
\[
\loss(X)=1+\nu_0,
\]
and \cref{eq:loss} does not hold for \(\sigma=1+\nu_0\). To see this, let \(\sigma>1+\nu_0\). By~\cite[Theorem~1.2]{FF03}, for every \(f\in\Sob^{\sigma/2}(M)\) with mean zero there is \(D\in\Sob^{-\sigma/2}(M)\) with \(XD=f\). By the remark after \cref{def:loss}, this means that \cref{eq:loss} holds for \(\sigma\). Conversely, suppose that \cref{eq:loss} holds for some \(\sigma\le1+\nu_0\). Then for every \(f\in\Cz(M)\) there is \(D\in\Sob^{-\sigma/2}(M)\) with \(XD=f\). By~\cite[Theorem~1.1]{FF03} there is an \(X\)-invariant distribution \(D_0\ne0\) with \(D_0(1)=0\) that belongs to \(\Sob^{-s}(M)\) if and only if \(s>\frac{1-\nu_0}2\). Since \(-\frac\sigma2\ge\frac{1-\nu_0}2-1\), the existence of \(D\) implies that \(D_0(f)=0\) by~\cite[Theorem~1.3 and Lemmas~4.7 and~4.8]{FF03}. Hence \(D_0\) vanishes on \(\Cz(M)\), a contradiction.
\end{example}

\section{Local nonlinearities and maps to tori}\label[section]{sec:local}

\subsection{Equations with local nonlinearities}\label[subsection]{sec:statements}

Let \(M\), \(\mu\), \(\alpha\) and \(L=-\sum_iX_i^2\) be as in \cref{sec:actions}. Functions are again real. We fix smooth vector fields \(Y_1,\dots,Y_\nu\) on \(M\) that span the tangent space at every point. For a word \(I=(i_1,\dots,i_m)\) let \(\abs{I}=m\) and \(Y^I=Y_{i_1}\cdots Y_{i_m}\), and let \(\norm{u}_{\Cont^m}=\max_{\abs{I}\le m}\norm{Y^Iu}_\infty\). We consider the following conditions.

\begin{itemize}[leftmargin=3.2em]
\condition{SG}{cond:SG} For every \(m\in\N\) and \(\eta>0\) there is \(C>0\) with \(\norm{U(t)u}_{\Cont^m}\le C\ee^{\eta\abs{t}}\norm{u}_{\Cont^m}\) for all \(t\in\R^d\) and \(u\in\Cont^\infty(M)\).
\condition{PG}{cond:PG} For every \(m\in\N\) there are \(q_m,C>0\) with \(\norm{U(t)u}_{\Cont^m}\le C(1+\abs{t})^{q_m}\norm{u}_{\Cont^m}\) for all \(t\) and \(u\).
\condition{UE}{cond:UE} The volume \(\mu\) is the only probability measure on \(M\) that is invariant under \(\alpha\).
\end{itemize}

If \itemref{cond:SG} holds, we say that \(\alpha\) has \emph{subexponential growth}. Condition \itemref{cond:PG} implies \itemref{cond:SG}. If \(L\) maps \(\Cz(M)\) onto itself, then \itemref{cond:UE} holds, because an invariant probability measure vanishes on \(L(\Cz(M))\).

Let \(g\in\Cont^\infty(M\times\R)\), \(\mc{G}(x,s)=\int_0^sg(x,\sigma)\dd\sigma\), and let \(r\in\N\) with \(r>\frac12\dim M\). On the Sobolev scale of order \(r\) we consider the functional
\begin{equation}\label{eq:J}
J(u)=\frac12\sum_{i=1}^d\int_M\abs{X_iu}^2\dd\mu+\int_M\mc{G}(x,u(x))\dd\mu(x)\qquad(u\in\Sob^r(M)).
\end{equation}
Since \(\Sob^r(M)\subset\Cont(M)\), we have \(J\in\Cont^1(\Sob^r(M))\), and \(\nabla J(u)=\Lambda^{-2r}(Lu+g(\cdot,u))\) for \(u\in\Cont^\infty(M)\). Hence \(J\) is \(\Cont^\infty(M)\)-regular.

\begin{theorem}[Functionals with Local Nonlinearities]\label{thm:convex}
Let \itemref{cond:SG} hold, and suppose that there is \(c_0>0\) with \(\partial_ug(x,s)\ge c_0\) for all \((x,s)\in M\times\R\).
\begin{statements}
\item\label{thm:convex:gps} If \((u_j)\) is a sequence in \(\Cont^\infty(M)\) and \((Lu_j+g(\cdot,u_j))\) is bounded in \(\Cont^\infty(M)\), then a subsequence of \((u_j)\) converges in \(\Cont^\infty(M)\). In particular, \(J+N\) satisfies GPS for every smoothing perturbation \(N\).
\item\label{thm:convex:solution} For every \(f\in\Cont^\infty(M)\) the equation \(Lu+g(x,u)=f\) has exactly one solution \(u\in\Cont^\infty(M)\).
\item\label{thm:convex:minimizer} For every smoothing perturbation \(N\), the functional \(J+N\) attains its infimum over \(\Sob^r(M)\) at a function in \(\Cont^\infty(M)\).
\end{statements}
\end{theorem}

Under the assumptions of \cref{thm:convex}, the solution \(u\) of \(Lu+g(x,u)=f\) depends continuously on \(f\) in \(\Cont^\infty(M)\). Indeed, let \(f_j\to f\) in \(\Cont^\infty(M)\), and let \(u_j\) and \(u\) be the solutions for \(f_j\) and \(f\). By \cref{thm:convex:gps}, every subsequence of \((u_j)\) has a subsequence that converges in \(\Cont^\infty(M)\). Its limit is a solution for \(f\), so it is equal to \(u\) by \cref{thm:convex:solution}. Hence \(u_j\to u\) in \(\Cont^\infty(M)\).

In general, \(J\) is not a smoothing perturbation of a quadratic functional. For example, let \(g(x,u)=u+u^3\) and \(u\in\Cont^\infty(M)\setminus\set{0}\). Then the norm of \(\nabla J(su)=\Lambda^{-2r}(sLu+su+s^3u^3)\) grows like \(s^3\) as \(s\to\infty\), but for a functional \(\upvarphi+N\) as in \cref{sec:nonlinear} the norm of the gradient at \(su\) is \(O(s)\). The theorem needs no condition on the solvability of \(Lu=f\), and \(\alpha\) may be trivial or periodic. For \(d=1\) the smoothness of \(u\) is related to the theory of normally hyperbolic invariant manifolds~\cite{HPS77}; for \(d\ge2\) the equation is a partial differential equation along the orbits.

\begin{example}[Geodesic Flows]\label[example]{ex:geodesic}
Condition \itemref{cond:SG} cannot be omitted. Let \(\Gamma\) be a cocompact lattice in \(\mathrm{PSL}(2,\R)\), let \(M=\Gamma\backslash\mathrm{PSL}(2,\R)\), let \(X\) generate the geodesic flow, and let \(Y\) be a horocyclic vector field with \([X,Y]=Y\). Let \(D(v)\) be the integral of \(Yv\) over a periodic orbit of \(X\). We have \(YX=(X-1)Y\), so
\[
Y(-X^2+1)v=\bigl(1-(X-1)^2\bigr)Yv=X(2-X)Yv ,
\]
and the integral of this function over the periodic orbit is \(0\). Hence \(D(-X^2v+v)=0\) for all \(v\in\Cont^\infty(M)\). Thus, if \(D(f)\ne0\), then the equation \(-X^2u+u=f\) has no smooth solution, although \(\partial_ug=1\) for \(g(x,u)=u-f(x)\). By \cref{thm:closed} with \(p(X)=1-X^2\), the functional \(J\) satisfies GPS also in this case, but it does not attain its infimum over \(\Sob^r(M)\) at a smooth function.
\end{example}

If only the mean of \(\partial_ug\) is positive, we still obtain solutions when \(g\) is multiplied by a small parameter.

\begin{theorem}[Small Parameters]\label{thm:local}
Let \itemref{cond:UE} and \itemref{cond:SG} hold. Let \(g\in\Cont^\infty(M\times\R)\) and \(s_0\in\R\) with
\begin{equation}\label{eq:mean}
\int_Mg(x,s_0)\dd\mu(x)=0,\qquad\bar b\defeq\int_M\partial_ug(x,s_0)\dd\mu(x)>0 .
\end{equation}
Then there are \(\eps_0>0\) and \(\rho>0\) such that for \(0<\eps<\eps_0\) the equation
\begin{equation}\label{eq:semi}
Lu+\eps\,g(x,u)=0
\end{equation}
has exactly one solution \(u_\eps\in\Cont^\infty(M)\) with \(\norm{u_\eps-s_0}_\infty\le\rho\). Moreover, \(u_\eps\to s_0\) uniformly as \(\eps\to0\).
\end{theorem}

\begin{theorem}[Expansions]\label{thm:expansion}
Let \itemref{cond:UE} and \itemref{cond:PG} hold. If \(L\) maps \(\Cz(M)\) onto itself, then for all \(g\) and \(s_0\) with \cref{eq:mean} there are \(u_1,u_2,\dotsc\in\Cont^\infty(M)\) such that the solutions \(u_\eps\) in \cref{thm:local} satisfy, for all \(m,k\in\N\),
\[
\norm[\Big]{u_\eps-s_0-\sum_{j=1}^k\eps^ju_j}_{\Cont^m}=O(\eps^{k+1})\qquad(\eps\to0).
\]
Conversely, if for every \(w\in\Cz(M)\) the solutions \(u_\eps\) of the linear equation \(Lu+\eps(u-w)=0\) satisfy \(\norm{u_\eps}_{\Cont^m}=O(\eps)\) as \(\eps\to0\) for every \(m\in\N\), then \(L\) maps \(\Cz(M)\) onto itself.
\end{theorem}

The hypothesis of the converse follows from the expansion with \(k=1\) for \(g(x,u)=u-w(x)\) and \(s_0=0\). Hence the solutions have such expansions for all \(g\) and \(s_0\) with \cref{eq:mean} if and only if \(L\) maps \(\Cz(M)\) onto itself. By \cref{prop:actions}, this condition means that \(\upvarphi_\alpha\) satisfies GPS and that every distribution \(D\) with \(LD=0\) is a multiple of \(\mu\). For translations of tori, \cref{thm:local} belongs to the classical theory of averaging~\cite{Hal69}.

\subsection{Auxiliary results}\label[subsection]{sec:tools}

For \(\kappa>0\) let \(E_\kappa\) be the fundamental solution of \(-\Delta+\kappa\) on \(\R^d\) that tends to zero at infinity. It is positive and integrable, \(\int E_\kappa\dd t=1/\kappa\), \(E_\kappa(t)=\kappa^{d/2-1}E_1(\sqrt\kappa\,t)\), and \(E_\kappa(t)\le C_\kappa\ee^{-\sqrt\kappa\abs{t}/2}\) for \(\abs{t}\ge1\). Let
\[
R_\kappa f=\int_{\R^d}E_\kappa(t)\,U(t)f\dd t .
\]

\begin{lemma}\label[lemma]{lem:resolvent}
Let \itemref{cond:SG} hold.
\begin{statements}
\item\label{lem:resolvent:inverse} The operator \(R_\kappa\) maps \(\Cont^\infty(M)\) into itself, \((L+\kappa)R_\kappa f=f\), and \(\norm{R_\kappa f}_\infty\le\kappa^{-1}\norm{f}_\infty\).
\item\label{lem:resolvent:range} If \itemref{cond:UE} holds, then for all \(f\in\Cz(M)\) and \(\delta>0\) there is \(z\in\Cont^\infty(M)\) with \(\norm{Lz-f}_\infty\le\delta\).
\end{statements}
\end{lemma}

\begin{proof}
\itemref{lem:resolvent:inverse} By \itemref{cond:SG} the integral converges in every \(\Cont^m(M)\). Since \(LU(t)f=-\Delta_tU(t)f\), the equation follows by integration by parts, and the estimate is clear.

\itemref{lem:resolvent:range} Let \(z=R_\kappa f\). Then \(f-Lz=\kappa R_\kappa f=\int f\circ\alpha(t)\dd\nu_\kappa(t)\) with the probability measure \(\nu_\kappa=\kappa E_\kappa(t)\dd t\). By scaling, the total variation of \(\nu_\kappa-\nu_\kappa(\cdot-s)\) tends to \(0\) as \(\kappa\to0\) for every \(s\in\R^d\). If \(\norm{\kappa R_\kappa f}_\infty\) did not tend to \(0\), there would be \(c>0\), \(\kappa_n\to0\) and \(x_n\in M\) with \(\abs{\int f(\alpha(t)x_n)\dd\nu_{\kappa_n}(t)}\ge c\). A weak limit \(\nu\) of the images of \(\nu_{\kappa_n}\) under \(t\mapsto\alpha(t)x_n\) is an invariant probability measure with \(\abs{\int f\dd\nu}\ge c\), which contradicts \itemref{cond:UE}.
\end{proof}

\begin{lemma}[Comparison]\label[lemma]{lem:barrier}
Let \(\beta,\gamma\in\Cont(\R^d)\) and \(B\in\Cont^2(\R^d)\) with \(\gamma>0\), \(B>0\) and \(-\Delta B+\beta B\ge\gamma\). If \(W\in\Cont^2(\R^d)\) satisfies \(\abs{-\Delta W+\beta W}\le a\gamma\) with a constant \(a\ge0\), and \(W(t)/B(t)\to0\) as \(\abs{t}\to\infty\), then \(\abs{W}\le aB\).
\end{lemma}

\begin{proof}
Let \(Q=W/B\). If \(\sup Q>a\), then \(Q\) has a positive maximum at some \(t_0\), where \(\nabla Q=0\) and \(\Delta Q\le0\). Hence, at \(t_0\),
\[
-\Delta W+\beta W=Q(-\Delta B+\beta B)-B\Delta Q\ge Q\gamma>a\gamma,
\]
a contradiction. The same argument applies to \(-W\).
\end{proof}

Let \(\jb t=(1+\abs{t}^2)^{1/2}\) for \(t\in\R^d\). Then \(\abs{\nabla\jb t}\le1\) and \(0\le\Delta\jb t\le d\). Let \(\beta\in\Cont(\R^d)\), let \(c_0\in(0,1]\), let \(\theta\in\Cont^2(\R^d)\) with \(\frac12\le\theta\le2\), \(\abs{\nabla\theta}\le1\) and \(-\Delta\theta+\beta\theta\ge c_0\), and let \(0<\eta\le c_0/(4d+8)\). For \(B=\theta\ee^{\eta\jb t}\) we have
\[
-\Delta B+\beta B\ge\ee^{\eta\jb t}\bigl(c_0-2\eta-2(d\eta+\eta^2)\bigr)\ge\tfrac{c_0}2\,\ee^{\eta\jb t}.
\]
Therefore \cref{lem:barrier} with \(\gamma=\frac{c_0}2\ee^{\eta\jb t}\) shows that, for all \(W\in\Cont^2(\R^d)\) and all constants \(A\ge0\),
\begin{equation}\label{eq:barrier}
\abs{-\Delta W+\beta W}\le A\ee^{\eta\jb t}\ \text{ and }\ W(t)\ee^{-\eta\jb t}\to0\quad\Longrightarrow\quad\abs{W(t)}\le\frac{4A}{c_0}\,\ee^{\eta\jb t}\quad(t\in\R^d).
\end{equation}

We need norms that are adapted to the growth of the action. For \(m\in\N_0\), \(\eta>0\) and \(u\in\Cont^\infty(M)\) let
\[
\mc{N}_m^\eta(u)=\max_{\abs{I}=m}\ \sup_{x\in M,\ t\in\R^d}\ee^{-\eta\jb t}\abs{(Y^IU(t)u)(x)} .
\]
By \itemref{cond:SG} this is finite, \((Y^IU(t)u)(x)=o(\ee^{\eta\jb t})\) as \(\abs{t}\to\infty\) for every \(\eta>0\), and \[\max_{\abs{I}=m}\norm{Y^Iu}_\infty\le\ee^{\eta}\mc{N}_m^\eta(u)\le C\norm{u}_{\Cont^m}.\] For given \(c_0\in(0,1]\) and \(m_0\in\N\) we use the exponents
\begin{equation}\label{eq:eta}
\eta_m=(4m_0)^{m-m_0}\,\frac{c_0}{4d+8}\qquad(0\le m\le m_0),\qquad\text{so that}\quad m\,\eta_{m-1}\le\tfrac14\eta_m\quad(1\le m\le m_0).
\end{equation}

\begin{lemma}\label[lemma]{lem:chain}
Let \itemref{cond:SG} hold, let \(1\le m\le m_0\), \(\varrho>0\), \(w\in\Cont^\infty(M\times\R)\) and \(v\in\Cont^\infty(M)\) with \(\norm{v}_\infty\le\varrho\). For \(\abs{I}=m\), \(x\in M\) and \(t\in\R^d\),
\[
\abs[\big]{\bigl(Y^IU(t)w(\cdot,v)\bigr)(x)-\partial_uw\bigl(\alpha(t)x,v(\alpha(t)x)\bigr)(Y^IU(t)v)(x)}\le C\ee^{\eta_m\jb t},
\]
where \(C\) depends only on \(m\), \(m_0\), \(c_0\), \(\varrho\), bounds for finitely many derivatives of \(w\) on \(M\times[-\varrho,\varrho]\), and bounds for \(\mc{N}_l^{\eta_l}(v)\), \(1\le l<m\). If \(w(x,s)=b(x)s\), then the left-hand side is at most \(C\max_{l<m}\mc{N}_l^{\eta_l}(v)\,\ee^{\eta_m\jb t}\), where \(C\) depends on \(m\), \(m_0\), \(c_0\) and \(\norm{b}_{\Cont^m}\).
\end{lemma}

\begin{proof}
By the chain rule and the product rule, the difference is a sum of products. Each product contains one factor \((Y^{I'}U(t)\partial_u^jw(\cdot,s))(x)\) with \(s=v(\alpha(t)x)\) and \(\abs{I'}\le m\), which by \itemref{cond:SG} is at most \(C\ee^{(\eta_m/2)\jb t}\) uniformly for \(\abs{s}\le\varrho\), and at most \(m\) factors \((Y^{I''}U(t)v)(x)\) with \(1\le\abs{I''}<m\), whose product is at most \(C\ee^{m\eta_{m-1}\jb t}\). Now use \cref{eq:eta}. If \(w(x,s)=b(x)s\), then the products are \((Y^{I'}U(t)b)(x)(Y^{I''}U(t)v)(x)\) with \(I'\ne\varnothing\).
\end{proof}

We use this as follows. Let \(Lu+w(\cdot,u)=f\) with \(u,f\in\Cont^\infty(M)\), and let \(W(t)=(Y^IU(t)u)(x)\). Since \(L\) commutes with \(U(t)\) and \(LU(t)u=-\Delta_tU(t)u\),
\begin{equation}\label{eq:W}
-\Delta W(t)+\bigl(Y^IU(t)w(\cdot,u)\bigr)(x)=(Y^IU(t)f)(x),
\end{equation}
and by \cref{lem:chain} the second term is \(\partial_uw(\alpha(t)x,u(\alpha(t)x))\,W(t)\) up to terms with derivatives of \(U(t)u\) of lower order.

\subsection{Proof for functionals with local nonlinearities}\label[subsection]{sec:proofconvex}

\begin{proof}[Proof of \cref{thm:convex}]
We may assume that \(c_0\le1\). We apply \cref{eq:barrier} with \(\theta=1\).

\itemref{thm:convex:gps} Let \(f_j=Lu_j+g(\cdot,u_j)\). We can write \(g(x,u_j)=g(x,0)+\beta_ju_j\) with \(\beta_j=\int_0^1\partial_ug(x,\tau u_j)\dd\tau\ge c_0\). For \(x\in M\) the bounded function \(W(t)=u_j(\alpha(t)x)\) satisfies \(-\Delta W+\beta_j(\alpha(t)x)W=(f_j-g(\cdot,0))(\alpha(t)x)\), and \cref{eq:barrier} shows that \(\norm{u_j}_\infty\) is bounded by a number \(\varrho\) that does not depend on \(j\). Let \(m_0\in\N\) and let \(\eta_m\) be as in \cref{eq:eta}. We show by induction on \(m\le m_0\) that \(\mc{N}_m^{\eta_m}(u_j)\) is bounded in \(j\). For \(m=0\) this has been proved. Let \(1\le m\le m_0\) and \(\abs{I}=m\). By \cref{eq:W}, \cref{lem:chain} and the induction hypothesis, \(W(t)=(Y^IU(t)u_j)(x)\) satisfies
\[
\abs[\big]{-\Delta W+\partial_ug\bigl(\alpha(t)x,u_j(\alpha(t)x)\bigr)W}\le C\ee^{\eta_m\jb t}
\]
with \(C\) independent of \(j\) and \(x\). By \cref{eq:barrier}, \(\abs{W(t)}\le(4C/c_0)\ee^{\eta_m\jb t}\). Hence \((u_j)\) is bounded in \(\Cont^{m_0}(M)\) for every \(m_0\), and by \cref{lem:montel} a subsequence converges in \(\Cont^\infty(M)\). If \((u_j)\) is a GPS sequence for \(J+N\), then \(Lu_j+g(\cdot,u_j)+\Lambda^{2r}\nabla N(u_j)\to0\) in \(\Cont^\infty(M)\), and the last term is bounded in \(\Cont^\infty(M)\) by \cref{lem:smoothing}. Thus the first part applies.

\itemref{thm:convex:solution} \emph{Uniqueness.} The difference \(z\) of two solutions satisfies \(Lz+\beta z=0\) with a continuous function \(\beta\ge c_0\), and \(z=0\) by \cref{eq:barrier} with \(A=0\).

\emph{Existence.} Let \(\varrho=c_0^{-1}\norm{f-g(\cdot,0)}_\infty+1\), and let \(\kappa\) be the maximum of \(\partial_ug\) on \(M\times[-\varrho,\varrho]\). Let \(v_0=0\) and
\[
v_{n+1}=R_\kappa\bigl(f+w(\cdot,v_n)\bigr),\qquad w(x,s)=\kappa s-g(x,s).
\]
For \(\abs{s}\le\varrho\) we have \(0\le\partial_uw\le\kappa-c_0\). Hence, if \(\norm{v_n}_\infty\le\varrho\), then \(v_{n+1}\in\Cont^\infty(M)\) by \cref{lem:resolvent:inverse}, and
\[
\norm{v_{n+1}}_\infty\le\kappa^{-1}\bigl(\norm{f-g(\cdot,0)}_\infty+(\kappa-c_0)\varrho\bigr)\le\varrho .
\]
In the same way \(\norm{v_{n+1}-v_n}_\infty\le(1-c_0/\kappa)\norm{v_n-v_{n-1}}_\infty\). Thus \((v_n)\) converges uniformly to some \(u\). It remains to show that \((v_n)\) is bounded in every \(\Cont^m(M)\), because then \(v_n\to u\) in \(\Cont^\infty(M)\), and \(Lv_{n+1}+\kappa v_{n+1}=f+\kappa v_n-g(\cdot,v_n)\) gives \(Lu+g(\cdot,u)=f\).

Let \(1\le m\le m_0\), and suppose that \(\mc{N}_l^{\eta_l}(v_n)\) is bounded in \(n\) for \(l<m\). Let \(\abs{I}=m\) and \(W(t)=(Y^IU(t)v_{n+1})(x)\). By \cref{lem:chain},
\[
\abs{-\Delta W+\kappa W}=\abs[\big]{\bigl(Y^IU(t)(f+w(\cdot,v_n))\bigr)(x)}\le\bigl((\kappa-c_0)\,\mc{N}_m^{\eta_m}(v_n)+C\bigr)\ee^{\eta_m\jb t}.
\]
For \(B=\ee^{\eta_m\jb t}\) we have \(-\Delta B+\kappa B\ge(\kappa-d\eta_m-\eta_m^2)B\ge(\kappa-\frac12c_0)B\). Therefore \cref{lem:barrier} gives
\[
\mc{N}_m^{\eta_m}(v_{n+1})\le\frac{\kappa-c_0}{\kappa-\frac12c_0}\,\mc{N}_m^{\eta_m}(v_n)+C ,
\]
and \(\mc{N}_m^{\eta_m}(v_n)\) is bounded in \(n\).

\itemref{thm:convex:minimizer} We extend \(J\) to a functional \(\bar J\colon\Leb^2(M)\to(-\infty,\infty]\) by the formula \cref{eq:J} if all distributions \(X_iu\) belong to \(\Leb^2(M)\), and by \(\bar J(u)=\infty\) otherwise. Since \(\mc{G}(x,s)\ge g(x,0)s+\frac12c_0s^2\), the functional \(\bar J\) is well defined, strictly convex and lower semicontinuous, and \(\bar J(u)\ge\frac14c_0\norm{u}_0^2-C\). Let \(N(u)=n(S^*u)\). We have \(\inner{S^*u,y}_\spY=\int_Mu\,\Lambda^{2r}Sy\dd\mu\), and \(\Lambda^{2r}S\colon\spY\to\Leb^2(M)\) is compact, so \(S^*\) extends to a compact operator from \(\Leb^2(M)\) to \(\spY\). Hence \(N\) extends to a weakly continuous functional on \(\Leb^2(M)\) with \(\abs{N(u)}\le C(1+\norm{u}_0)\). Therefore \(\bar J+N\) attains its infimum at some \(u\in\Leb^2(M)\). Let \(\omega=\Lambda^{2r}\nabla N(u)=\Lambda^{2r}S\,\nabla n(S^*u)\in\Cont^\infty(M)\). For \(v\in\Leb^2(M)\) with \(\bar J(v)<\infty\) and \(0<\tau<1\), the convexity of \(\bar J\) gives
\[
\bar J(v)-\bar J(u)\ge\frac{\bar J(u+\tau(v-u))-\bar J(u)}\tau\ge-\frac{N(u+\tau(v-u))-N(u)}\tau\longrightarrow-\int_M\omega(v-u)\dd\mu
\]
as \(\tau\to0\). Thus \(u\) minimizes the strictly convex functional \(v\mapsto\bar J(v)+\int_M\omega v\dd\mu\). By \itemref{thm:convex:solution} there is \(\tilde u\in\Cont^\infty(M)\) with \(L\tilde u+g(\cdot,\tilde u)=-\omega\). For \(v\) as above, the convexity of \(\mc{G}(x,\cdot)\) and the definition of \(X_iv\) give
\[
\bar J(v)-\bar J(\tilde u)\ge\sum_i\int_MX_i\tilde u\,X_i(v-\tilde u)\dd\mu+\int_Mg(x,\tilde u)(v-\tilde u)\dd\mu=-\int_M\omega(v-\tilde u)\dd\mu ,
\]
so \(\tilde u\) minimizes the same functional, and \(u=\tilde u\in\Cont^\infty(M)\).
\end{proof}

\subsection{Proofs for small parameters}\label[subsection]{sec:proofsmall}

Let \itemref{cond:UE} and \itemref{cond:SG} hold, and let \(b\in\Cont^\infty(M)\) with mean \(\bar b>0\). By \cref{lem:resolvent:range} there is \(\zeta\in\Cont^\infty(M)\) with \(\norm{L\zeta+b-\bar b}_\infty\le\bar b/4\). For small \(\eps>0\) the function \(\theta=1+\eps\zeta\) satisfies \(\frac12\le\theta\le2\), \(\sum_i\abs{X_i\theta}^2\le1\) and
\[
L\theta+\eps b\theta=\eps(L\zeta+b)+\eps^2b\zeta\ge\tfrac34\eps\bar b-\eps^2\norm{b\zeta}_\infty\ge\tfrac12\eps\bar b .
\]
If \(\tilde b\in\Cont(M)\) and \(\norm{\tilde b-b}_\infty\le\bar b/8\), then
\[
L\theta+\eps\tilde b\theta\ge\tfrac12\eps\bar b-2\eps\,\tfrac{\bar b}8=\tfrac14\eps\bar b=:c_0 .
\]
We take \(\eps\) so small that \(c_0\le1\). Hence, for every \(x\in M\), the function \(t\mapsto\theta(\alpha(t)x)\) satisfies the assumptions of \cref{eq:barrier} with \(\beta(t)=\eps\tilde b(\alpha(t)x)\). In this subsection the exponents \(\eta_m\) in \cref{eq:eta} are defined with this \(c_0\).

\begin{proposition}\label[proposition]{prop:linear}
Let \(\eps\) and \(\tilde b\in\Cont^\infty(M)\) be as above. Then \(L+\eps\tilde b\) is a bijection of \(\Cont^\infty(M)\). There is a constant \(C_0\) that does not depend on \(\eps\) or \(\tilde b\) with \(\norm{(L+\eps\tilde b)^{-1}f}_\infty\le C_0\eps^{-1}\norm{f}_\infty\). For every \(m\) the operator \((L+\eps\tilde b)^{-1}\) is bounded in the norm of \(\Cont^m\).
\end{proposition}

\begin{proof}
\emph{Estimates.} Let \(u\in\Cont^\infty(M)\) and \(f=Lu+\eps\tilde bu\). By \cref{eq:W} with \(I=\varnothing\) and \cref{eq:barrier} with \(A=\norm{f}_\infty\) we have \(\abs{u(x)}\le(4\ee/c_0)\norm{f}_\infty\). This is the second assertion, with \(C_0=16\ee/\bar b\). Let \(1\le m\le m_0\), \(\abs{I}=m\) and \(W(t)=(Y^IU(t)u)(x)\). By \cref{eq:W} and the last assertion of \cref{lem:chain},
\[
\abs[\big]{-\Delta W+\eps\tilde b(\alpha(t)x)W}\le\Bigl(\mc{N}_m^{\eta_m}(f)+C\eps\max_{l<m}\mc{N}_l^{\eta_l}(u)\Bigr)\ee^{\eta_m\jb t}.
\]
By \cref{eq:barrier}, \(\mc{N}_m^{\eta_m}(u)\le(4/c_0)(\mc{N}_m^{\eta_m}(f)+C\eps\max_{l<m}\mc{N}_l^{\eta_l}(u))\). By induction, \(\norm{u}_{\Cont^m}\le C\norm{f}_{\Cont^m}\), where \(C\) depends on \(\eps\), \(m\) and \(\norm{\tilde b}_{\Cont^m}\).

\emph{Surjectivity.} Let \(\kappa>0\) and \(b_\tau=\tau\tilde b+(1-\tau)\kappa\) for \(\tau\in[0,1]\). We have \(L\theta\ge-C\eps\), so for large \(\kappa\) also \(L\theta+\eps\kappa\theta\ge c_0\). Hence \(L\theta+\eps b_\tau\theta\ge c_0\), and the estimates above hold for \(L+\eps b_\tau\) with constants that do not depend on \(\tau\). Fix \(m\), and let \(\mc{B}\) be the closure of \(\Cont^\infty(M)\) in the norm of \(\Cont^m\). The operator \(L\) with domain \(\Cont^\infty(M)\) is closable in \(\mc{B}\), because \(\int_M(Lu)v\dd\mu=\int_Mu\,Lv\dd\mu\) for \(u,v\in\Cont^\infty(M)\). Let \(\bar L\) be its closure. Since the multiplication by \(\eps b_\tau\) is a bounded operator on \(\mc{B}\), the closure of \(L+\eps b_\tau\) is \(\mc{L}_\tau=\bar L+\eps b_\tau\), so all operators \(\mc{L}_\tau\) have the same domain. By the estimates, \(\mc{L}_\tau\) is injective, its range is closed, and its inverse is bounded uniformly in \(\tau\). By \cref{lem:resolvent:inverse} the range of \(\mc{L}_0\) is \(\mc{B}\). Since \(\mc{L}_\tau-\mc{L}_{\tau'}\) is the multiplication by \(\eps(b_\tau-b_{\tau'})\), which is small in norm for small \(\abs{\tau-\tau'}\), the range of \(\mc{L}_\tau\) is \(\mc{B}\) for all \(\tau\in[0,1]\). Therefore, for \(f\in\Cont^\infty(M)\) and every \(m\), the equation \(\mc{L}_1u=f\) has a solution in the closure of \(\Cont^\infty(M)\) in \(\Cont^m\). By the estimate for \(m=0\) these solutions are equal, and \(u\in\Cont^\infty(M)\).
\end{proof}

\begin{proof}[Proof of \cref{thm:local}]
We may assume that \(s_0=0\). Let \(g_0=g(\cdot,0)\), \(b=\partial_ug(\cdot,0)\) and \(w(x,s)=g(x,s)-g_0(x)-b(x)s\). There is \(C_1\) with \(\abs{\partial_uw(x,s)}\le C_1\abs{s}\) for \(\abs{s}\le1\). Let \(T_\eps=\eps(L+\eps b)^{-1}\). By \cref{prop:linear}, \(\norm{T_\eps f}_\infty\le C_0\norm{f}_\infty\) with \(C_0=16\ee/\bar b\) for small \(\eps\). Equation \cref{eq:semi} is equivalent to
\begin{equation}\label{eq:fix}
u=-T_\eps\bigl(g_0+w(\cdot,u)\bigr).
\end{equation}

 We show that \(\norm{T_\eps g_0}_\infty\to0\). Let \(\delta>0\). As \(g_0\) has mean zero, there is \(z_\delta\in\Cont^\infty(M)\) with \(\norm{g_0-Lz_\delta}_\infty\le\delta\), by \cref{lem:resolvent:range}. Since \(T_\eps Lz_\delta=\eps z_\delta-\eps T_\eps(bz_\delta)\), we get \(\norm{T_\eps g_0}_\infty\le\eps\norm{z_\delta}_\infty+\eps C_0\norm{bz_\delta}_\infty+C_0\delta\), and the assertion follows.

 Let \(\rho\le1\) with \(C_0C_1\rho\le\frac12\). For \(\norm{v}_\infty,\norm{v'}_\infty\le\rho\) we have \(\norm{T_\eps(w(\cdot,v)-w(\cdot,v'))}_\infty\le\frac12\norm{v-v'}_\infty\). If \(\eps\) is so small that \(\norm{T_\eps g_0}_\infty\le\rho/2\), then the functions \(v_0=0\), \(v_{n+1}=-T_\eps(g_0+w(\cdot,v_n))\) belong to \(\Cont^\infty(M)\), satisfy \(\norm{v_n}_\infty\le\rho\), and converge uniformly to a function \(u_\eps\) with \(\norm{u_\eps}_\infty\le2\norm{T_\eps g_0}_\infty\to0\). It is the only solution of \cref{eq:fix} in the ball of radius \(\rho\).

 We show that \((v_n)\) is bounded in \(\Cont^m(M)\) for every \(m\). Then \(u_\eps\in\Cont^\infty(M)\), and \(u_\eps\) solves \cref{eq:semi}. Let \(1\le m\le m_0\), and suppose that \(\mc{N}_l^{\eta_l}(v_n)\) is bounded in \(n\) for \(l<m\). Let \(\abs{I}=m\) and \(W(t)=(Y^IU(t)v_{n+1})(x)\). Since \(Lv_{n+1}+\eps bv_{n+1}=-\eps(g_0+w(\cdot,v_n))\), \cref{eq:W} and \cref{lem:chain} give
\[
\abs[\big]{-\Delta W+\eps b(\alpha(t)x)W}\le\eps\bigl(C_1\rho\,\mc{N}_m^{\eta_m}(v_n)+C\bigr)\ee^{\eta_m\jb t}.
\]
By \cref{eq:barrier} with \(c_0=\eps\bar b/4\),
\[
\mc{N}_m^{\eta_m}(v_{n+1})\le\frac{16}{\bar b}\bigl(C_1\rho\,\mc{N}_m^{\eta_m}(v_n)+C\bigr).
\]
Since \(C_0C_1\rho\le\frac12\), the factor \(16C_1\rho/\bar b\) is less than \(\frac12\). Hence \(\mc{N}_m^{\eta_m}(v_n)\) is bounded in \(n\).
\end{proof}

\begin{proof}[Proof of \cref{thm:expansion}]
We first prove the converse. Let \(w\in\Cz(M)\), and let \(u_\eps\) be the solutions of \(Lu+\eps(u-w)=0\). The functions \(v_\eps=u_\eps/\eps\) satisfy \(Lv_\eps+\eps v_\eps=w\) and are bounded in every \(\Cont^m(M)\) as \(\eps\to0\). Thus a sequence \(v_{\eps_n}\), \(\eps_n\to0\), converges in \(\Cont^\infty(M)\) to some \(v\) with \(Lv=w\), and we may subtract from \(v\) its mean. Hence \(L\) maps \(\Cz(M)\) onto itself.

Now let \(L\) map \(\Cz(M)\) onto itself, and let \(g\) and \(s_0\) satisfy \cref{eq:mean}. \emph{Formal solution.} Let \(b=\partial_ug(\cdot,s_0)\). For functions \(u_1,u_2,\dots\) let \(g(\cdot,s_0+\sum_j\eps^ju_j)=\sum_{j\ge0}\eps^jg_j\) as formal power series. Then \(g_0=g(\cdot,s_0)\) and \(g_j=bu_j+P_j\) for \(j\ge1\), where \(P_j\) depends only on \(x,u_1,\dots,u_{j-1}\). We need \(Lu_j=-g_{j-1}\) for all \(j\ge1\). Since \(g_0\) has mean zero, there is \(\tilde u_1\in\Cz(M)\) with \(L\tilde u_1=-g_0\). Suppose that \(\tilde u_1,\dots,\tilde u_j\) and constants \(c_1,\dots,c_{j-1}\) are known, and \(u_i=\tilde u_i+c_i\) for \(i<j\). Then \(g_j=b\tilde u_j+c_jb+P_j\) has mean zero for exactly one constant \(c_j\), because \(\bar b\ne0\), and we choose \(\tilde u_{j+1}\in\Cz(M)\) with \(L\tilde u_{j+1}=-g_j\). This defines all \(u_j\). For \(u^{(k)}=s_0+\sum_{j\le k}\eps^ju_j\) we obtain
\[
Lu^{(k)}+\eps g(\cdot,u^{(k)})=\eps^{k+1}r_k,
\]
where \(r_k=r_{k,\eps}\) is bounded in every \(\Cont^m(M)\) for \(0<\eps\le1\).

\emph{Estimate of the difference.} Let \(z=u_\eps-u^{(k)}\). Then
\begin{equation}\label{eq:diff}
Lz+\eps b_\eps z=-\eps^{k+1}r_k,\qquad b_\eps=\int_0^1\partial_ug(\cdot,u^{(k)}+\tau z)\dd\tau .
\end{equation}
As \(u_\eps\) and \(u^{(k)}\) converge uniformly to \(s_0\), we have \(\norm{b_\eps-b}_\infty\le\bar b/8\) for small \(\eps\), and \cref{prop:linear} gives \(\norm{z}_\infty\le C\eps^k\). We claim that for every \(m\) there is \(Q_m\), not depending on \(k\), with
\begin{equation}\label{eq:claim}
\mc{N}_m^{\eta_m}(z)=O(\eps^{k-Q_m})\qquad\text{if }k>Q_m .
\end{equation}
Here \(\eta_m\) is a constant multiple of \(\eps\), and by \itemref{cond:PG}
\[
\mc{N}_m^\eta(v)\le C\sup_t(1+\abs{t})^{q_m}\ee^{-\eta\jb t}\,\norm{v}_{\Cont^m}\le C\eta^{-q_m}\norm{v}_{\Cont^m}\qquad(0<\eta\le1).
\]
Hence all constants in \cref{lem:chain} that come from \itemref{cond:SG} are now bounded by powers of \(1/\eps\). We prove \cref{eq:claim} by induction on \(m\) and may assume that \(Q_m\) increases with \(m\). Let \(\abs{I}=m\ge1\) and use \cref{eq:W} for \cref{eq:diff}. The term with \(r_k\) is \(O(\eps^{k+1-Q}\ee^{\eta_m\jb t})\) with \(Q\) depending on \(m\). The other terms are \(\eps\) times products of \((Y^{I'}U(t)b_\eps)(x)\) and \((Y^{I''}U(t)z)(x)\), where \(I'\) and \(I''\) are complementary subwords of \(I\) and \(I'\ne\varnothing\). Thus the derivatives of \(U(t)z\) that occur explicitly have order less than \(m\). The factor \(Y^{I'}U(t)b_\eps\) contains derivatives of \(U(t)u^{(k)}\) and of \(U(t)z\). Only for \(I'=I\) can it contain a derivative of \(U(t)z\) of order \(m\), and then it is multiplied by \(z\); this term is at most \(C\eps\norm{z}_\infty\mc{N}_m^{\eta_m}(z)\ee^{\eta_m\jb t}\). By induction all other terms are \(O(\eps^{1+k-Q'}\ee^{\eta_m\jb t})\) with \(Q'\) depending on \(m\). By \cref{eq:barrier} with \(c_0=\eps\bar b/4\),
\[
\mc{N}_m^{\eta_m}(z)\le C\norm{z}_\infty\mc{N}_m^{\eta_m}(z)+O(\eps^{k-Q_m}).
\]
Since \(\norm{z}_\infty\to0\), this proves \cref{eq:claim}.

Now let \(m\) and \(k\) be given, and let \(k'\ge k+1+Q_l\) for all \(l\le m\). By \cref{eq:claim} for \(k'\), we have \(\norm{u_\eps-u^{(k')}}_{\Cont^m}=O(\eps^{k+1})\), and \(u^{(k')}-u^{(k)}=\sum_{k<j\le k'}\eps^ju_j=O(\eps^{k+1})\) in \(\Cont^m(M)\).
\end{proof}

The formal solution in the last proof exists whenever \(\bar b\ne0\). For \(\bar b<0\) the operator \(L+\eps b\) is not invertible in general, and small divisors appear.

\begin{example}[A Nilmanifold]\label[example]{ex:heis}
Let \(G\) be the Heisenberg group of dimension \(3\), with a basis \(Y_1,Y_2,Z\) of its Lie algebra such that \([Y_1,Y_2]=Z\) and \(Z\) is central. Let \(\Gamma\) be a cocompact lattice, \(M=\Gamma\backslash G\), \(X=Y_1+\omega Y_2\) with \(\omega\in\R\), and let \(\R^2\) act on \(M\) by the commuting fields \(X\) and \(Z\). The equations
\[
-X^2u-Z^2u+g(x,u)=0\qquad\text{and}\qquad{-}X^2u-Z^2u+\eps\,g(x,u)=0
\]
are degenerate: \(X\) and \(Z\) span an integrable plane field, so H\"ormander's bracket condition fails. Since translations on nilmanifolds have polynomial growth, \itemref{cond:PG} holds. Hence, for every \(\omega\), the first equation has a unique smooth solution if \(\partial_ug\ge c>0\), by \cref{thm:convex}. If the direction of \(X\) in \(G/[G,G]\) is irrational with respect to \(\Gamma\), then the flow of \(X\) is uniquely ergodic, and, if \(g\) satisfies \cref{eq:mean} for some \(s_0\), \cref{thm:local} gives smooth solutions of the second equation for small \(\eps\).

If this direction is Diophantine, then \(L=-X^2-Z^2\) maps \(\Cz(M)\) onto itself, and, for such \(g\), the solutions have expansions as in \cref{thm:expansion}. Indeed, the global hypoellipticity of \(L\) is a case of a theorem of Cygan and Richardson on \(2\)-step nilmanifolds~\cite[Theorem~1.1]{CR91} (see also~\cite[Theorem~4.2]{Dam16}), and it is equivalent to surjectivity by \cref{prop:actions}. The surjectivity can also be seen directly. The central subgroup acts on \(M\) through a circle, and we decompose \(f\in\Cz(M)\) into \(f=\sum_{l\in\Z}f_l\) with \(Zf_l=\ii\kappa lf_l\), where \(\kappa>0\) is fixed. The function \(f_0\) descends to a two-dimensional torus, where \(L=-X^2\), and there the Diophantine condition gives a smooth solution. On the sum \(\cH\) of the spaces with \(l\ne0\) we have \(L\ge\kappa^2\). Here \(X\) and \(Z\) commute with \(L\), and \([L,Y_2]=-(X^2Y_2-Y_2X^2)=-2XZ\). The operator \(XZL^{-1}\) is bounded on \(\cH\) by the spectral theorem. We have \(Y_2L^{-1}=L^{-1}(Y_2-2XZL^{-1})\) and \(Y_2X=XY_2-Z\). Therefore, by induction on \(j\), the operators \(L^{-1}\), \(XZL^{-1}\) and \(Z^2L^{-1}\) are bounded on \(\cH\cap\Sob^j(M)\) for every \(j\in\N\), and \(L\) maps \(\cH\cap\Cont^\infty(M)\) onto itself.
\end{example}

\subsection{Maps to tori}\label[subsection]{sec:maps}

Let \(M\), \(\mu\) and \(\alpha\) be as in \cref{sec:actions}. For a smooth map \(\Theta=(\Theta_1,\dots,\Theta_m)\colon M\to\T^m\), the differentials \(\dd\Theta_l\) are closed 1-forms on \(M\) with periods in \(2\pi\Z\), and \(\dd\Theta(X_i)\) is a function from \(M\) to \(\R^m\). We consider the energy of \(\Theta\) in the direction of the orbits,
\[
\mc{J}(\Theta)=\frac12\sum_{i=1}^d\int_M\abs{\dd\Theta(X_i)}^2\dd\mu .
\]
Two smooth maps \(\Theta,\Theta'\colon M\to\T^m\) are homotopic if and only if \(\Theta'=\Theta+u\) modulo \(2\pi\) with some \(u\in\Cont^\infty(M,\R^m)\), that is, if and only if the forms \(\dd\Theta'_l-\dd\Theta_l\) are exact. We identify \(H^1(M;\Z)\) with the group of the classes of closed 1-forms with periods in \(2\pi\Z\); it is a free abelian group whose rank is the first Betti number \(b_1(M)\), and each of these classes contains a form \(\dd\Theta\) with \(\Theta\colon M\to\T\). The mean of \(\dd\Theta(X_i)\) depends only on the homotopy class of \(\Theta\); it is given by the asymptotic cycle of Schwartzman~\cite{Sch57}.

We first characterize the minimizers of \(\mc{J}\) in a homotopy class.

\begin{lemma}\label[lemma]{lem:harmonic}
A smooth map \(\Theta\colon M\to\T^m\) minimizes \(\mc{J}\) in its homotopy class if and only if
\begin{equation}\label{eq:harmonic}
\sum_{i=1}^dX_i\bigl(\dd\Theta_l(X_i)\bigr)=0\qquad(l=1,\dots,m).
\end{equation}
If every \(\alpha\)-invariant function in \(\Cont^\infty(M)\) is constant, then \cref{eq:harmonic} holds if and only if \(\dd\Theta(X_1),\dots,\dd\Theta(X_d)\) are constant.
\end{lemma}

\begin{proof}
For \(u\in\Cont^\infty(M,\R^m)\),
\[
\mc{J}(\Theta+u)=\mc{J}(\Theta)+\sum_i\int_M\dd\Theta(X_i)\cdot X_iu\dd\mu+\frac12\sum_i\int_M\abs{X_iu}^2\dd\mu .
\]
Hence \(\Theta\) minimizes \(\mc{J}\) in its homotopy class if and only if the second term on the right vanishes for all \(u\), that is, if and only if \cref{eq:harmonic} holds.

Suppose that all smooth \(\alpha\)-invariant functions are constant. Let \cref{eq:harmonic} hold and put \(a_i=\dd\Theta_l(X_i)\). Since \(\dd\Theta_l\) is closed and the fields commute, \(X_ia_j=X_ja_i\). Hence \(La_j=-\sum_iX_iX_ja_i=-X_j\sum_iX_ia_i=0\), so \(a_j\) is \(\alpha\)-invariant and therefore constant. The converse is clear.
\end{proof}

If \(\upvarphi_\alpha\) satisfies GPS, then the homotopy classes that contain a minimizer are determined by the distributions \(D\) with \(LD=0\).

\begin{theorem}[Minimizers in a Homotopy Class]\label{thm:criterion}
Suppose that \(\upvarphi_\alpha\) satisfies GPS. The homotopy class of a smooth map \(\Theta\colon M\to\T^m\) contains a minimizer of \(\mc{J}\) if and only if
\begin{equation}\label{eq:criterion}
D\Bigl(\sum_{i=1}^dX_i\bigl(\dd\Theta_l(X_i)\bigr)\Bigr)=0
\end{equation}
for \(l=1,\dots,m\) and every distribution \(D\) with \(LD=0\).
\end{theorem}

\begin{proof}
By \cref{lem:harmonic}, the map \(\Theta+u\) with \(u\in\Cont^\infty(M,\R^m)\) is a minimizer if and only if \[Lu_l=\sum_iX_i(\dd\Theta_l(X_i))\] for \(l=1,\dots,m\). The range of \(L\) is closed by \cref{cor:actions}, so the assertion follows from the Hahn--Banach theorem.
\end{proof}

We now consider all homotopy classes of maps from \(M\) to tori, under the assumption that every smooth \(\alpha\)-invariant function is constant.

\begin{lemma}\label[lemma]{lem:submersion}
Suppose that every \(\alpha\)-invariant function in \(\Cont^\infty(M)\) is constant, and let \(b=b_1(M)\ge1\). Let \(\Theta\colon M\to\T^b\) be a smooth map for which \(\rho_i=\dd\Theta(X_i)\in\R^b\) is constant for \(i=1,\dots,d\).
\begin{statements}
\item\label{lem:submersion:basis} The map \(\Theta\) is a submersion if and only if the classes of \(\dd\Theta_1,\dots,\dd\Theta_b\) form a basis of \(H^1(M;\R)\).
\item\label{lem:submersion:independent} If \(\Theta\) is a submersion, then for every \(a\in\Z^b\setminus\set{0}\) there is \(i\) with \(a\cdot\rho_i\ne0\).
\end{statements}
\end{lemma}

\begin{proof}
\itemref{lem:submersion:basis} Let \(\Theta\) be a submersion. Let \(c\in\R^b\) and \(\sum_lc_l\dd\Theta_l=\dd v\) with \(v\in\Cont^\infty(M)\). Then \(X_iv=c\cdot\rho_i\) is constant, and since \(\int_MX_iv\dd\mu=0\), we have \(X_iv=0\) for all \(i\). Thus \(v\) is constant, \(\sum_lc_l\dd\Theta_l=0\), and \(c=0\) because \(\Theta\) is a submersion. Hence the classes of \(\dd\Theta_1,\dots,\dd\Theta_b\) are linearly independent, and they form a basis because \(\dim H^1(M;\R)=b\).

Conversely, suppose that these classes form a basis. Let \(a\in\Z^b\) with \(a\cdot\rho_i=0\) for all \(i\). Then \(v=a\cdot\Theta\colon M\to\T\) is \(\alpha\)-invariant, so \(\cos v\) and \(\sin v\) are constant, \(\sum_la_l\dd\Theta_l=\dd v=0\), and \(a=0\). By Kronecker's theorem, the group \(\set{\sum_it_i\rho_i:t\in\R^d}\) is dense in \(\T^b\). Since \(\Theta\circ\alpha(t)=\Theta+\sum_it_i\rho_i\), the compact set \(\Sigma\subset M\) of the critical points of \(\Theta\) is \(\alpha\)-invariant, and \(\Theta(\Sigma)\) is a compact set that is invariant under a dense group of translations. Thus \(\Theta(\Sigma)\) is empty or equal to \(\T^b\). By Sard's theorem it has measure zero. Hence \(\Sigma=\varnothing\), and \(\Theta\) is a submersion.

\itemref{lem:submersion:independent} By \itemref{lem:submersion:basis} the classes of \(\dd\Theta_1,\dots,\dd\Theta_b\) form a basis of \(H^1(M;\R)\). We have shown that then \(a=0\) is the only \(a\in\Z^b\) with \(a\cdot\rho_i=0\) for all \(i\).
\end{proof}

\begin{theorem}[Minimizers in All Homotopy Classes]\label{thm:tori}
Suppose that every \(\alpha\)-invariant function in \(\Cont^\infty(M)\) is constant, and let \(b=b_1(M)\). Every homotopy class of smooth maps from \(M\) to a torus contains a minimizer of \(\mc{J}\) if and only if there is a smooth submersion \(\Theta\colon M\to\T^b\) for which \(\dd\Theta(X_1),\dots,\dd\Theta(X_d)\) are constant. In this case \(\Theta\) can be chosen such that \(\Theta^*\colon H^1(\T^b;\Z)\to H^1(M;\Z)\) is an isomorphism.
\end{theorem}

\begin{proof}
If \(b=0\), then all closed 1-forms are exact, every map to a torus is homotopic to a constant map, and \(\T^0\) is a point. Let \(b\ge1\).

Suppose that every homotopy class contains a minimizer. Let \(\Theta\) be a minimizer in the class of a map for which the classes of \(\dd\Theta_1,\dots,\dd\Theta_b\) form a basis of \(H^1(M;\Z)\). Then \(\Theta^*\) is an isomorphism on \(H^1(\,\cdot\,;\Z)\). By \cref{lem:harmonic}, \(\dd\Theta(X_1),\dots,\dd\Theta(X_d)\) are constant, and by \cref{lem:submersion:basis}, \(\Theta\) is a submersion.

Conversely, let \(\Theta\) be a submersion for which \(\dd\Theta(X_1),\dots,\dd\Theta(X_d)\) are constant, and let \(\Theta'\colon M\to\T^m\) be smooth. By \cref{lem:submersion:basis}, \(\dd\Theta'_j=\sum_lc_{jl}\dd\Theta_l+\dd v_j\) with \(c_{jl}\in\R\) and \(v_j\in\Cont^\infty(M)\). The map \(\Theta'-v\) is homotopic to \(\Theta'\), and \(\dd(\Theta'-v)(X_i)\) is constant for every \(i\). Hence \(\Theta'-v\) is a minimizer by \cref{lem:harmonic}.
\end{proof}

\begin{proposition}\label[proposition]{prop:tori}
Suppose that every \(\alpha\)-invariant function in \(\Cont^\infty(M)\) is constant, and let \(b=b_1(M)\). Let \(\Theta\colon M\to\T^b\) be a smooth submersion for which \(\rho_i=\dd\Theta(X_i)\in\R^b\) is constant for \(i=1,\dots,d\).
\begin{statements}
\item\label{prop:tori:bundle} The map \(\Theta\) is a fibre bundle.
\item\label{prop:tori:diffeo} If \(b=\dim M\) and \(\Theta^*\colon H^1(\T^b;\Z)\to H^1(M;\Z)\) is an isomorphism, then \(\Theta\) is a diffeomorphism, and it conjugates \(\alpha\) to an action by translations.
\item\label{prop:tori:diophantine} If \(\upvarphi_\alpha\) satisfies GPS, then \(\rho_1,\dots,\rho_d\) satisfy a Diophantine condition: there are \(c>0\) and \(q\in\N\) with
\begin{equation}\label{eq:diophtori}
\sum_{i=1}^d\abs{a\cdot\rho_i}^2\ge c\abs{a}^{-q}\qquad(a\in\Z^b\setminus\set{0}).
\end{equation}
\end{statements}
\end{proposition}

\begin{proof}
\itemref{prop:tori:bundle} This is Ehresmann's theorem.

\itemref{prop:tori:diffeo} Since \(b=\dim M\), the map \(\Theta\) is a covering, so \(\Theta_*\colon\pi_1(M)\to\pi_1(\T^b)\cong\Z^b\) is injective, and \(\pi_1(M)\) is free abelian. Since \(\Theta^*\) is an isomorphism, so is \(\Theta_*\). Hence the covering has one sheet, and \(\Theta\) is a diffeomorphism. It conjugates \(\alpha\) to translations because \(\Theta\circ\alpha(t)=\Theta+\sum_it_i\rho_i\).

\itemref{prop:tori:diophantine} Let \(a\in\Z^b\setminus\set{0}\) and \(v=\ee^{\ii a\cdot\Theta}\). By \cref{lem:submersion:independent} there is \(i\) with \(a\cdot\rho_i\ne0\). Since \(X_iv=\ii(a\cdot\rho_i)v\) and \(\int_MX_iv\dd\mu=0\), it follows that \(\int_Mv\dd\mu=0\). By \cref{cor:actions} and \cref{lem:range} there are \(l\) and \(C\), independent of \(a\), with
\[
1=\norm{v}_0\le C\norm{Lv}_l=C\sum_i\abs{a\cdot\rho_i}^2\,\norm{v}_l\le C'\abs{a}^l\sum_i\abs{a\cdot\rho_i}^2 .\qedhere
\]
\end{proof}

The closed range, which GPS provides, is essential in \cref{thm:criterion} and \cref{prop:tori:diophantine}: without it, condition \cref{eq:criterion} is necessary, but in general not sufficient (\cref{ex:tori:timechange}), and the Diophantine property can fail. For example, for a linear flow on \(\T^2\) with a Liouville direction, the identity map satisfies the assumptions of \cref{prop:tori}, but \cref{eq:diophtori} and GPS fail. If \(L\) is globally hypoelliptic, then \cref{eq:criterion} always holds, and \cref{thm:criterion}, \cref{thm:tori} and \cref{prop:tori:bundle} show that \(M\) fibres over \(\T^{b_1(M)}\). For cohomology-free vector fields this is due to F.~and J.~Rodriguez Hertz~\cite{RHRH}, and our proofs of \cref{lem:submersion} and \cref{thm:tori} are similar to theirs; for actions see Sandfeldt~\cite[Theorem~3.4]{San24}.

\begin{example}\label[example]{ex:tori}
\begin{statements}
\item\label{ex:tori:nilflows} \emph{Nilflows.} Let \(\Gamma\) be a lattice in a simply connected nilpotent Lie group \(G\), let \(M=\Gamma\backslash G\), and let \(X\) generate the flow \(x\mapsto x\exp(tv)\) for an element \(v\) of the Lie algebra. Let \(\Theta\colon M\to\T^b\) be the projection onto the torus given by \(G/[G,G]\), with \(b=\dim G/[G,G]\). Then \(\Theta\) is a submersion, \(\dd\Theta(X)\) is constant, and \(b_1(M)=b\), because \([\Gamma,\Gamma]\) has finite index in \(\Gamma\cap[G,G]\). Suppose that \(G\) is not abelian and that \(\dd\Theta(X)\) is Diophantine. Then the flow is ergodic~\cite[Theorem~1.1]{FF07}. It follows from~\cite[Theorem~1.3]{FF07}, applied with Sobolev orders tending to infinity, that for \(f\in\Cont^\infty(M)\) with \(D(f)=0\) for every \(X\)-invariant distribution \(D\) the equation \(Xu=f\) has solutions in Sobolev spaces of arbitrarily high order. By ergodicity these solutions differ by constants, so they are smooth. Hence \(X\) is stable, \(\upvarphi_X\) satisfies GPS, and \(\mc{J}\) has a minimizer in every homotopy class of maps to tori. However, the space of \(X\)-invariant distributions is infinite-dimensional~\cite[Theorem~1.2]{FF07}, so \(X\) is not cohomology-free.

\item\label{ex:tori:periodic} \emph{Flows with a periodic orbit.} Let \(d=1\), let the flow of \(X\) be ergodic with a periodic orbit of period \(\tau>0\), and let \(b=b_1(M)\ge2\). Then there is a homotopy class of maps to a torus without a minimizer of \(\mc{J}\). Indeed, if \(\Theta\) is as in \cref{thm:tori} and \(\rho=\dd\Theta(X)\), then \(\tau\rho\in2\pi\Z^b\). Since \(b\ge2\), there is \(a\in\Z^b\setminus\set{0}\) with \(a\cdot\rho=0\), which contradicts \cref{lem:submersion:independent}. This applies to all volume-preserving Anosov flows on manifolds with \(b_1(M)\ge2\), for example to the geodesic flows of closed orientable surfaces of negative curvature.

\item\label{ex:tori:timechange} \emph{Time changes of linear flows.} In \cref{thm:criterion} the assumption that GPS holds cannot be omitted. Let \(v=(v_1,v_2)\in\R^2\), where \(v_1/v_2\) is a Liouville number, and let \(X=v_1\partial_1+v_2\partial_2\) on \(\T^2\). Then \(X\) is not Diophantine, and GPS fails by \cref{ex:flows:linear}. By \cref{prop:actions}, \(X^2\) does not map \(\Cz(\T^2)\) onto itself, so there is \(h\in\Cz(\T^2)\) that does not belong to \(X(\Cont^\infty(\T^2))\). Choose \(\eps>0\) such that \(\tau=1+\eps h\) is positive, and let \(X'=\tau^{-1}X\). This vector field preserves the probability volume \(\mu'\) with the density \(\tau\).

Since \(v_1/v_2\) is irrational, \(X\) maps \(\cos(\eta\cdot y)\) and \(\sin(\eta\cdot y)\) to nonzero multiples of \(\sin(\eta\cdot y)\) and \(\cos(\eta\cdot y)\) for every \(\eta\in\Z^2\setminus\set{0}\). Hence every \(X\)-invariant distribution is a multiple of the Lebesgue measure, and every \(X'\)-invariant distribution is a multiple of \(\mu'\). In particular, every smooth \(X'\)-invariant function is constant. If \(D\) is a distribution with \((X')^2D=0\), then \(X'D\) is \(X'\)-invariant and \((X'D)(1)=0\), so \(X'D=0\), and \(D\) is a multiple of \(\mu'\). Since the functions \(X'(\dd\Theta_l(X'))\) have mean zero with respect to \(\mu'\), \cref{eq:criterion} holds for every smooth map \(\Theta\) from \(\T^2\) to a torus.

However, the homotopy class of the identity map of \(\T^2\) contains no minimizer of \(\mc{J}\). Otherwise, by \cref{lem:harmonic}, there would be \(u\in\Cont^\infty(\T^2,\R^2)\) for which \(\tau^{-1}(v+Xu)\) is a constant \(c\in\R^2\). Integration of \(Xu=c\tau-v\) over \(\T^2\) gives \(c=v\), so \(Xu=\eps hv\). Since \(v\ne0\), this contradicts the choice of \(h\).
\end{statements}
\end{example}

\bibliographystyle{abbrvnat}
\bibliography{refs}

@article{AFK15,
  author  = {Avila, Artur and Fayad, Bassam and Kocsard, Alejandro},
  title   = {On manifolds supporting distributionally uniquely ergodic diffeomorphisms},
  journal = {J. Differential Geom.},
  volume  = {99},
  number  = {2},
  year    = {2015},
  pages   = {191--213},
}

@article{AFR22,
  author  = {Ara{\'u}jo, Gabriel and Ferra, Igor A. and Ragognette, Luis F.},
  title   = {Global solvability and propagation of regularity of sums of squares on compact manifolds},
  journal = {J. Anal. Math.},
  volume  = {148},
  number  = {1},
  year    = {2022},
  pages   = {85--118},
  doi     = {10.1007/s11854-022-0223-6},
 xnote    = {Statements are cited with the numbers of \href{https://arxiv.org/abs/2010.05364v2}{arXiv:2010.05364v2}},
}

@book{Ano67,
  author    = {Anosov, Dmitri V.},
  title     = {Geodesic Flows on Closed {R}iemann Manifolds with Negative Curvature},
  series    = {Proc. Steklov Inst. Math.},
  volume    = {90},
  publisher = {American Mathematical Society},
  address   = {Providence, RI},
  year      = {1969},
  xnote      = {Russian original: 1967},
}

@article{Bek98,
  author  = {Bekka, M. B.},
  title   = {On uniqueness of invariant means},
  journal = {Proc. Amer. Math. Soc.},
  volume  = {126},
  number  = {2},
  year    = {1998},
  pages   = {507--514},
}

@article{BZ94,
  author  = {Bergamasco, Adalberto P. and Zani, S{\'e}rgio Lu{\'\i}s},
  title   = {Global hypoellipticity of a class of second order operators},
  journal = {Canad. Math. Bull.},
  volume  = {37},
  number  = {3},
  year    = {1994},
  pages   = {301--305},
  doi     = {10.4153/CMB-1994-045-4},
}

@article{CR91,
  author  = {Cygan, Jacek M. and Richardson, Leonard F.},
  title   = {{$D$}-harmonic distributions and global hypoellipticity on nilmanifolds},
  journal = {Pacific J. Math.},
  volume  = {147},
  number  = {1},
  year    = {1991},
  pages   = {29--46},
}

@article{Cla72,
  author  = {Clark, David C.},
  title   = {A variant of the {L}usternik--{S}chnirelman theory},
  journal = {Indiana Univ. Math. J.},
  volume  = {22},
  year    = {1972},
  pages   = {65--74},
}

@article{DTW20,
  author  = {Damjanovi{\'c}, Danijela and Tanis, James and Wang, Zhenqi Jenny},
  title   = {On globally hypoelliptic abelian actions and their existence on homogeneous spaces},
  journal = {Discrete Contin. Dyn. Syst.},
  volume  = {40},
  number  = {12},
  year    = {2020},
  pages   = {6747--6766},
}

@article{Dam16,
  author  = {Damjanovi{\'c}, Danijela},
  title   = {Abelian actions with globally hypoelliptic leafwise {L}aplacian and rigidity},
  journal = {J. Anal. Math.},
  volume  = {129},
  year    = {2016},
  pages   = {139--163},
  doi     = {10.1007/s11854-016-0018-8},
 xnote    = {Statements are cited with the numbers of \href{https://arxiv.org/abs/1307.3661v2}{arXiv:1307.3661v2}},
}

@article{EL21,
  author  = {Eftekharinasab, Kaveh and Lastivka, Ivan},
  title   = {A {L}usternik--{S}chnirelmann type theorem for {$C^1$}-{F}r{\'e}chet manifolds},
  journal = {J. Indian Math. Soc. (N.S.)},
  volume  = {88},
  number  = {3--4},
  year    = {2021},
  pages   = {309--322}
}

@article{Ef14,
  author  = {Eftekharinasab, Kaveh},
  title   = {A generalized {Palais--Smale} condition in the {Fr\'echet} space setting},
  journal = {Proc. Int. Geom. Cent.},
  volume  = {11},
  number  = {1},
  year    = {2018},
  pages   = {1--11},
  doi     = {10.15673/tmgc.v11i1.915},
 xnote    = {Statements are cited with the numbers of \href{https://arxiv.org/abs/1410.5638v4}{arXiv:1410.5638v4}},
}

@article{Ef20,
  author  = {Eftekharinasab, Kaveh},
  title   = {On the existence of a global diffeomorphism between {F}r{\'e}chet spaces},
  journal = {Methods Funct. Anal. Topology},
  volume  = {26},
  number  = {1},
  year    = {2020},
  pages   = {68--75},
 xnote    = {Statements are cited with the numbers of \href{https://arxiv.org/abs/1804.08349v7}{arXiv:1804.08349v7}}
}

@article{Ef25GIFT,
  author  = {Eftekharinasab, Kaveh},
  title   = {Global Implicit Function Theorems and Critical Point Theory in {F}r\'echet Spaces},
  journal = {Aust. J. Math. Anal. Appl.},
  volume  = {22},
  number  = {2},
  year    = {2025},
  pages   = {Art. 2, 18 pp.},
  xnote    = {\href{https://arxiv.org/abs/2404.00286v2}{arXiv:2404.00286v2}},
  xeprint  = {2404.00286v2},
 xarchivePrefix = {arXiv},
}

@article{Ef25s,
  author  = {Eftekharinasab, Kaveh},
  title   = {A class of functionals on the sequence space \(s\) satisfying the {P}alais--{S}male condition},
  journal = {Moroccan J. Pure Appl. Anal.},
  volume  = {12},
  number  = {1},
  year    = {2026},
  pages   = {44--62},
  doi     = {10.34874/PRSM.mjpaa-vol12iss1.12563},
  xnote    = {Statements are cited with the numbers of \href{https://arxiv.org/abs/2510.10146v1}{arXiv:2510.10146v1}},
}

@article{Ehr54,
  author  = {Ehrenpreis, Leon},
  title   = {Solution of some problems of division. {I}. {D}ivision by a polynomial of derivation},
  journal = {Amer. J. Math.},
  volume  = {76},
  year    = {1954},
  pages   = {883--903},
}

@article{Ek,
  author  = {Ekeland, Ivar},
  title   = {On the variational principle},
  journal = {J. Math. Anal. Appl.},
  volume  = {47},
  year    = {1974},
  pages   = {324--353}
}

@article{FF03,
  author  = {Flaminio, Livio and Forni, Giovanni},
  title   = {Invariant distributions and time averages for horocycle flows},
  journal = {Duke Math. J.},
  volume  = {119},
  number  = {3},
  year    = {2003},
  pages   = {465--526},
  doi     = {10.1215/S0012-7094-03-11932-8},
}

@article{FF07,
  author  = {Flaminio, Livio and Forni, Giovanni},
  title   = {On the cohomological equation for nilflows},
  journal = {J. Mod. Dyn.},
  volume  = {1},
  number  = {1},
  year    = {2007},
  pages   = {37--60},
 xnote    = {Statements are cited with the numbers of \href{https://arxiv.org/abs/math/0512192}{arXiv:math/0512192}},
}

@article{FFR,
  author  = {Flaminio, Livio and Forni, Giovanni and Rodriguez Hertz, Federico},
  title   = {Invariant distributions for homogeneous flows and affine transformations},
  journal = {J. Mod. Dyn.},
  volume  = {10},
  year    = {2016},
  pages   = {33--79},
}

@incollection{For08,
  author    = {Forni, Giovanni},
  title     = {On the {G}reenfield--{W}allach and {K}atok conjectures in dimension three},
  booktitle = {Geometric and Probabilistic Structures in Dynamics},
  series    = {Contemp. Math.},
  volume    = {469},
  publisher = {American Mathematical Society},
  address   = {Providence, RI},
  year      = {2008},
  pages     = {197--213},
  xnote      = {Statements are cited with the numbers of \href{https://arxiv.org/abs/0706.3981}{arXiv:0706.3981}},
}

@misc{Fra09,
  author  = {Frauenfelder, Urs},
  title   = {Fractal scale {H}ilbert spaces and scale {H}essian operators},
  year    = {2009},
 xnote    = {\href{https://arxiv.org/abs/0912.1154v1}{arXiv:0912.1154v1}},
}

@incollection{Fur73,
  author    = {Furstenberg, Harry},
  title     = {The unique ergodicity of the horocycle flow},
  booktitle = {Recent Advances in Topological Dynamics},
  series    = {Lecture Notes in Math.},
  volume    = {318},
  publisher = {Springer},
  address   = {Berlin},
  year      = {1973},
  pages     = {95--115},
}

@article{GW,
  author  = {Greenfield, Stephen J. and Wallach, Nolan R.},
  title   = {Global hypoellipticity and {L}iouville numbers},
  journal = {Proc. Amer. Math. Soc.},
  volume  = {31},
  number  = {1},
  year    = {1972},
  pages   = {112--114},
  doi     = {10.1090/S0002-9939-1972-0296508-5},
}

@article{GW73,
  author  = {Greenfield, Stephen J. and Wallach, Nolan R.},
  title   = {Globally hypoelliptic vector fields},
  journal = {Topology},
  volume  = {12},
  number  = {3},
  year    = {1973},
  pages   = {247--253},
  doi     = {10.1016/0040-9383(73)90011-6},
}

@book{HPS77,
  author    = {Hirsch, M. W. and Pugh, C. C. and Shub, M.},
  title     = {Invariant Manifolds},
  series    = {Lecture Notes in Math.},
  volume    = {583},
  publisher = {Springer},
  address   = {Berlin},
  year      = {1977},
}

@article{HWZ07,
  author  = {Hofer, Helmut and Wysocki, Kris and Zehnder, Eduard},
  title   = {A general {F}redholm theory {I}: a splicing-based differential geometry},
  journal = {J. Eur. Math. Soc. (JEMS)},
  volume  = {9},
  number  = {4},
  year    = {2007},
  pages   = {841--876},
  doi     = {10.4171/JEMS/99},
}

@book{Hal69,
  author    = {Hale, Jack K.},
  title     = {Ordinary Differential Equations},
  publisher = {Wiley-Interscience},
  address   = {New York},
  year      = {1969},
}

@article{Hur85,
  author  = {Hurder, Steven},
  title   = {Problems on rigidity of group actions and cocycles},
  journal = {Ergodic Theory Dynam. Systems},
  volume  = {5},
  number  = {3},
  year    = {1985},
  pages   = {473--484},
}

@incollection{KM96,
  author    = {Kleinbock, Dmitry Y. and Margulis, Gregory A.},
  title     = {Bounded orbits of nonquasiunipotent flows on homogeneous spaces},
  booktitle = {Sinai's {M}oscow Seminar on Dynamical Systems},
  series    = {Amer. Math. Soc. Transl. Ser. 2},
  volume    = {171},
  publisher = {American Mathematical Society},
  address   = {Providence, RI},
  year      = {1996},
  pages     = {141--172},
}

@article{KM99,
  author  = {Kleinbock, Dmitry Y. and Margulis, Gregory A.},
  title   = {Logarithm laws for flows on homogeneous spaces},
  journal = {Invent. Math.},
  volume  = {138},
  number  = {3},
  year    = {1999},
  pages   = {451--494},
  doi     = {10.1007/s002220050350},
 xnote    = {Statements are cited with the numbers of \href{https://arxiv.org/abs/math/9812088v2}{arXiv:math/9812088v2}},
}

@article{KK26,
  author  = {Kowacs, Andr{\'e} Pedroso and Kirilov, Alexandre},
  title   = {Global hypoellipticity and solvability with loss of derivatives on the torus},
  journal = {J. Funct. Anal.},
  volume  = {290},
  number  = {2},
  year    = {2026},
  pages   = {Art. 111231},
  doi     = {10.1016/j.jfa.2025.111231},
 xnote    = {Statements are cited with the numbers of \href{https://arxiv.org/abs/2503.17466v3}{arXiv:2503.17466v3}},
}

@article{KS94,
  author  = {Katok, Anatole and Spatzier, Ralf J.},
  title   = {First cohomology of {A}nosov actions of higher rank abelian groups and applications to rigidity},
  journal = {Inst. Hautes {\'E}tudes Sci. Publ. Math.},
  volume  = {79},
  year    = {1994},
  pages   = {131--156},
}

@article{Kom67,
  author  = {Komatsu, Hikosaburo},
  title   = {Projective and injective limits of weakly compact sequences of locally convex spaces},
  journal = {J. Math. Soc. Japan},
  volume  = {19},
  number  = {3},
  year    = {1967},
  pages   = {366--383},
  doi     = {10.2969/jmsj/01930366},
}

@misc{Kar17,
  author = {Karaliolios, Nikolaos},
  title  = {Cohomological rigidity and the {A}nosov--{K}atok construction},
  year   = {2017},
  note   = {\href{https://arxiv.org/abs/1711.02732v2}{arXiv:1711.02732v2}},
}

@book{Kat03,
  author    = {Katok, Anatole},
  title     = {Combinatorial Constructions in Ergodic Theory and Dynamics},
  series    = {Univ. Lecture Ser.},
  volume    = {30},
  publisher = {American Mathematical Society},
  address   = {Providence, RI},
  year      = {2003},
}

@article{LMM86,
  author  = {de la Llave, Rafael and Marco, Jos{\'e} Manuel and Moriy{\'o}n, Roberto},
  title   = {Canonical perturbation theory of {A}nosov systems and regularity results for the {L}ivsic cohomology equation},
  journal = {Ann. of Math. (2)},
  volume  = {123},
  number  = {3},
  year    = {1986},
  pages   = {537--611},
}

@article{Mal56,
  author  = {Malgrange, Bernard},
  title   = {Existence et approximation des solutions des {\'e}quations aux d{\'e}riv{\'e}es partielles et des {\'e}quations de convolution},
  journal = {Ann. Inst. Fourier (Grenoble)},
  volume  = {6},
  year    = {1956},
  pages   = {271--355},
}

@article{McK85,
  author  = {McKenna, P. J.},
  title   = {On solutions of a nonlinear wave question when the ratio of the period to the length of the interval is irrational},
  journal = {Proc. Amer. Math. Soc.},
  volume  = {93},
  number  = {1},
  year    = {1985},
  pages   = {59--64},
  doi     = {10.1090/S0002-9939-1985-0766527-X},
}

@article{PR72,
  author  = {Prasad, Gopal and Raghunathan, M. S.},
  title   = {Cartan subgroups and lattices in semi-simple groups},
  journal = {Ann. of Math. (2)},
  volume  = {96},
  year    = {1972},
  pages   = {296--317},
}

@article{RHRH,
  author  = {Rodriguez Hertz, Federico and Rodriguez Hertz, Jana},
  title   = {Cohomology free systems and the first {B}etti number},
  journal = {Discrete Contin. Dyn. Syst.},
  volume  = {15},
  number  = {1},
  year    = {2006},
  pages   = {193--196},
}

@misc{San24,
  author = {Sandfeldt, Sven},
  title  = {Classification of abelian actions with globally hypoelliptic orbitwise {L}aplacian {I}: the {G}reenfield--{W}allach conjecture on nilmanifolds},
  year   = {2025},
  note   = {\href{https://arxiv.org/abs/2409.15646v2}{arXiv:2409.15646v2}},
}

@article{Sch53,
  author  = {Schwartz, Laurent},
  title   = {Homomorphismes et applications compl{\`e}tement continues},
  journal = {C. R. Acad. Sci. Paris},
  volume  = {236},
  year    = {1953},
  pages   = {2472--2473},
}

@article{Sch57,
  author  = {Schwartzman, Sol},
  title   = {Asymptotic cycles},
  journal = {Ann. of Math. (2)},
  volume  = {66},
  year    = {1957},
  pages   = {270--284},
}

@book{Tre67,
  author    = {Tr{\`e}ves, Fran{\c{c}}ois},
  title     = {Topological Vector Spaces, Distributions and Kernels},
  publisher = {Academic Press},
  address   = {New York},
  year      = {1967},
}

@book{Rab86,
  author    = {Rabinowitz, Paul H.},
  title     = {Minimax Methods in Critical Point Theory with Applications to Differential Equations},
  series    = {CBMS Reg. Conf. Ser. Math.},
  volume    = {65},
  publisher = {American Mathematical Society},
  address   = {Providence, RI},
  year      = {1986},
}

@book{BHV08,
  author    = {Bekka, Bachir and de la Harpe, Pierre and Valette, Alain},
  title     = {Kazhdan's Property ({T})},
  series    = {New Math. Monogr.},
  volume    = {11},
  publisher = {Cambridge University Press},
  address   = {Cambridge},
  year      = {2008},
}

@book{Kna02,
  author    = {Knapp, Anthony W.},
  title     = {Lie Groups Beyond an Introduction},
  edition   = {Second},
  series    = {Progr. Math.},
  volume    = {140},
  publisher = {Birkh{\"a}user},
  address   = {Boston, MA},
  year      = {2002},
}

@book{Mor15,
  author    = {Morris, Dave Witte},
  title     = {Introduction to Arithmetic Groups},
  publisher = {Deductive Press},
  year      = {2015},
  note      = {\href{https://arxiv.org/abs/math/0106063v6}{arXiv:math/0106063v6}},
}

@article{Koc09,
  author  = {Kocsard, Alejandro},
  title   = {Cohomologically rigid vector fields: the {K}atok conjecture in dimension 3},
  journal = {Ann. Inst. H. Poincar{\'e} Anal. Non Lin{\'e}aire},
  volume  = {26},
  number  = {4},
  year    = {2009},
  pages   = {1165--1182},
  doi     = {10.1016/j.anihpc.2008.07.005},
}

\authorinfo{Kaveh Eftekharinasab}
  {Department of Higher Mathematics, National University ``Kyiv Aviation Institute'', Liubomyra Huzara Ave.~1, 03058 Kyiv, Ukraine}
  {kavekh.eftekharinasab@npp.kai.edu.ua}

\end{document}